\documentclass[11pt,reqno]{amsart}

\usepackage[utf8]{inputenc}
\usepackage[hidelinks,bookmarksnumbered]{hyperref}
\usepackage{enumitem}
\usepackage[letterpaper,margin=2cm]{geometry}
\usepackage{amsfonts,amsmath,amsthm,amssymb}
\usepackage{graphicx}
\usepackage{siunitx}
\usepackage{mathrsfs} 

\usepackage{mathtools,booktabs,array,url,microtype,needspace}
\usepackage{tikz}

\hypersetup{pdfauthor={Matthieu Cadiot and Susanna V. Haziot},pdftitle={Spectral and Hadamard instability of periodic gravity waves with constant vorticity}}

\numberwithin{equation}{section}
\newtheorem{theorem}{Theorem}[section]
\newtheorem{corollary}[theorem]{Corollary}
\newtheorem{lemma}[theorem]{Lemma}
\newtheorem{proposition}[theorem]{Proposition}
\theoremstyle{definition}

\theoremstyle{remark}
\newtheorem{remark}[theorem]{Remark}

\newcommand{\bydef}{\stackrel{\mbox{\tiny\textnormal{def}}}{=}}
\newcommand{\ep}{\varepsilon}

\newcommand{\tr}{{\mathrm{tr}}}

\makeatletter
\mathchardef\ordinarycolon=\mathcode`\:
\begingroup
	\lccode`\~=`\:
	\lowercase{\endgroup\def~}{\@ifnextchar={\coloneqq\@gobble}{\ordinarycolon}}
\mathcode`\:="8000
\makeatother

\allowdisplaybreaks[2]
\title{Spectral and Hadamard instability of periodic gravity waves with constant vorticity}
\author{Matthieu Cadiot}
\address{CMAP, CNRS, \'Ecole polytechnique, Institut Polytechnique de Paris, 91120 Palaiseau, France}
\email{matthieu.cadiot@polytechnique.edu}

\author{Susanna V. Haziot}
\address{Department of Mathematics, Fine Hall, Princeton University, Princeton, NJ 08544, USA}
\email{susanna.haziot@princeton.edu}

\begin{document}
\begin{abstract}
	We study the stability of a global curve of periodic gravity waves with constant vorticity, constructed in an earlier paper. Along the curve, the free surface overturns and eventually touches itself above the trough. Using computer-assisted proofs, we prove that every nontrivial wave prior to the self-contact is spectrally unstable, with an explicit lower bound on the growth rate. Away from the bifurcation point, the instability already occurs for perturbations having the same period as the wave. Moreover, the Taylor sign condition fails at the crest of all the overhanging waves and of many waves whose profiles are graphs, so that their linearized problem is ill-posed in the sense of Hadamard. Our approach, based on a pseudo-diagonalization and a generalized Gershgorin circle theorem, allows us to rigorously enclose $74$ branches of eigenvalues along the curve. Finally, for three different irrotational waves, we follow unstable eigenvalues continuously in the Floquet--Bloch parameter, which gives curves of unstable spectrum for localized perturbations. In particular, we enclose the classical figure eight of the modulational instability away from the origin.
\end{abstract}
\maketitle
\begingroup
	\vspace*{-1.65\baselineskip}
	\fontsize{9}{10.3}\selectfont
	\vbox{\tableofcontents\par\unskip}
\endgroup

\section{Introduction}
A particularly striking feature of periodic water waves with constant vorticity is that the free surface can overturn. In our earlier work~\cite{CH}, we used computer-assisted proofs to construct curves of steady waves along which one can follow the profile from a small disturbance of a flat surface all the way to a configuration in which two portions of the surface meet tangentially above the trough. It is natural to ask whether these large-amplitude waves are stable and, if they are unstable, at what point along the curve the instability first sets in.

In this paper, we answer this question for one of the curves in~\cite{CH}, again by means of computer-assisted proofs. We prove that the waves are already spectrally unstable at arbitrarily small amplitude and remain so up to the first point of self-contact, with an explicit lower bound on the growth rate (Theorem~\ref{thm: spectral instability}). Away from a small neighborhood of the bifurcation point, the instability already occurs for perturbations having the same period as the wave. For the overhanging waves we obtain considerably more. Even if we restrict ourselves to perturbations having the same period as the underlying wave, we can find solutions of the linearized equations which are initially arbitrarily small and become arbitrarily large in arbitrarily short time (Theorem~\ref{thm: Taylor sign}). This remains true if we measure the initial perturbation in a much stronger Sobolev norm than the solution at subsequent times.

The latter instability is related to the sign of the normal derivative of the pressure at the free surface. One might expect the overturning of the wave to play a role in the loss of the Taylor sign condition. As it turns out, this condition is already violated at the crest of waves whose profiles are still graphs. On the other hand, we also find waves for which the Taylor sign condition holds on the entire surface and which are spectrally unstable to perturbations of the same period.

Our approach is based on a rigorous enclosure of the eigenvalues of the linearized operator along the whole curve, from the bifurcation point up to the first self-contact. Besides the above instabilities, it provides a detailed description of the unstable spectrum. In particular, we rigorously enclose $74$ branches of eigenvalues along the curve, together with the collisions at which they become unstable (cf.~Section~\ref{subsect: Strategy}). Our approach also allows us to follow the eigenvalues in the Floquet exponent. For irrotational waves, we obtain in this way curves of unstable eigenvalues for localized perturbations, including, away from the origin, the figure eight of the modulational instability up to its collision on the imaginary axis (Theorem~\ref{thm: irrotational}).

\subsection{Presentation of the problem}\label{subsect: Presentation}
Let $\Omega(t)$ denote the region occupied by the fluid in the $(X,Y)$-plane. It is bounded below by a horizontal impermeable bed $Y=0$ and above by a free surface $\mathcal{S}(t)$. We consider an inviscid incompressible fluid of unit density acted upon by gravity and neglect the effects of surface tension. In a frame of reference moving with the speed of the steady wave, the velocity field $\mathbf{U}=(U,V)$ and the pressure $P$ satisfy
\begin{subequations}\label{euler}
	\begin{align}
		\label{incompressibility}
		U_X+V_Y&=0 &&\text{in }\Omega(t),\\
		\label{horizontal momentum}
		U_t+UU_X+VU_Y&=-P_X &&\text{in }\Omega(t),\\
		\label{vertical momentum}
		V_t+UV_X+VV_Y&=-P_Y-g &&\text{in }\Omega(t).
	\end{align}
	Here $g>0$ is the acceleration due to gravity. Writing $(\xi(t,x),\eta(t,x))$ for a parametrization of the free surface, we supplement the Euler equations with the kinematic boundary conditions
	\begin{align}
		\label{kinematic top}
		\xi_x\eta_t-\eta_x\xi_t&=V\xi_x-U\eta_x &&\text{on }\mathcal{S}(t),\\
		\label{kinematic bottom}
		V&=0 &&\text{on }Y=0,
	\end{align}
	and the dynamic boundary condition
	\begin{equation}\label{pressure}
		P=P_{\text{atm}}\qquad\text{on }\mathcal{S}(t),
	\end{equation}
	where $P_{\text{atm}}$ is the constant atmospheric pressure. Finally, we assume that the vorticity
	\begin{equation}\label{vorticity}
		V_X-U_Y=\gamma\qquad\text{in }\Omega(t)
	\end{equation}
\end{subequations}
is constant. We use the sign convention of~\cite{CH} throughout.

For a steady wave the left hand side of \eqref{kinematic top} vanishes, and hence the free surface is a streamline. Normalizing the stream function $\Psi$ to vanish on the bed, we denote its value on $\mathcal{S}$ by $m$ and call $m$ the relative mass flux. As in~\cite{CV,CSV}, we view the fluid domain $\Omega$ as the image of the strip
\begin{equation}\label{strip R}
	\mathcal{R}:=\{(x,y)\in\mathbb{R}^2:0<y<h\}
\end{equation}
under a conformal mapping $X+iY=\xi(x,y)+i\eta(x,y)$. The upper and lower boundaries $\Gamma:=\{y=h\}$ and $\mathcal{B}:=\{y=0\}$ of $\mathcal{R}$ are mapped onto $\mathcal{S}$ and the bed, respectively. We require that increasing $x$ by one period increases $\xi$ by the same amount and leaves $\eta$ unchanged. This fixes the height $h$ of the strip, which is referred to as the \emph{conformal mean depth}. In particular, we can parametrize $\mathcal{S}$ by
\begin{equation*}
	\mathcal{S}=\{(\xi(x,h),\eta(x,h)):x\in\mathbb{R}\}
\end{equation*}
without making any assumption on the sign of $\xi_x$.

Let us now describe the family of waves we will be concerned with. We choose units so that the gravitational acceleration and the wave number are both equal to one. Thus the period is $2\pi$. We fix
\begin{equation*}
	h=2,\qquad \gamma=-5,
\end{equation*}
and take $m$ as our parameter. The laminar solutions are given by
\begin{equation*}
	U=\frac{m}{2}-5+5Y,\qquad V=0,\qquad \mathcal{S}=\{Y=2\}.
\end{equation*}
Denoting by $A$ the horizontal velocity at the surface, the dispersion relation for the fundamental mode reads $A^2=(5A+1)\tanh 2$, see~\cite{CV,CH}. We are interested in the positive root and the corresponding value $\bar{m}$ of the mass flux,
\begin{equation}\label{laminar flow}
	A:=\frac{5}{2}\tanh 2+\sqrt{\frac{25}{4}\tanh^2 2+\tanh 2},
	\qquad \bar{m}:=2A-10.
\end{equation}
In particular, $\bar{m}=0.02492797\ldots$.

By~\cite[Theorems 8.2--8.4]{CH}, a curve of nontrivial waves bifurcates from this laminar flow. We denote by $\mathcal{C}$ the curve including its bifurcation point. Near bifurcation the curve is smoothly parametrized by $\ep:=\sqrt{\bar{m}-m}$. As $m$ decreases from $\bar{m}$, the waves on $\mathcal{C}$ first overturn and subsequently touch themselves above the trough. More precisely, there exist
\begin{equation*}
	m_T\in[-0.8884,-0.8781],\qquad m_1\in[-0.698,-0.6707]
\end{equation*}
such that the profiles are graphs for $m_1<m\leq\bar{m}$ and are overhanging for $m_T<m<m_1$. At $m=m_T$ the two arcs of the free surface come into tangential contact. There are no stagnation points on the free surface along this curve. While the solutions of the equations in conformal variables can be continued as far as $m=-1$, only those with $m_T<m\leq\bar{m}$ correspond to embedded waves.

\subsection{Statement of the main results}
Throughout the paper we consider two-dimensional perturbations which preserve the vorticity. We first look for solutions of the linearized equations having time dependence $e^{\lambda t}$ and which, upon translation by one period in the horizontal direction, are multiplied by $e^{2\pi i\mu}$. We refer to such a solution as a Floquet mode with exponent $\mu$. In particular, the mode grows exponentially in time provided $\operatorname{Re}\lambda>0$. For localized perturbations in $L^2(\mathbb R)$ we use the Floquet--Bloch decomposition with all the exponents $\mu\in(-1/2,1/2]$. A mode with $\mu=0$ is \emph{co-periodic}. For periodic perturbations we fix the volume of fluid and the increment of the velocity potential over a period of the perturbation.

\begin{theorem}\label{thm: spectral instability}
	Every wave on $\mathcal{C}$ with $m_T<m<\bar{m}$ is spectrally unstable. More precisely, we have the following.
	\begin{enumerate}[label=\rm(\roman*),leftmargin=2.2em,itemsep=3pt]
		\item There exists a smooth Floquet mode with
			\begin{equation}\label{growth rate}
				\operatorname{Re}\lambda\geq\min\big\{450(\bar{m}-m),\,1/10\big\}.
			\end{equation}
			Moreover, $\lambda$ belongs to the approximate point spectrum of the linearized surface operator on the line. There also exists a growing perturbation of period $2\pi q$ for some positive integer $q$.
		\item If $m_T<m\leq0.02460$, there exists a smooth co-periodic mode with $\operatorname{Re}\lambda>1/10$.
	\end{enumerate}
\end{theorem}

Let us briefly explain the two terms in \eqref{growth rate}. For the laminar flow, all the eigenvalues lie on the imaginary axis and, by the symmetry $\lambda\mapsto-\overline\lambda$ of the problem, a simple eigenvalue cannot leave it under a small perturbation. Instabilities of small waves therefore arise from collisions of eigenvalues. If two eigenvalues of the laminar flow coincide at a given Floquet exponent, they can leave the imaginary axis as soon as the amplitude is positive, whereas for nearby exponents they first have to collide, at a positive amplitude. For small waves, we choose such an exponent, so that the instability persists all the way to the bifurcation point with a fixed Floquet exponent. The resulting growth rate is of order $\ep^2$, which accounts for the factor $\bar{m}-m$ in the first term. More precisely, we obtain $624.52<\operatorname{Re}\lambda/(\bar m-m)<624.74$ for $0<\bar m-m\leq10^{-16}$ (Proposition~\ref{prop: resonant branch}). In fact, we can follow this same pair of eigenvalues along the whole curve, keeping $\mu$ fixed (Theorem~\ref{thm: fixed exponent}). For $\ep\geq1/20$ we can also take $\mu=1/2$ and obtain a uniform lower bound. In this case the perturbation has twice the period of the wave. We obtain the co-periodic mode in part~(ii) independently. In fact, every nonzero co-periodic eigenvalue also belongs to the approximate point spectrum for localized perturbations (Proposition~\ref{prop: localized}).

For our second result we restrict attention to co-periodic perturbations. Let $\mathbf{n}$ be the outward unit normal to the surface of the steady wave. The quantity $-\partial_{\mathbf{n}}P$ on $\mathcal{S}$ is called the \emph{Taylor coefficient}. We denote by $\mathcal{U}$ the pair consisting of the displacement of the surface in the direction of $\mathbf{n}$ and the trace of the Eulerian variation of the velocity potential, both expressed in the conformal variable $x$. The additive constant in the variation of the potential is chosen so that the latter trace has mean zero.

\Needspace{9\baselineskip}
\begin{theorem}\label{thm: Taylor sign}
	The following assertions hold along $\mathcal{C}$.
	\begin{enumerate}[label=\rm(\roman*),leftmargin=2.2em,itemsep=3pt]
		\item For $m_T<m\leq0.02455$ the Taylor coefficient is strictly negative at the crest. Given any $r,s\in\mathbb{R}$, there exist smooth, real-valued, $2\pi$-periodic solutions $\mathcal{U}_j$ of the linearized equations and positive times $t_j\to0$ such that
			\begin{equation}\label{Hadamard instability}
				\|\mathcal{U}_j(0)\|_{H^r}\longrightarrow0,\qquad
				\|\mathcal{U}_j(t_j)\|_{H^s}\longrightarrow\infty.
			\end{equation}
		\item For $0.02456\leq m\leq\bar{m}$ the Taylor coefficient is strictly positive on the entire free surface. For each such wave and each $T>0$ there exists a constant $C_T$ such that every smooth solution of the linearized equations satisfies
			\begin{equation*}
				\|\mathcal{U}(t)\|_{L^2}\leq C_T\|\mathcal{U}(0)\|_{H^{1/2}},
				\qquad 0\leq t\leq T.
			\end{equation*}
	\end{enumerate}
\end{theorem}

In particular, all of the overhanging waves are unstable in both senses, even with respect to co-periodic perturbations. We point out that the existence of a sequence of solutions satisfying \eqref{Hadamard instability} does not in itself imply the existence of a growing mode. Conversely, for $0.02456\leq m\leq0.02460$ we have both the estimate in Theorem~\ref{thm: Taylor sign}(ii) and an exponentially growing co-periodic mode. There is of course no contradiction here, as the constant in the estimate depends on $T$.

Our approach also applies to irrotational waves. First, using a computer-assisted proof, we establish the existence of three irrotational waves of finite amplitude, with $m=-2.020$, $m=-2.145$ and $m=-2.148$ (Proposition~\ref{prop: irrotational waves}). Then, instead of the amplitude, we vary the Floquet--Bloch exponent $\mu$ and study the evolution of some of their eigenvalues (cf.~Figure~\ref{fig: irrotational}). For a fixed wave, the eigenvalues $\lambda$ of the Floquet modes describe curves as $\mu$ varies, which are contained in the spectrum for localized perturbations (Proposition~\ref{prop: localized}). For small waves in sufficiently deep water, the curve passing through the origin is a figure eight, which corresponds to the modulational instability~\cite{BM,BMV}.

\begin{theorem}\label{thm: irrotational}
	Let $\gamma=0$, $g=1$ and $h=2$. There exist three smooth nontrivial irrotational waves, with $m=-2.020$, $m=-2.145$ and $m=-2.148$, for which the following holds.
	\begin{enumerate}[label=\rm(\roman*),leftmargin=2.2em,itemsep=3pt]
		\item For $m=-2.020$, there exists a continuous family of simple eigenvalues $\lambda(\mu)$ of Floquet modes with exponents $0.001\leq\mu\leq0.3265$, satisfying
			\begin{equation*}
				\operatorname{Re}\lambda(\mu)>5.36\cdot10^{-5},\qquad
				\operatorname{Re}\lambda(\mu)>3.27\cdot10^{-3}\quad\text{for }0.05\leq\mu\leq0.29 .
			\end{equation*}
			Moreover, $\lambda(0.3265)$ and $-\overline{\lambda(0.3265)}$ can be continued as a pair of eigenvalues up to $\mu=0.327$, and they coincide for some $\mu\in(0.32665,0.32666)$.
		\item For $m=-2.145$, there exists a continuous family of simple eigenvalues $\lambda(\mu)$ of Floquet modes with exponents $0.0532\leq\mu\leq1/2$, satisfying
			\begin{equation*}
				\operatorname{Re}\lambda(\mu)>5\cdot10^{-3},\qquad
				\operatorname{Re}\lambda(\mu)>0.1246\quad\text{for }0.4\leq\mu\leq1/2 .
			\end{equation*}
			Moreover, $\lambda(1/2)$ is real, with $0.1276<\lambda(1/2)<0.1377$. On the other hand, $\lambda(0.0532)$ and $-\overline{\lambda(0.0532)}$ can be continued as a pair of eigenvalues down to $\mu=0.0525$, and they coincide for some $\mu\in(0.0528,0.0529)$.
		\item For $m=-2.148$, there exists a continuous family of simple eigenvalues $\lambda(\mu)$ of Floquet modes with exponents $0\leq\mu\leq1/2$, satisfying $\operatorname{Re}\lambda(\mu)>0.1049$. Moreover, $\lambda(0)$ and $\lambda(1/2)$ are real, with $0.1049<\lambda(0)<0.1130$ and $0.1839<\lambda(1/2)<0.2000$.
	\end{enumerate}
	In all cases, the Floquet modes are smooth and $\lambda(\mu)$ belongs to the approximate point spectrum of the linearized surface operator on the line.
\end{theorem}

Using the symmetries of the problem, part~(i) encloses the figure eight of Figure~\ref{fig: irrotational}$(a)$ for $0.001\leq|\mu|\leq0.3265$, and its two arcs in the upper half-plane collide on the imaginary axis for some $\mu\in(0.32665,0.32666)$. In particular, the instability holds for a whole interval of Floquet exponents, and we obtain localized solutions of the linearized equations whose $L^2(\mathbb R)$ norm grows at least like $e^{\alpha t}$, with $\alpha=3.27\cdot10^{-3}$ (cf.~Section~\ref{subsect: irrotational}). In part~(ii), the curve of Figure~\ref{fig: irrotational}$(b)$ leaves the imaginary axis for some $\mu\in(0.0528,0.0529)$ and meets the real axis at $\mu=1/2$. In particular, there exists a growing perturbation of twice the period. In part~(iii), we obtain two closed curves of eigenvalues, which are symmetric about the imaginary axis and disjoint from it (cf.~Figure~\ref{fig: irrotational}$(c)$). Since $\lambda(0)>0$, this wave is also unstable with respect to co-periodic perturbations. Finally, the heights $H$ of the three waves satisfy $0.0716<H/(2\pi)<0.0717$, $0.1293<H/(2\pi)<0.1294$ and $0.1312<H/(2\pi)<0.1313$, respectively.

\begin{figure}[tbhp]
	\centering
	\begin{tikzpicture}[font=\small,line cap=round,line join=round]
	\begin{scope}[x=.925cm,y=.925cm]
	  \begin{scope}
	  \clip (-4,0) rectangle (4,6);
	  \def\crestpath{{
	(0.00000,5.71992) (0.19546,5.71351) (0.38949,5.69440) (0.58073,5.66290) (0.76787,5.61953)
	(0.94972,5.56499) (1.12525,5.50010) (1.29356,5.42582) (1.45393,5.34318) (1.60583,5.25324)
	(1.74888,5.15712) (1.88286,5.05587) (2.00770,4.95053) (2.12345,4.84209) (2.23029,4.73145)
	(2.32846,4.61946) (2.41829,4.50685) (2.50016,4.39429) (2.57447,4.28235) (2.64168,4.17153)
	(2.70224,4.06225) (2.75659,3.95485) (2.80520,3.84963) (2.84851,3.74681) (2.88693,3.64655)
	(2.92087,3.54900) (2.95073,3.45424) (2.99411,3.29576) (3.02789,3.14605) (3.05363,3.00504)
	(3.07267,2.87251) (3.08617,2.74813) (3.09513,2.63153) (3.10039,2.52231) (3.10267,2.42003)
	(3.10258,2.32426) (3.10061,2.23459) (3.09720,2.15062) (3.09270,2.07194) (3.08740,1.99819)
	(3.08156,1.92904) (3.07537,1.86415) (3.06900,1.80322) (3.06258,1.74598) (3.05623,1.69217)
	(3.05004,1.64154) (3.04408,1.59389) (3.03840,1.54899)
	  }}
	  \def\adjacentpath{{
	(3.24479,1.54899) (3.24109,1.57817) (3.23727,1.60850) (3.23333,1.64006) (3.22929,1.67288)
	(3.22517,1.70705) (3.22099,1.74262) (3.21678,1.77966) (3.21257,1.81824) (3.20839,1.85844)
	(3.20428,1.90034) (3.20029,1.94401) (3.19647,1.98956) (3.19286,2.03706) (3.18955,2.08662)
	(3.18661,2.13834) (3.18411,2.19232) (3.18215,2.24866) (3.18084,2.30749) (3.18030,2.36891)
	(3.18066,2.43304) (3.18208,2.50001) (3.18472,2.56993) (3.18878,2.64292) (3.19446,2.71911)
	(3.20200,2.79862) (3.21166,2.88155) (3.22374,2.96800) (3.23856,3.05808) (3.25648,3.15186)
	(3.27788,3.24939) (3.30321,3.35070) (3.33292,3.45580) (3.36753,3.56463) (3.40759,3.67712)
	(3.45368,3.79310) (3.50642,3.91236) (3.56648,4.03460) (3.63451,4.15941) (3.71122,4.28629)
	(3.79727,4.41462) (3.89333,4.54364) (4.00000,4.67244)
	  }}
	  \def\troughpath{{
	(3.03840,1.54899) (3.02923,1.47622) (3.02124,1.41049) (3.01453,1.35103) (3.00912,1.29715)
	(3.00502,1.24825) (3.00220,1.20381) (3.00063,1.16340) (3.00024,1.12662) (3.00098,1.09313)
	(3.00277,1.06263) (3.00554,1.03487) (3.00922,1.00961) (3.01375,0.98666) (3.01905,0.96584)
	(3.02506,0.94701) (3.03171,0.93002) (3.03894,0.91476) (3.04669,0.90112) (3.05491,0.88903)
	(3.06354,0.87839) (3.07254,0.86916) (3.08184,0.86126) (3.09140,0.85465) (3.10119,0.84929)
	(3.11114,0.84516) (3.12122,0.84223) (3.13139,0.84047) (3.14159,0.83989) (3.15218,0.84052)
	(3.16272,0.84240) (3.17316,0.84556) (3.18346,0.85001) (3.19357,0.85578) (3.20344,0.86290)
	(3.21301,0.87142) (3.22224,0.88140) (3.23106,0.89289) (3.23942,0.90599) (3.24726,0.92077)
	(3.25451,0.93735) (3.26110,0.95584) (3.26698,0.97638) (3.27205,0.99914) (3.27625,1.02429)
	(3.27950,1.05204) (3.28172,1.08265) (3.28284,1.11637) (3.28277,1.15353) (3.28144,1.19450)
	(3.27878,1.23970) (3.27476,1.28960) (3.26932,1.34478) (3.26248,1.40588) (3.25427,1.47366)
	(3.24479,1.54899)
	  }}
	  \fill[black!12] (-.02,0) rectangle (.02,5.718);
	  \foreach \side in {-1,1}{
	    \begin{scope}[xscale=\side]
	      \edef\usepath{\noexpand\fill[black!12] (0,0) -- (0,5.71992) -- plot[smooth] coordinates \crestpath -- plot[smooth] coordinates \troughpath -- plot[smooth] coordinates \adjacentpath -- (4,0)--cycle;}\usepath
	      \edef\usepath{\noexpand\draw[thick,dash pattern=on 3pt off 2pt] plot[smooth] coordinates \crestpath;}\usepath
	      \edef\usepath{\noexpand\draw[thick] plot[smooth] coordinates \troughpath;}\usepath
	      \edef\usepath{\noexpand\draw[thick,dash pattern=on 3pt off 2pt] plot[smooth] coordinates \adjacentpath;}\usepath
	    \end{scope}
	  }
	  \end{scope}
	  \draw[thin,->] (-4.1,0)--(4.14,0) node[below,inner sep=2pt] {$X$};
	  \draw[thin,->] (-4,0)--(-4,6.25) node[above] {$Y$};
	  \foreach \u/\s in {-3.14159/{-\pi},0/0,3.14159/\pi}
	    \draw (\u,0)--++(0,-.075) node[below,inner sep=2pt] {$\s$};
	  \foreach \u in {2,4,6}
	    \draw (-4,\u)--++(-.075,0) node[left,inner sep=2pt] {$\u$};
	\end{scope}
	\begin{scope}[shift={(8.85cm,2.775cm)},x=.225cm,y=.02523cm]
	  \draw[thin,black!50] (-16,0)--(16,0) (0,-110)--(0,110);
	  \draw[thin] (-16,-110) rectangle (16,110);
	  \foreach \u in {-10,0,10}
	    \draw (\u,-110)--++(0,-2.5) node[below,inner sep=2pt] {$\u$};
	  \foreach \u in {-100,-50,0,50,100}
	    \draw (-16,\u)--++(-.3,0) node[left,inner sep=2pt] {$\u$};
	  \node[above] at (0,110) {$\operatorname{Im}\lambda$};
	  \node[below,inner sep=2pt] at (15,-112.5) {$\operatorname{Re}\lambda$};
	  \foreach \sx in {-1,1} \foreach \sy in {-1,1}{
	    \begin{scope}[xscale=\sx,yscale=\sy]
	      \foreach \x/\y in {
	        2.63973/2.27732,3.82199/5.85719,4.67877/9.54576,5.37060/13.25210,
	        5.95397/16.96680,6.45723/20.68919,6.89638/24.42122,7.28104/28.16708,
	        7.61772/31.93455,7.91381/35.73770,8.18871/39.59951,8.49766/43.53330,
	        8.90246/47.47610,9.36129/51.34513,9.80996/55.14546,10.22917/58.90557,
	        10.61867/62.64335,10.98203/66.36824,11.32282/70.08535,11.64400/73.79761,
	        11.94786/77.50681,12.23623/81.21415,12.51050/84.92045,12.77178/88.62636,
	        13.02093/92.33241,13.25862/96.03911,13.48537/99.74694,13.70155/103.45645
	      } \fill (\x,\y) circle[radius=1.13pt];
	    \end{scope}
	  }
	  \foreach \y in {-45.0683,45.0683}
	    \draw[fill=white,semithick] (0,\y) ++(0,2.4pt) -- ++(2.4pt,-2.4pt)
	          -- ++(-2.4pt,-2.4pt) -- ++(-2.4pt,2.4pt) -- cycle;
	  \draw[fill=white,semithick] (0,0) circle[radius=2pt];
	\end{scope}
	\end{tikzpicture}
	\caption{An overhanging wave with $m=-0.85$ (left) and an approximation of a portion of its co-periodic spectrum in the complex plane (right). The fluid is shaded and the arcs on which the Taylor coefficient is negative are dashed. The diamonds indicate nonzero points on the imaginary axis and the circle denotes the origin.}\label{fig:spectrum}
\end{figure}
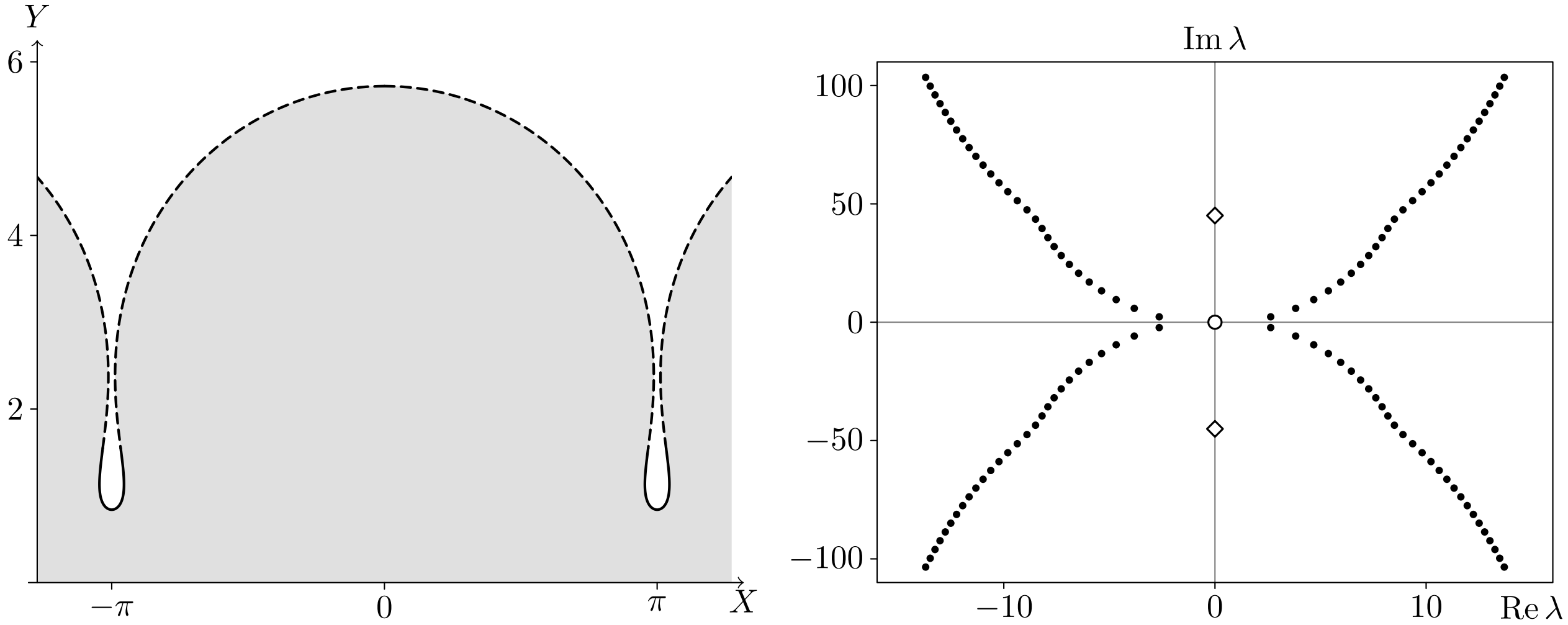

\subsection{Strategy of the proofs and further results}\label{subsect: Strategy}
Our proofs combine analytical arguments with computer-assisted proofs. First, we reformulate the problem on the upper boundary of a strip, using a conformal map as in~\cite{CV,CSV,CH}. Although the conformal mean depth is fixed along the curve of steady waves, a perturbation preserving the volume of fluid need not preserve it. Taking this variation into account, we obtain a Hamiltonian system for the normal displacement of the surface and a modification of the velocity potential, whose two coefficients are related to the tangential velocity and to the Taylor coefficient.

Then, we look for Floquet modes and write the eigenvalue problem on Fourier coefficients. Its coefficients only involve first derivatives of the steady wave, which are controlled by the constructive existence proofs of~\cite{CH}. Following~\cite{Cad25,vdAC}, we pseudo-diagonalize a shifted inverse of the corresponding operator, and we enclose its eigenvalues thanks to a generalized Gershgorin circle theorem for compact operators on $\ell^1$ (see also~\cite{FL,PBRT}). As in~\cite{BCZ}, the Gershgorin disks are enclosed all at once using an approximate inverse made of a finite matrix and an explicit tail. This provides the eigenvalues together with their multiplicities. Using two radii, we then follow the eigenvalues continuously along the curve, similarly as for the gluing of the branch in~\cite{CH}, and we enclose the collisions of eigenvalues. The same approach applies to the irrotational waves of Theorem~\ref{thm: irrotational}, for which we follow an unstable eigenvalue in the Floquet exponent. All the bounds are evaluated rigorously using interval arithmetic.

The main difficulty arises close to the bifurcation point, where the growth rate tends to zero, so that no enclosure of fixed size can separate the eigenvalue from the imaginary axis. At the Floquet exponent where two eigenvalues of the laminar flow coincide, the growth rate is exactly of order $\bar m-m$, and we factor it out from the equations themselves. This gives a problem which is regular at the bifurcation point, so that the same Gershgorin argument applies on a compact interval containing it. For this, the two eigenvalues have to coincide exactly, since otherwise their separation would blow up after the rescaling. Finally, the Hadamard instability follows from a general criterion (Theorem~\ref{thm: Hadamard instability}). As soon as the Taylor coefficient is negative somewhere, we construct approximate eigenvectors concentrated where it is negative. In order to obtain exact solutions, we prove that the generalized eigenvectors of the linearized operator are complete, so that we do not need the existence of a solution operator. The sign of the Taylor coefficient along the curve is then determined using the enclosures of~\cite{CH}.

In addition to Theorems~\ref{thm: spectral instability} and~\ref{thm: Taylor sign}, our approach provides a detailed description of the unstable spectrum along the curve. First, the eigenvalue bifurcating from the resonance can be followed at fixed Floquet exponent along the whole curve (Theorem~\ref{thm: fixed exponent}). Then, for co-periodic and antiperiodic perturbations, we follow nine pairs of eigenvalues each, starting from the laminar flow. For each pair, we enclose a collision in an interval of length $10^{-5}$ in the amplitude and, shortly after this interval, the eigenvalues form a quadruplet off the imaginary axis (Theorem~\ref{thm: additional frequencies}). Together with Theorem~\ref{thm: fixed exponent}, we rigorously enclose $74$ branches of eigenvalues along the whole curve, counted with multiplicity. Interestingly, the growth rate along such a family need not be monotone in the amplitude (Corollary~\ref{cor: nonmonotone growth}).

Finally, the approximate co-periodic spectrum of the overhanging wave of Figure~\ref{fig:spectrum} suggests that, ordering the eigenvalues in the first quadrant by increasing imaginary part, their imaginary parts are nearly equally spaced and the real part of the $j$th eigenvalue grows like $\sqrt{j}$. This is reminiscent of the approximate eigenvectors of Lemma~\ref{lem: approximate eigenvectors}, for which $\operatorname{Re}\lambda_n\asymp\sqrt n$ and $|\lambda_n|\asymp n$.

\subsection{Historical considerations}
The instability of periodic gravity waves has received considerable attention since the work of Benjamin and Feir~\cite{BF} on the modulational instability of small-amplitude waves in deep water.
This instability was proved by Bridges and Mielke~\cite{BM} in finite depth and by Nguyen and Strauss~\cite{NS} in deep water, and Berti, Maspero and Ventura~\cite{BMV} described the figure eight formed by the unstable eigenvalues in finite depth.
These results hold for small amplitudes and Floquet exponents close to zero, whereas Theorem~\ref{thm: irrotational} concerns waves of finite amplitude and a whole interval of Floquet exponents (see also the numerical computations of Deconinck and Oliveras~\cite{DO} and of Byrnes et al.~\cite{ByrnesEtAl2026}).
For waves with constant vorticity in finite depth, criteria for modulational instability have been obtained by Fan and Sun~\cite{FanSun2026} and by Chen and Nguyen~\cite{ChenNguyen2026} (see also the earlier work of Thomas, Kharif and Manna~\cite{ThomasKharifManna2012} using a nonlinear Schr\"odinger equation).
Another source of instability, of particular relevance to the present paper, is the coincidence of two nonzero frequencies of the problem linearized about a laminar flow.
For small-amplitude waves this mechanism has been studied by Hur and Yang~\cite{HY} in the irrotational case (see also~\cite{BertiEtAl2024Isolas}) and by Hsiao, Hur and Yang~\cite{HHY} for constant vorticity.
The latter authors consider in particular resonances of order two, such as the one between modes $18$ and $20$ in Lemma~\ref{lem: resonance}.
More recently, Rodrigues, Sun and Yang~\cite{RSY} have proved a generic spectral instability result for irrotational Stokes waves of arbitrary amplitude in finite depth.

For waves of finite amplitude with constant vorticity, the stability problem has been studied numerically by Francius and Kharif~\cite{FranciusKharif2017} in finite depth and by Murashige and Choi~\cite{MurashigeChoi2020} in deep water.
In the absence of gravity and surface tension, Blyth and P\u{a}r\u{a}u~\cite{BlythParau2022} considered a family of exact solutions in deep water which includes waves with overhanging profiles.
Their computations indicate instability at every nonzero amplitude.

The Hadamard instability in Theorem~\ref{thm: Taylor sign} is of a different nature, and is related to the sign of the normal pressure gradient, whose role in the stability of a fluid interface goes back to Taylor~\cite{Taylor}.
For the question of well-posedness of the free boundary problem for the Euler equations we refer in particular to Ebin~\cite{Ebin} and Lindblad~\cite{Lindblad}.
Here the adverse sign need only occur at a single point of the surface of a steady wave.
A difficulty in using it to prove~\eqref{Hadamard instability} is that one cannot assume the existence of a solution operator for the very problem one wishes to show is ill-posed.
Strauss and Wheeler~\cite{StraussWheeler2016} proved that for an overhanging periodic wave without stagnation points on the free surface, the Taylor coefficient is necessarily negative somewhere on the surface.
In view of Theorem~\ref{thm: Hadamard instability} and Remark~\ref{rem: conformal modulus}, this already gives~\eqref{Hadamard instability} for the overhanging waves on $\mathcal C$ prior to self-contact.
In Theorem~\ref{thm: Taylor sign} we show that the Taylor coefficient is negative at the crest of all these waves and of many waves whose profiles are still graphs.

In the rotational case even the geometry of the underlying steady wave can change considerably with the amplitude.
The computations of Dyachenko and Hur~\cite{DH} exhibit periodic waves with overhanging profiles.
The possibility of such profiles, and of self-contact above the trough, arises naturally in the global bifurcation theory of Constantin, Strauss and V\u{a}rv\u{a}ruc\u{a}~\cite{CSV}.
An important feature of the conformal mapping used there and in~\cite{CV} is that it remains applicable when the surface ceases to be a graph.
A related formulation for solitary waves was developed in~\cite{HW} (see also~\cite{DavilaEtAl2026} for the construction of overhanging solitary waves).
In the periodic setting, Hur and Wheeler~\cite{HurWheeler2022} proved the existence of overhanging and touching waves in infinite depth for small gravity.
For sufficiently small values of the dimensionless gravity parameter, Gon\c{c}alves~\cite{Goncalves2026} obtained continuous curves joining a laminar flow to a touching wave, both in infinite depth and in sufficiently large finite depth.
Here the estimates in~\cite{CH} allow us to follow a particular curve through the change in geometry.
This is what enables us to keep all of the physical parameters fixed in Theorem~\ref{thm: spectral instability} and to exclude exceptional amplitudes.

More generally, our approach belongs to the field of computer-assisted proofs (CAPs) in PDEs, see~\cite{GS,vdBL,NPW} and the references therein.
In particular, eigenvalues of differential operators can be enclosed using homotopy methods~\cite{Plum91,BMPW}, finite element methods~\cite{Liu15}, the validation of eigenpairs as solutions of a zero-finding problem~\cite{BC18,LMJ20,CadW}, or generalized Gershgorin theorems combined with an approximate diagonalization~\cite{FL,GSO,vdBW21,Cad25,PBRT,BCZ}, which enclose several eigenvalues at once, together with their multiplicities.
Such enclosures are at the core of computer-assisted stability analyses, for instance of shear flows~\cite{LP,WPN,WNPN11}, viscous shock profiles~\cite{BZ}, traveling pulses~\cite{AK15}, solitary waves~\cite{CLN,CadW,vdAC} and periodic orbits~\cite{CL13,JLM17,Cad26b}, and they recently led to the non-uniqueness of Leray--Hopf solutions of the Navier--Stokes equations~\cite{HWY,CIJP}.
Our enclosure of the spectrum follows similar ideas developed in~\cite{Cad25,vdAC,BCZ}.
In particular, we derive a novel computer-assisted approach, based on a generalized Gershgorin theorem, for enclosing the spectrum of the linearization of quasi-linear and hyperbolic equations.

\subsection{Outline of the paper}
In Section~\ref{sect: Formulation}, we reformulate the water wave problem in a strip whose height may vary. In Section~\ref{sect: Linearization}, we linearize about a steady wave and derive a Hamiltonian system for two functions on the surface. In Section~\ref{sect: Hadamard instability}, we prove the criterion for Hadamard instability, which applies to a general smooth steady wave satisfying the nondegeneracy conditions stated below. We return to the curve $\mathcal{C}$ in Section~\ref{sect: Spectral problem} and derive the equations for a Floquet mode on Fourier coefficients. In Section~\ref{sect: Existence of an unstable eigenvalue}, we present our computer-assisted approach based on a generalized Gershgorin circle theorem. In Section~\ref{sect: Verification}, we apply it along the curve, after dividing out the appropriate powers of the amplitude close to the bifurcation point, we complete the proofs of Theorems~\ref{thm: spectral instability} and~\ref{thm: irrotational}, and we prove the further results described above. Finally, in Section~\ref{sect: Taylor sign}, we determine the sign of the Taylor coefficient along the curve, proving Theorem~\ref{thm: Taylor sign}.

\subsection{Notation}
We write $\mathbb{T}:=\mathbb{R}/2\pi\mathbb{Z}$ and denote the mean of a periodic function $f$ and its projection onto the functions of mean zero by
\begin{equation*}
	[f]:=\frac{1}{2\pi}\int_{-\pi}^{\pi}f(x)\,dx,\qquad
	P_0f:=f-[f],
\end{equation*}
respectively. Our convention for Fourier coefficients is $\widehat{f}(j)=[f(x)e^{-ijx}]$. We write $H^s$ for the usual $L^2$-based Sobolev space on $\mathbb{T}$ unless the domain is indicated otherwise, and $H^s_0$ for its closed subspace of functions of mean zero. For pairs of functions we use this notation componentwise. On functions of mean zero, $\partial_x^{-1}$ denotes the periodic primitive having mean zero.

We use upper case letters $(X,Y)$ for the physical coordinates and lower case letters $(x,y)$ for the conformal coordinates. When there is no danger of confusion we use the same letter for a function in the strip and for its trace on $\Gamma$. In particular, $\eta(x)$ will frequently stand for $\eta(x,h)$.

\section{Formulation}\label{sect: Formulation}
In this section we reformulate \eqref{euler} as a system of equations on the upper boundary of a strip. We will be particularly interested in how the height of the strip changes as the fluid moves. For the time being we allow $g>0$ and $\gamma\in\mathbb{R}$ to be arbitrary and consider motions of period $2\pi$.

\subsection{Stream function formulation}
In view of \eqref{incompressibility} and \eqref{kinematic bottom} we can introduce a stream function $\Psi$ satisfying
\begin{equation*}
	\Psi_X=-V,\qquad \Psi_Y=U,\qquad \Psi=0\quad\text{on }Y=0.
\end{equation*}
By \eqref{vorticity} we have $\Delta\Psi=-\gamma$, and hence the function $Z:=\Psi+\tfrac{1}{2}\gamma Y^2$ is harmonic. We denote by $\Phi$ a harmonic conjugate of $Z$ chosen so that $\Phi+iZ$ is holomorphic in $\Omega(t)$. Here and in what follows we work in the full fluid domain before identifying points a period apart. In particular, the velocity field is given by
\begin{equation}\label{velocity potential}
	(U,V)=(\Phi_X-\gamma Y,\Phi_Y)=(Z_Y-\gamma Y,-Z_X).
\end{equation}
Notice that $Z$ is periodic by our normalization of $\Psi$ on the bed. In the case of $\Phi$ we can only conclude from the periodicity of its gradient that
\begin{equation*}
	\kappa(t):=\frac{\Phi(t,X+2\pi,Y)-\Phi(t,X,Y)}{2\pi}
\end{equation*}
is independent of $(X,Y)$.

To see that $\kappa$ is in fact independent of $t$ as well, we substitute \eqref{velocity potential} into the momentum equations \eqref{horizontal momentum}--\eqref{vertical momentum}. The acceleration is the gradient of $\Phi_t+\tfrac{1}{2}|\nabla\Phi|^2-\gamma Y\Phi_X+\gamma Z$, and thus Bernoulli's law takes the form
\begin{equation}\label{bernoulli}
	\Phi_t+\tfrac{1}{2}|\nabla\Phi|^2-\gamma Y\Phi_X+\gamma Z+gY+P=E(t).
\end{equation}
Since all the other terms in \eqref{bernoulli} are periodic, $\Phi_t$ is periodic, giving $\dot{\kappa}=0$. We are still free to add a function of time to $\Phi$ if we make the corresponding change in $E$. Evaluating \eqref{bernoulli} on the free surface and using \eqref{pressure}, we obtain
\begin{equation}\label{dynamic}
	\Phi_t+\tfrac{1}{2}(U^2+V^2)+\gamma\Psi+gY=E(t)-P_{\text{atm}}.
\end{equation}
We emphasize that the time derivative of $\Phi$ in \eqref{dynamic} is taken at fixed physical coordinates \emph{before} restricting to the free surface.

\subsection{Conformal mapping}
We next introduce the time-dependent analogue of the mapping in Section~\ref{subsect: Presentation}. For each $t$ we let
\begin{equation*}
	\Upsilon(t,x+iy):=\xi(t,x,y)+i\eta(t,x,y)=X+iY
\end{equation*}
map the strip $\mathcal{R}(t)$ in \eqref{strip R}, now of height $h(t)$, conformally onto $\Omega(t)$. We require $\Upsilon(t,\Gamma(t))=\mathcal{S}(t)$, $\Upsilon(t,\mathcal{B})=\{Y=0\}$ and
\begin{equation}\label{periodicity}
	\xi(t,x+2\pi,y)=\xi(t,x,y)+2\pi,\qquad
	\eta(t,x+2\pi,y)=\eta(t,x,y).
\end{equation}
We consider smooth motions for which the conformal map is regular up to the boundary, so that $\Upsilon_x\neq0$ in $\overline{\mathcal{R}(t)}$. In view of the Cauchy--Riemann equations $\xi_x=\eta_y$, $\xi_y=-\eta_x$, its Jacobian is $J:=|\Upsilon_x|^2=\xi_x^2+\eta_x^2$.

For the velocity potential and the modified stream function in the strip we write
\begin{equation*}
	\phi:=\Phi\circ\Upsilon,\qquad
	\zeta:=Z\circ\Upsilon=\Psi\circ\Upsilon+\tfrac{1}{2}\gamma\eta^2.
\end{equation*}
The advantage of working with $\zeta$ is that, like $\eta$, it is harmonic in the strip. Indeed, $\phi+i\zeta$ is holomorphic and
\begin{equation}\label{zeta}
	\phi_x=\zeta_y,\qquad \phi_y=-\zeta_x,\qquad
	\zeta(t,x,0)=0.
\end{equation}
Expressing \eqref{velocity potential} in terms of these functions, we obtain
\begin{equation}\label{velocity conformal}
	\mathbf{U}(t,\xi,\eta)=
	\left(\frac{\xi_x\phi_x+\eta_x\zeta_x}{J}-\gamma\eta,\
	\frac{\eta_x\phi_x-\xi_x\zeta_x}{J}\right).
\end{equation}

It follows from \eqref{periodicity} and the definition of $\kappa$ that $[\eta_y]=[\xi_x]=1$ and $[\zeta_y]=[\phi_x]=\kappa$ at every height in the strip. Integrating from $\mathcal{B}$ to $\Gamma(t)$ we conclude that
\begin{equation}\label{eq: means}
	[\eta]=h(t),\qquad [\zeta]=\kappa h(t)\qquad\text{on }\Gamma(t).
\end{equation}
The first of these identities explains the terminology conformal mean depth. On the other hand, an application of Green's theorem shows that the volume of fluid in one period is
\begin{equation*}
	\int_{-\pi}^{\pi}\eta\,\xi_x\,dx.
\end{equation*}
This formula holds even when the surface is overhanging. In particular, conservation of volume does not give us conservation of the mean in \eqref{eq: means}.

\subsection{The steady problem}
Before proceeding with the time-dependent problem, let us see how the formulation of~\cite{CH} arises in these variables. For a steady flow we can take $\Phi$ to be independent of $t$. Since $\Psi=m$ on $\mathcal{S}$, setting $Q:=2(E-P_{\text{atm}}-\gamma m)$ in \eqref{dynamic} gives $U^2+V^2=Q-2gY$ there. Moreover, $\zeta_x=\gamma\eta\eta_x$ on $\Gamma$, and \eqref{velocity conformal} reduces to
\begin{equation*}
	\mathbf{U}(\xi,\eta)=
	\frac{\zeta_y-\gamma\eta\eta_y}{J}\,(\xi_x,\eta_x)
	\qquad\text{on }\Gamma.
\end{equation*}
Combining these observations, we arrive at the following elliptic system for $\eta$ and $\zeta$,
\begin{subequations}\label{eq: equations for zeta and eta}
	\begin{align}
		\label{harmonic functions}
		\Delta\eta=\Delta\zeta&=0 &&\text{in }\mathcal{R},\\
		\label{steady kinematic}
		\zeta-\tfrac{\gamma}{2}\eta^2&=m &&\text{on }\Gamma,\\
		\label{steady dynamic boundary condition}
		(\zeta_y-\gamma\eta\eta_y)^2&=(Q-2g\eta)(\eta_x^2+\eta_y^2) &&\text{on }\Gamma,\\
		\label{steady bottom}
		\eta=\zeta&=0 &&\text{on }\mathcal{B}.
	\end{align}
\end{subequations}
As in the solitary wave problem~\cite{HW}, solving for $\eta$ determines $\xi$ up to an additive constant, which we fix here by requiring $[\xi-x]=0$. The waves in~\cite{CH} are symmetric, with $\eta$ and $\zeta$ even in $x$ and, for the nontrivial waves, a crest at $x=0$. No symmetry will be required of the perturbations.

We will make frequent use of the inequalities
\begin{equation}\label{nondegeneracy}
	\inf_{\overline{\mathcal{R}}}(\eta_x^2+\eta_y^2)>0,\qquad
	\inf_\Gamma(Q-2g\eta)>0,
\end{equation}
which hold along the curve under consideration by~\cite[Theorems 8.2--8.4 and their proofs]{CH}. The first guarantees that the conformal map is locally invertible up to the boundary, while the second rules out stagnation points on the free surface. In order to recover a solution of the physical problem we also need the height of the surface to be positive and the map to be one-to-one on the closed strip. It is for this last reason that we restrict our instability results to waves preceding the first self-contact.

\subsection{The periodic Hilbert transform}\label{subsect: Hilbert transform}
We now return to the time-dependent problem. Our first task is to express the traces of $\xi$ and $\phi$ in terms of those of $\eta$ and $\zeta$, respectively. We record the relevant facts for a strip of arbitrary height $h>0$, bearing in mind that we will subsequently take $h=h(t)$.

Given a smooth periodic function $w$, let $W$ solve the mixed boundary value problem
\begin{equation}\label{elliptic mixed}
	\Delta W=0\quad\text{in }\mathcal{R},\qquad
	W(x,h)=w(x),\qquad W_y(x,0)=0.
\end{equation}
We choose $L$ so that $W+iL$ is holomorphic and $L=c_0$ on $\mathcal{B}$, where $c_0$ is a constant. Separating variables and using the Cauchy--Riemann equations yields
\begin{equation*}
	\begin{aligned}
		W(x,y)&=\sum_{k\in\mathbb{Z}}\widehat{w}(k)
		\frac{\cosh(ky)}{\cosh(kh)}e^{ikx},\\
		L(x,y)&=c_0+\sum_{k\neq0}i\widehat{w}(k)
		\frac{\sinh(ky)}{\cosh(kh)}e^{ikx}.
	\end{aligned}
\end{equation*}
Thus $L(x,h)=c_0-\mathcal{H}_hw(x)$, where our conventions for the Hilbert transform and its inverse are
\begin{equation}\label{eq: hilbert symbol}
	\mathcal{H}_he^{ikx}:=-i\tanh(kh)e^{ikx},\qquad
	\mathcal{H}_h^{-1}e^{ikx}:=i\coth(kh)e^{ikx}\quad(k\neq0).
\end{equation}
We set both operators equal to zero on constants, so that $\mathcal{H}_h^{-1}\mathcal{H}_h=\mathcal{H}_h\mathcal{H}_h^{-1}=P_0$. Both are skew-adjoint on $L^2$ and bounded on each $H^s$. For later use we note that their derivatives with respect to $h$ also vanish on constants and satisfy, for $k\neq0$,
\begin{equation}\label{eq: depth derivatives}
	\begin{aligned}
		(\partial_h\mathcal{H}_h)e^{ikx}&=-ik\operatorname{sech}^2(kh)e^{ikx},\\
		(\partial_h\mathcal{H}_h^{-1})e^{ikx}&=-ik\operatorname{csch}^2(kh)e^{ikx}.
	\end{aligned}
\end{equation}

We apply the above calculation to the two periodic holomorphic functions $\Upsilon-(x+iy)$ and $\phi+i\zeta-\kappa(x+iy)$, both of which are real on $\mathcal{B}$. Letting $\phi^\circ:=\phi-\kappa x$ be the periodic part of the potential, we find on $\Gamma(t)$ that
\begin{align}
	\label{surface coordinates}
	\eta&=h-\mathcal{H}_h(\xi-x),& \xi&=x+[\xi-x]-\mathcal{H}_h^{-1}P_0\eta,\\
	\label{harmonic conjugates}
	\zeta&=\kappa h-\mathcal{H}_h\phi^\circ,& \phi^\circ&=[\phi^\circ]-\mathcal{H}_h^{-1}P_0\zeta.
\end{align}
In particular, differentiating in $x$ gives
\begin{equation}\label{eq: derivatives traces}
	\xi_x=1-\mathcal{H}_h^{-1}\eta_x,\qquad
	\phi_x=\kappa-\mathcal{H}_h^{-1}\zeta_x.
\end{equation}

\subsection{The kinematic boundary condition}
We would like to use \eqref{kinematic top} to determine the evolution of the conformal map. Since the upper edge of the strip moves, we must first specify what is meant by differentiating this map with respect to time. For functions in the strip we take the derivative at fixed $x$ and $y-h(t)$, that is, we write
\begin{equation}\label{moving boundary}
	f_t:=\left.\frac{\partial f}{\partial t}\right|_{x,y}
	+\dot{h}\,f_y .
\end{equation}
In particular, on $\Gamma(t)$ the subscript $t$ gives the ordinary time derivative of the trace $f(t,x,h(t))$. This convention amounts to translating the strip vertically so as to fix its upper edge. It leaves the time derivative of a holomorphic function holomorphic. For functions of the physical variables we continue to differentiate at fixed $(X,Y)$.

The outward unit normal to $\mathcal{S}(t)$ is $\mathbf{n}:=(-\eta_x,\xi_x)/\sqrt{J}$. By \eqref{kinematic top} and \eqref{velocity conformal} we have
\begin{equation}\label{kin1}
	\xi_x\eta_t-\eta_x\xi_t
	=\mathbf{U}(t,\xi,\eta)\cdot(-\eta_x,\xi_x)
	=-\zeta_x+\gamma\eta\eta_x .
\end{equation}
The right hand side of \eqref{kin1} determines only the normal component of the velocity of the parametrization. To recover the tangential component as well, set
\begin{equation*}
	\mathcal{W}:=\frac{\zeta_x-\gamma\eta\eta_x}{J},\qquad
	F:=\frac{\xi_x\xi_t+\eta_x\eta_t}{J}.
\end{equation*}
It follows from \eqref{kin1} that $F-i\mathcal{W}$ is the trace on $\Gamma(t)$ of the periodic holomorphic function $\Upsilon_t/\Upsilon_x$. On $\mathcal{B}$ we have $\eta(t,x,0)=0$, so that \eqref{moving boundary} gives $\eta_t=\dot{h}\,\eta_y$ there. Using $\eta_x=0$ and $\eta_y=\xi_x$ we obtain
\begin{equation*}
	\operatorname{Im}\frac{\Upsilon_t}{\Upsilon_x}=\dot{h}
	\qquad\text{on }\mathcal{B}.
\end{equation*}
As the mean of the imaginary part of a periodic holomorphic function is independent of the height, we have proved that
\begin{equation}\label{eq: depth evolution}
	\dot{h}=-[\mathcal{W}].
\end{equation}
Applying Section~\ref{subsect: Hilbert transform} to the same quotient gives
\begin{equation}\label{eq: tangential velocity}
	-\mathcal{W}=\dot{h}-\mathcal{H}_hF,\qquad
	F=[F]+\mathcal{H}_h^{-1}P_0\mathcal{W}.
\end{equation}

It remains to choose the mean $[F]$. Observe that replacing $\Upsilon(t,z)$ by $\Upsilon^\alpha(t,z):= \Upsilon(t,z+\alpha(t))$, where $z=x+iy$ and $\alpha$ is real, leaves the fluid domain unchanged. On the other hand,
\begin{equation*}
	\frac{\Upsilon^\alpha_t}{\Upsilon^\alpha_x}(t,z)
	=\frac{\Upsilon_t}{\Upsilon_x}(t,z+\alpha(t))+\dot{\alpha}(t),
\end{equation*}
and hence $[F]$ is replaced by $[F]+\dot{\alpha}$. Choosing $\dot{\alpha}=-[F]$ and dropping the superscript, we can therefore assume that
\begin{equation}\label{kin2}
	[F]=0,\qquad F=\mathcal{H}_h^{-1}P_0\mathcal{W}.
\end{equation}
Solving for the two components of $\Upsilon_t$ on the surface we find
\begin{equation}\label{kin3}
	\begin{aligned}
		\xi_t&=\xi_x\mathcal{H}_h^{-1}P_0\mathcal{W}+\eta_x\mathcal{W},\\
		\eta_t&=\eta_x\mathcal{H}_h^{-1}P_0\mathcal{W}-\xi_x\mathcal{W} .
	\end{aligned}
\end{equation}
Notice that we have used up the freedom to translate $x$. In particular we must now determine $[\xi-x]$ from its time derivative $[\xi_t]$. Fortunately $[\xi-x]$ does not enter the equations for $\eta$ and $\zeta$.

\subsection{The dynamic boundary condition}
We have yet to determine the evolution of $\zeta$. For this we use Bernoulli's law, taking care to distinguish the derivative of the trace $\phi$ from the trace of $\Phi_t$. By the chain rule, \eqref{velocity conformal} and \eqref{kin1},
\begin{equation}\label{Phi t}
	\begin{aligned}
		\Phi_t(t,\xi,\eta)
		&=\phi_t-\frac{\xi_x\xi_t+\eta_x\eta_t}{J}\phi_x
		+\frac{\xi_x\eta_t-\eta_x\xi_t}{J}\zeta_x\\
		&=\phi_t-F\phi_x-\mathcal{W}\zeta_x .
	\end{aligned}
\end{equation}
Substituting in \eqref{bernoulli} and using \eqref{kin2}, we see that the two terms involving $\gamma\eta\eta_x\zeta_x/J$ cancel, leaving
\begin{equation}\label{equations full}
	\begin{aligned}
		\phi_t&=\mathcal{F}+E(t)-P_{\text{atm}},\\
		\mathcal{F}&:=\phi_x\mathcal{H}_h^{-1}P_0\mathcal{W}
		-\frac{\phi_x^2-\zeta_x^2}{2J}-g\eta-\gamma\zeta+\frac{\gamma\eta\xi_x\phi_x}{J}.
	\end{aligned}
\end{equation}
We now differentiate \eqref{harmonic conjugates} in time. While $\phi^\circ_t=\phi_t$ by the constancy of $\kappa$, we must differentiate the Hilbert transform as well as the function to which it is applied. Combining the resulting equation with \eqref{kin3} and \eqref{eq: derivatives traces}, we obtain
\begin{align}
	\label{eta t closed}
	\eta_t&=\eta_x\mathcal{H}_h^{-1}P_0\mathcal{W} -(1-\mathcal{H}_h^{-1}\eta_x)\mathcal{W},\\
	\label{zeta t closed}
	\zeta_t&=-\mathcal{H}_h\mathcal{F}+ \dot{h}\bigl(\kappa+(\partial_h\mathcal{H}_h)\mathcal{H}_h^{-1}P_0\zeta\bigr).
\end{align}
Together with \eqref{eq: depth evolution} these equations form a closed system for $\eta$, $\zeta$ and $h$. In particular, the undetermined function $E$ has disappeared.

Let us check that the constraints on the means are preserved. It follows immediately from \eqref{zeta t closed} that $[\zeta_t]=\kappa\dot{h}$, while the skew-adjointness of $\mathcal{H}_h^{-1}$ in \eqref{eta t closed} implies that $[\eta_t]=-[\mathcal{W}]=\dot{h}$, as desired. Moreover, integrating by parts and using \eqref{kin1} gives
\begin{equation*}
	\frac{d}{dt}\int_{-\pi}^{\pi}\eta\,\xi_x\,dx
	=\int_{-\pi}^{\pi}(-\zeta_x+\gamma\eta\eta_x)\,dx=0.
\end{equation*}

Conversely, suppose we are given a smooth solution of the trace equations satisfying \eqref{eq: means}. We reconstruct the map using \eqref{surface coordinates}, choosing the time derivative of $[\xi-x]$ to be the mean of the right hand side of the first equation in \eqref{kin3}. To verify that we indeed recover both equations in \eqref{kin3}, let $R$ be the periodic holomorphic function with trace $\mathcal{H}_h^{-1}P_0\mathcal{W}-i\mathcal{W}$ on $\Gamma(t)$ and imaginary part $\dot{h}$ on $\mathcal{B}$. Its existence follows from \eqref{eq: depth evolution} and the solution of \eqref{elliptic mixed}. By \eqref{eta t closed} and the condition on the bed, the imaginary part of $\Upsilon_t-\Upsilon_xR$ vanishes on both boundaries of the strip. Being periodic and harmonic, it vanishes identically. The real part is consequently constant, and this constant is zero by our choice of the time derivative of $[\xi-x]$. Similarly, differentiating \eqref{harmonic conjugates} and using \eqref{zeta t closed} gives $\mathcal{H}_h(\phi_t-\mathcal{F})=0$, which is precisely \eqref{equations full} for a suitable choice of $E(t)$. The same argument applies to the first variations about a steady wave.

\section{Linearization about a steady wave}\label{sect: Linearization}
In this section we linearize the equations derived in Section~\ref{sect: Formulation} about a smooth steady wave satisfying \eqref{eq: equations for zeta and eta} and \eqref{nondegeneracy}. Our aim is to obtain a system of two equations on the free surface, one for the normal displacement of the surface and the other for a quantity related to the velocity potential. One advantage of working with these variables is that we can recover the change in the conformal depth directly from the first of them. In particular, we will have no need for a separate evolution equation for the depth.

Throughout this section we use a tilde to denote the steady solution and a subscript $p$ to denote a perturbation. We write $h$ for the conformal mean depth of the steady wave and evaluate all the strip operators at this value of $h$. Let $(\widetilde{\xi},\widetilde{\eta})$ be the parametrization of the steady free surface $\widetilde{\mathcal{S}}$. We recall from \eqref{steady kinematic}, \eqref{eq: means} and \eqref{eq: derivatives traces} that on $\Gamma$ we have
\begin{equation}\label{eq: steady wave}
	\begin{aligned}
		\widetilde{\zeta}&=m+\frac{\gamma}{2}\widetilde{\eta}^2,&
		\widetilde{\zeta}_x&=\gamma\widetilde{\eta}\widetilde{\eta}_x,\\
		\widetilde{\xi}_x&=1-\mathcal{H}_h^{-1}\widetilde{\eta}_x,&
		\widetilde{J}&=\widetilde{\xi}_x^2+\widetilde{\eta}_x^2,\\
		\widetilde{\kappa}&=\frac{m+\frac{\gamma}{2}[\widetilde{\eta}^2]}{h},&
		\widetilde{\zeta}_y&=\widetilde{\phi}_x=\widetilde{\kappa}-\mathcal{H}_h^{-1}\widetilde{\zeta}_x .
	\end{aligned}
\end{equation}
In particular $\widetilde{\mathcal{W}}=0$, as was to be expected from the kinematic boundary condition. Since $\widetilde{\eta}_y=\widetilde{\xi}_x$, we can write \eqref{steady dynamic boundary condition} as
\begin{equation}\label{eq: steady dynamic}
	\left(\widetilde{\zeta}_y-\gamma\widetilde{\eta}\widetilde{\xi}_x\right)^2
	=(\widetilde{Q}-2g\widetilde{\eta})\widetilde{J}\qquad\text{on }\Gamma,
\end{equation}
and hence, by \eqref{nondegeneracy}, both $\widetilde{J}$ and $\widetilde{\zeta}_y-\gamma\widetilde{\eta}\widetilde{\xi}_x$ are bounded away from zero.

\subsection{Linearization of the kinematic boundary condition}
We begin by considering real-valued perturbations, the extension to complex-valued perturbations being by linearity. Writing $\eta=\widetilde{\eta}+\tau\eta_p+O(\tau^2)$, and similarly for $\xi$, $\zeta$, $\phi$, $J$ and $\mathcal{W}$, we allow the conformal mean depth to vary according to $h(t)=h+\tau h_p(t)+O(\tau^2)$. As in \eqref{moving boundary}, we differentiate functions in the strip at fixed $x$ and $y-h(t)$. More precisely, if $f^\tau$ is such a family and $f^0=\widetilde{f}$, we write
\begin{equation*}
	f_p=\left.\frac{\partial f^\tau}{\partial\tau}\right|_{\tau=0,x,y}
	+h_p\,\partial_y\widetilde{f} .
\end{equation*}
On the upper boundary this gives the variation of the trace, while on the bed $f_p$ is understood as the trace of this expression from the interior. We require that the increment $2\pi\widetilde{\kappa}$ of the potential be the same for the perturbed and unperturbed flows. It follows from \eqref{eq: means} and \eqref{eq: depth evolution} that
\begin{equation}\label{constraints}
	[\eta_p]=h_p,\qquad [\zeta_p]=\widetilde{\kappa} h_p,\qquad
	\partial_t h_p=-[\mathcal{W}_p].
\end{equation}
In order to recover $\xi_p$ and $\phi_p$ from $\eta_p$ and $\zeta_p$, we must therefore take into account the dependence of the Hilbert transform on $h$. Differentiating \eqref{surface coordinates} and \eqref{harmonic conjugates} with respect to $\tau$ at $\tau=0$ yields
\begin{equation}\label{eq: reconstruction}
	\begin{aligned}
		\xi_p&=[\xi_p]-\mathcal{H}_h^{-1}P_0\eta_p
		-h_p(\partial_h\mathcal{H}_h^{-1})P_0\widetilde{\eta},\\
		\phi_p&=[\phi_p]-\mathcal{H}_h^{-1}P_0\zeta_p
		-h_p(\partial_h\mathcal{H}_h^{-1})P_0\widetilde{\zeta} .
	\end{aligned}
\end{equation}
Notice that the choice of parametrization in \eqref{kin2} determines the evolution of $[\xi_p]$ and in general does not give $[\xi_p]=0$.

The linearization of \eqref{kin3} is particularly simple. Indeed, since $\widetilde{\mathcal{W}}=0$, the only terms which contribute are those in which we differentiate $\mathcal{W}$ itself. For the same reason, differentiating the denominator $J$ in the definition of $\mathcal{W}$ gives no contribution. Thus
\begin{equation}\label{eq: Wp}
	\mathcal{W}_p=\frac{\partial_x(\zeta_p-\gamma\widetilde{\eta}\eta_p)}{\widetilde{J}}
\end{equation}
and the two equations in \eqref{kin3} become
\begin{equation}\label{eq: kin linearized}
	\begin{aligned}
		\partial_t\xi_p&=\widetilde{\xi}_x\mathcal{H}_h^{-1}P_0\mathcal{W}_p
		+\widetilde{\eta}_x\mathcal{W}_p,\\
		\partial_t\eta_p&=\widetilde{\eta}_x\mathcal{H}_h^{-1}P_0\mathcal{W}_p
		-\widetilde{\xi}_x\mathcal{W}_p .
	\end{aligned}
\end{equation}

\subsection{Choice of variables}
The terms involving $\mathcal{H}_h^{-1}P_0\mathcal{W}_p$ in \eqref{eq: kin linearized} give a velocity tangent to the free surface. We can therefore eliminate both of them by taking the component normal to $\widetilde{\mathcal{S}}$. More precisely, letting
\begin{equation}\label{def: nu}
	\nu_p:=\widetilde{\xi}_x\eta_p-\widetilde{\eta}_x\xi_p,
\end{equation}
we find that
\begin{equation}\label{eq: normal}
	\partial_t\nu_p=-\widetilde{J}\mathcal{W}_p
	=-\partial_x(\zeta_p-\gamma\widetilde{\eta}\eta_p).
\end{equation}
Here $\nu_p/\sqrt{\widetilde{J}}$ is the displacement in the direction of the outward unit normal to $\widetilde{\mathcal{S}}$. To see the advantage of including the factor $\sqrt{\widetilde{J}}$ in the definition of $\nu_p$, consider the change in the volume of fluid over one period. Integrating by parts, we obtain
\begin{equation}\label{eq: volume}
	\delta\int_{-\pi}^\pi\eta\,\xi_x\,dx
	=\int_{-\pi}^\pi\nu_p\,dx.
\end{equation}
We are interested in perturbations preserving this volume and hence require that
\begin{equation}\label{constraint volume}
	[\nu_p]=0.
\end{equation}
As the right hand side of \eqref{eq: normal} is a derivative of a periodic function, $[\nu_p]$ is independent of time. In particular \eqref{constraint volume} is automatically satisfied by any co-periodic normal mode with nonzero temporal eigenvalue.

It is instructive to compare \eqref{constraint volume} with the corresponding expression for the variation of the conformal depth. We claim that
\begin{equation}\label{eq: depth variation}
	h_p=\left[\frac{\nu_p}{\widetilde{J}}\right].
\end{equation}
To see this, consider the periodic holomorphic function $\Upsilon_p/\widetilde{\Upsilon}_x$. On $\Gamma$ its imaginary part is precisely $\nu_p/\widetilde{J}$. On the other hand, differentiating the condition on the bed gives $\eta_p=h_p\widetilde{\xi}_x$ on $\mathcal{B}$, where $\widetilde{\eta}_x=0$, and so the imaginary part is $h_p$ there. As the mean of this imaginary part is independent of the height, we obtain \eqref{eq: depth variation}. In particular, the vanishing of $[\nu_p]$ does not in general imply that $h_p=0$.

We next turn to the choice of a second variable. Recall that on $\Gamma$ the function $\phi_p$ measures the variation of the potential evaluated on the moving surface. It will be considerably more convenient to first vary the potential at a fixed point $(X,Y)$ in the fluid and then evaluate the result on the steady free surface. We denote the Eulerian variations of $\Phi$ and $Z$ by $\widetilde{\Phi}_p$ and $\widetilde{Z}_p$, respectively. When working on $\Gamma$ we use the same notation for their traces composed with the steady conformal map.

In order to relate the two variations, recall from \eqref{velocity conformal} that
\begin{equation}\label{eq: Phi XY}
	\widetilde{\Phi}_X
	=\frac{\widetilde{\xi}_x\widetilde{\zeta}_y+\widetilde{\eta}_x\widetilde{\zeta}_x}{\widetilde{J}},\qquad
	\widetilde{\Phi}_Y
	=\frac{\widetilde{\eta}_x\widetilde{\zeta}_y-\widetilde{\xi}_x\widetilde{\zeta}_x}{\widetilde{J}}
	\qquad\text{on }\Gamma.
\end{equation}
Substituting $\widetilde{\zeta}_x=\gamma\widetilde{\eta}\widetilde{\eta}_x$ in these expressions and using \eqref{velocity potential}, we see that
\begin{equation}\label{eq: base velocity}
	(\widetilde{U},\widetilde{V})
	=\widetilde{\theta}(\widetilde{\xi}_x,\widetilde{\eta}_x),\qquad
	\widetilde{\theta}:=
	\frac{\widetilde{\zeta}_y-\gamma\widetilde{\eta}\widetilde{\xi}_x}{\widetilde{J}}.
\end{equation}
In particular the signed tangential velocity is $\sqrt{\widetilde{J}}\,\widetilde{\theta}$, and \eqref{eq: steady dynamic} and \eqref{nondegeneracy} ensure that $\widetilde{\theta}$ is bounded away from zero. Differentiating the identities $\phi=\Phi(t,\xi,\eta)$ and $\zeta=Z(t,\xi,\eta)$, and recalling that $\widetilde{Z}_X=-\widetilde{V}$ and $\widetilde{Z}_Y=\widetilde{U}+\gamma\widetilde{\eta}$ on the surface, we now obtain
\begin{equation}\label{eq: traces}
	\begin{aligned}
		\widetilde{\Phi}_p
		&=\phi_p-\frac{\widetilde{\xi}_x\widetilde{\zeta}_y+\widetilde{\eta}_x\widetilde{\zeta}_x}{\widetilde{J}}\xi_p
		-\frac{\widetilde{\eta}_x\widetilde{\zeta}_y-\widetilde{\xi}_x\widetilde{\zeta}_x}{\widetilde{J}}\eta_p,\\
		\widetilde{Z}_p&=\zeta_p-\gamma\widetilde{\eta}\eta_p-\widetilde{\theta}\nu_p.
	\end{aligned}
\end{equation}
The important observation here is that $\widetilde{\Phi}_p$ and $\widetilde{Z}_p$ are harmonic conjugates in the \emph{steady} fluid domain. Indeed, writing out the above change of variables in the interior of the strip gives
\begin{equation}\label{eq: holomorphic variation}
	(\widetilde{\Phi}_p+i\widetilde{Z}_p)\circ\widetilde{\Upsilon}
	=\phi_p+i\zeta_p-
	(\widetilde{\phi}_x+i\widetilde{\zeta}_x)
	\frac{\Upsilon_p}{\widetilde{\Upsilon}_x}.
\end{equation}
The right hand side is holomorphic and, since the increment of the potential is fixed, periodic. Moreover, on the bed we have $\zeta_p=h_p\widetilde{\phi}_x$ by differentiation of \eqref{zeta}, while $\widetilde{\zeta}_x=0$ and $\operatorname{Im}(\Upsilon_p/\widetilde{\Upsilon}_x)=h_p$. Thus the imaginary part of the right hand side vanishes there. Applying the results of Section~\ref{subsect: Hilbert transform} we conclude that
\begin{equation}\label{eq: conjugacy}
	\widetilde{Z}_p=-\mathcal{H}_h\widetilde{\Phi}_p
	\qquad\text{on }\Gamma .
\end{equation}

We are now in a position to define our second unknown. Following Wahl\'en~\cite{Wahlen}, see also~\cite{BFM}, we set
\begin{equation}\label{def: psi}
	\psi_p:=P_0\widetilde{\Phi}_p-\frac{\gamma}{2}\partial_x^{-1}\nu_p,
\end{equation}
where $\partial_x^{-1}$ denotes the periodic primitive with zero mean on functions of mean zero. Extending this operator to constants by $\partial_x^{-1}1:=0$, we have $\partial_x^{-1}\partial_x=\partial_x\partial_x^{-1}=P_0$. The projection in \eqref{def: psi} accounts for the freedom to add a function of time to the potential. The second term, which vanishes in the irrotational case, gives rise to a cancellation in the linearized dynamic boundary condition, as we will see below.

\subsection{The linearized equations}
We now show that the equations for $\nu_p$ and $\psi_p$ form a closed system. We will see that its two variable coefficients have simple interpretations in terms of the tangential velocity and the normal derivative of the pressure on the free surface.

\begin{proposition}\label{prop: linearized equations}
	Suppose that $(\eta_p,\zeta_p,h_p)$ satisfies the linearization of \eqref{eta t closed}--\eqref{zeta t closed} and \eqref{eq: depth evolution} about $(\widetilde{\eta},\widetilde{\zeta},h)$, together with \eqref{constraints} and \eqref{constraint volume}. Then $\nu_p$ and $\psi_p$ as defined in \eqref{def: nu} and \eqref{def: psi} solve
	\begin{align}
		\label{linearized equation for nu}
		\partial_t\nu_p&=\mathcal{H}_h\partial_x\psi_p -\partial_x(\widetilde{\theta}\nu_p) +\frac{\gamma}{2}\mathcal{H}_h\nu_p,\\
		\label{linearized equation for psi}
		\partial_t\psi_p&=-P_0(\widetilde{\chi}\nu_p) -P_0(\widetilde{\theta}\partial_x\psi_p) +\frac{\gamma}{2}\mathcal{H}_h\psi_p +\frac{\gamma^2}{4}\mathcal{H}_h\partial_x^{-1}\nu_p,
	\end{align}
	where the coefficients are given by
	\begin{equation}\label{def: theta and chi}
		\widetilde{\theta}
		:=\frac{\widetilde{\zeta}_y-\gamma\widetilde{\eta}\widetilde{\xi}_x}{\widetilde{J}},
		\qquad
		\widetilde{\chi}
		:=\frac{g\widetilde{\xi}_x+
		\widetilde{\theta}^2(\widetilde{\xi}_x\widetilde{\eta}_{xx}
		-\widetilde{\eta}_x\widetilde{\xi}_{xx})}{\widetilde{J}}.
	\end{equation}
	The right hand sides of \eqref{linearized equation for nu} and \eqref{linearized equation for psi} both have mean zero. In view of \eqref{eq: steady dynamic} we also have
	\begin{equation}\label{eq: chi equivalent}
		\widetilde{\theta}^2=\frac{\widetilde{Q}-2g\widetilde{\eta}}{\widetilde{J}},
		\qquad
		\widetilde{\chi}=\frac{g\widetilde{\xi}_x}{\widetilde{J}}
		+\frac{(\widetilde{Q}-2g\widetilde{\eta})
		(\widetilde{\xi}_x\widetilde{\eta}_{xx}-\widetilde{\eta}_x\widetilde{\xi}_{xx})}{\widetilde{J}^2}.
	\end{equation}
\end{proposition}

\begin{proof}
	We first use the second equation in \eqref{eq: traces} and the conjugacy relation \eqref{eq: conjugacy} to write
	\begin{equation}\label{eq: zeta combination}
		\zeta_p-\gamma\widetilde{\eta}\eta_p
		=\widetilde{\theta}\nu_p-\mathcal{H}_h\widetilde{\Phi}_p,
	\end{equation}
	so that by \eqref{eq: normal} we have
	\begin{equation}\label{eq: eulerian eta}
		\partial_t\nu_p=\mathcal{H}_h\partial_x\widetilde{\Phi}_p
		-\partial_x(\widetilde{\theta}\nu_p).
	\end{equation}
	In light of \eqref{def: psi}, we can replace $\widetilde{\Phi}_p$ by $\psi_p+\frac{\gamma}{2}\partial_x^{-1}\nu_p+[\widetilde{\Phi}_p]$. The first equation \eqref{linearized equation for nu} now follows from the fact that $\mathcal{H}_h\partial_x\partial_x^{-1}=\mathcal{H}_h$.

	To obtain the second equation, it is convenient to return to Bernoulli's law \eqref{bernoulli} in the physical variables. Differentiating at fixed $(X,Y)$ and then restricting to $\widetilde{\mathcal{S}}$, we must take into account that the pressure is prescribed on the \emph{perturbed} free surface. Thus $\widetilde{P}_p=-\widetilde{P}_X\xi_p-\widetilde{P}_Y\eta_p$ on $\widetilde{\mathcal{S}}$, and using \eqref{velocity potential} we find
	\begin{equation}\label{eq: bernoulli variation}
		\partial_t\widetilde{\Phi}_p=
		-\widetilde{U}\widetilde{\Phi}_{p,X}-\widetilde{V}\widetilde{\Phi}_{p,Y}
		-\gamma\widetilde{Z}_p+\widetilde{P}_X\xi_p+\widetilde{P}_Y\eta_p+E_p(t).
	\end{equation}
	As the surface is a streamline for the steady flow, \eqref{eq: base velocity} gives
	\begin{equation}\label{eq: transport}
		\widetilde{U}\widetilde{\Phi}_{p,X}+\widetilde{V}\widetilde{\Phi}_{p,Y}
		=\widetilde{\theta}\partial_x\widetilde{\Phi}_p .
	\end{equation}
	Similarly, since $\widetilde{P}$ is constant along $\widetilde{\mathcal{S}}$, only the normal component of the displacement contributes to the variation of the pressure. That is,
	\begin{equation*}
		\widetilde{P}_X\xi_p+\widetilde{P}_Y\eta_p
		=\frac{(-\widetilde{\eta}_x,\widetilde{\xi}_x)\cdot\nabla\widetilde{P}}{\widetilde{J}}\,\nu_p .
	\end{equation*}
	To calculate the coefficient of $\nu_p$ in this expression we use the steady momentum equations in \eqref{euler}, which on the free surface read
	\begin{equation*}
		\nabla\widetilde{P}
		=-\widetilde{\theta}\partial_x
		\bigl(\widetilde{\theta}(\widetilde{\xi}_x,\widetilde{\eta}_x)\bigr)-(0,g).
	\end{equation*}
	Taking the scalar product with $(-\widetilde{\eta}_x,\widetilde{\xi}_x)$ eliminates the term in which the derivative falls on $\widetilde{\theta}$. Recalling the definition of $\widetilde{\chi}$ in \eqref{def: theta and chi}, we therefore have
	\begin{equation}\label{eq: pressure}
		\widetilde{P}_X\xi_p+\widetilde{P}_Y\eta_p=-\widetilde{\chi}\nu_p,
		\qquad -\partial_{\mathbf{n}}\widetilde{P}
		=\sqrt{\widetilde{J}}\,\widetilde{\chi}.
	\end{equation}
	Combining \eqref{eq: bernoulli variation} with \eqref{eq: transport}, \eqref{eq: pressure} and \eqref{eq: conjugacy}, we arrive at
	\begin{equation}\label{eq: bernoulli variation 2}
		\partial_t\widetilde{\Phi}_p=-\widetilde{\theta}\partial_x\widetilde{\Phi}_p
		+\gamma\mathcal{H}_h\widetilde{\Phi}_p-\widetilde{\chi}\nu_p+E_p(t).
	\end{equation}
	We can now eliminate $E_p(t)$ by applying $P_0$. Expressing the result in terms of $\psi_p$ and using $[\nu_p]=0$ gives
	\begin{equation}\label{eq: assembling 1}
		\begin{aligned}
			\partial_t\psi_p+\tfrac{\gamma}{2}\partial_x^{-1}\partial_t\nu_p
			&=-P_0(\widetilde{\chi}\nu_p)-P_0(\widetilde{\theta}\partial_x\psi_p)\\
			&\quad-\tfrac{\gamma}{2}P_0(\widetilde{\theta}\nu_p)+\gamma\mathcal{H}_h\psi_p
			+\tfrac{\gamma^2}{2}\mathcal{H}_h\partial_x^{-1}\nu_p .
		\end{aligned}
	\end{equation}
	On the other hand, applying $\tfrac{\gamma}{2}\partial_x^{-1}$ to \eqref{linearized equation for nu} yields
	\begin{equation}\label{eq: assembling 2}
		\tfrac{\gamma}{2}\partial_x^{-1}\partial_t\nu_p
		=\tfrac{\gamma}{2}\mathcal{H}_h\psi_p
		-\tfrac{\gamma}{2}P_0(\widetilde{\theta}\nu_p)
		+\tfrac{\gamma^2}{4}\mathcal{H}_h\partial_x^{-1}\nu_p .
	\end{equation}
	We see in particular that the terms involving $\frac{\gamma}{2}P_0(\widetilde{\theta}\nu_p)$ cancel upon subtracting \eqref{eq: assembling 2} from \eqref{eq: assembling 1}. This gives precisely \eqref{linearized equation for psi}, and it is clear from the form of the two equations that each of the terms on the right hand side has mean zero.
\end{proof}

\begin{remark}
	The fact that only the Hilbert transform for the steady strip appears in \eqref{linearized equation for nu}--\eqref{linearized equation for psi} is a consequence of our use of Eulerian variations in \eqref{eq: holomorphic variation}. Indeed the conformal depth of the perturbed fluid domain can still vary in time. Differentiating \eqref{eq: depth variation} and using \eqref{eq: normal}, we recover
	\begin{equation}\label{eq: mean eta t}
		\partial_t h_p
		=\left[\frac{\partial_t\nu_p}{\widetilde{J}}\right]
		=-[\mathcal{W}_p],
	\end{equation}
	in agreement with \eqref{constraints}.
\end{remark}

\subsection{Hamiltonian structure}\label{subsect: Hamiltonian structure}
We conclude this section by exhibiting the Hamiltonian structure of \eqref{linearized equation for nu}--\eqref{linearized equation for psi}. To this end let $\mathcal{M}_f$ denote multiplication by $f$, that is, $\mathcal{M}_fu:=fu$, and define the entries of the matrix operator $\mathcal{A}:=(\mathcal{A}_{ij})_{i,j=1}^2$ by
\begin{equation}\label{matrix A}
	\begin{aligned}
		\mathcal{A}_{11}&:=P_0\mathcal{M}_{\widetilde{\chi}}P_0-\frac{\gamma^2}{4}\mathcal{H}_h\partial_x^{-1},
		&\qquad
		\mathcal{A}_{12}&:=P_0\mathcal{M}_{\widetilde{\theta}}\partial_x-\frac{\gamma}{2}\mathcal{H}_h,\\[1ex]
		\mathcal{A}_{21}&:=-\partial_x\mathcal{M}_{\widetilde{\theta}}P_0+\frac{\gamma}{2}\mathcal{H}_h,
		&\qquad
		\mathcal{A}_{22}&:=\mathcal{H}_h\partial_x,
	\end{aligned}
\end{equation}
where $\widetilde{\theta}$ and $\widetilde{\chi}$ are given by \eqref{def: theta and chi}. Here and in what follows we understand $\partial_x\mathcal{M}_f$ to act by differentiating the product $fu$. Letting
\begin{equation*}
	\mathcal{J}:=
	\begin{pmatrix}
		0 & \mathcal{I}\\
		-\mathcal{I} & 0
	\end{pmatrix}
	\qquad\text{and}\qquad
	\mathbf{U}_p:=\left(\nu_p,\psi_p\right)^\top,
\end{equation*}
we can now write \eqref{linearized equation for nu}--\eqref{linearized equation for psi} in the form
\begin{equation}\label{Hamiltonian system}
	\partial_t\mathbf{U}_p
	=\mathcal{J}
	\mathcal{A}\mathbf{U}_p.
\end{equation}

\begin{proposition}\label{prop: self adjoint}
	The operator $\mathcal{A}$ with domain $H^1_0(\mathbb{T};\mathbb{C})^2$ is self-adjoint on $L^2_0(\mathbb{T};\mathbb{C})^2$. Here the subscript $0$ indicates that each component has mean zero and the inner product is taken with respect to $dx$.
\end{proposition}

\begin{proof}
	We first observe that $\mathcal{A}$ is symmetric on the indicated domain. Indeed, $\widetilde{\theta}$ and $\widetilde{\chi}$ are real valued and we have
	\begin{equation*}
		\partial_x^*=-\partial_x,\qquad
		\mathcal{H}_h^*=-\mathcal{H}_h,\qquad
		\left(\partial_x^{-1}\right)^*=-\partial_x^{-1},\qquad
		P_0^*=P_0 .
	\end{equation*}
	In particular, since the Fourier multipliers commute with one another, $\mathcal{A}_{11}$ and $\mathcal{A}_{22}$ are formally symmetric, while $\mathcal{A}_{12}$ and $\mathcal{A}_{21}$ are formal adjoints of one another.

	Suppose now that $\mathbf{U}_p=(\nu_p,\psi_p)^\top\in L^2_0(\mathbb{T};\mathbb{C})^2$ is in the domain of $\mathcal{A}^*$. It remains to show that its components belong to $H^1$. Interpreting the first row of \eqref{matrix A} in the sense of distributions, we find that $P_0(\widetilde{\theta}\partial_x\psi_p)\in L^2$. The mean which we have removed is simply $[\widetilde{\theta}\partial_x\psi_p]=-[\widetilde{\theta}_x\psi_p]$, which is finite. As $\widetilde{\theta}$ is smooth and bounded away from zero by \eqref{eq: steady dynamic} and \eqref{nondegeneracy}, we conclude that $\psi_p\in H^1$. Returning to the second row we now have $\partial_x(\widetilde{\theta}\nu_p)\in L^2$, and hence also $\nu_p\in H^1$. This proves the desired equality of the domains.
\end{proof}

\section{A criterion for Hadamard instability}\label{sect: Hadamard instability}
We now turn to the question of continuous dependence on the initial data for the linearized water wave problem. Recall from \eqref{eq: pressure} that the derivative of the steady pressure in the direction of the inward unit normal to $\widetilde{\mathcal{S}}$ is given by $\sqrt{\widetilde{J}}\,\widetilde{\chi}$. We shall see that as soon as this derivative is negative somewhere on the free surface, we lose continuous dependence in Sobolev spaces, even if we allow for an arbitrarily large loss of derivatives.

For ease of notation, we write $U:=\mathbf{U}_p=(\nu_p,\psi_p)^\top$ and $\Lambda:=\mathcal{J}\mathcal{A}$, so that \eqref{Hamiltonian system} becomes $\partial_t U=\Lambda U$. We let $H^s_0$ denote the subspace of $H^s(\mathbb{T};\mathbb{C})^2$ consisting of pairs whose components have mean zero, and use the same subscript for scalar functions. For the time being we consider \eqref{linearized equation for nu}--\eqref{linearized equation for psi} for general coefficients $\widetilde{\theta}$ and $\widetilde{\chi}$. In the setting of Section~\ref{sect: Linearization}, the assumption on $\widetilde{\theta}$ in the following theorem is a consequence of \eqref{eq: steady dynamic} and \eqref{nondegeneracy}.

\begin{theorem}[Hadamard instability]\label{thm: Hadamard instability}
	Fix $h>0$ and $\gamma\in\mathbb{R}$, and suppose that $\widetilde{\theta},\widetilde{\chi}\in C^\infty(\mathbb{T};\mathbb{R})$ with $\inf|\widetilde{\theta}|>0$. If $\widetilde{\chi}(x_0)<0$ for some $x_0\in\mathbb{T}$, then, given any $r,s\in\mathbb{R}$, there exist a sequence of real-valued smooth $2\pi$-periodic solutions $U_j$ of $\partial_t U=\Lambda U$ with mean zero, defined for all real times, and a sequence of positive times $t_j\to0$ such that
	\begin{equation}\label{norm inflation}
		\|U_j(0)\|_{H^r}\longrightarrow0,\qquad
		\|U_j(t_j)\|_{H^s}\longrightarrow\infty.
	\end{equation}
	In particular, for no choice of $r,s\in\mathbb{R}$, $T>0$ and $C<\infty$ does the estimate
	\begin{equation*}
		\|U(t)\|_{H^s}\leq C\|U(0)\|_{H^r},\qquad 0\leq t\leq T,
	\end{equation*}
	hold for all smooth solutions. Moreover, $\Lambda$ cannot generate a $C_0$-semigroup on any of the spaces $H^s_0$.
\end{theorem}

Let us briefly describe the difficulty in proving Theorem~\ref{thm: Hadamard instability}. On an interval where $\widetilde{\chi}$ is negative we can construct approximate eigenvectors for which the corresponding growth rates become arbitrarily large. In order to deduce \eqref{norm inflation}, however, we need to produce \emph{solutions} of the linearized equations. In particular, we cannot simply appeal to the existence of a solution operator to estimate the effect of the error in our construction. We overcome this difficulty by proving that the generalized eigenvectors of $\Lambda$ span a dense subspace of each $H^s_0$. We can then approximate our initial data by elements of finite-dimensional invariant subspaces, on each of which the evolution is well defined for all time.

\subsection{Approximate eigenvectors}
Our first step is to construct the approximate eigenvectors referred to above. We shall need to estimate the error in a stronger norm than the one in which we normalize these vectors.

\begin{lemma}\label{lem: approximate eigenvectors}
	Suppose that the hypotheses of Theorem~\ref{thm: Hadamard instability} hold. There exists a sequence $\lambda_n\in\mathbb{C}$ with $\operatorname{Re}\lambda_n\asymp\sqrt{n}$ and $|\lambda_n|\asymp n$ having the following property. For any $s\in\mathbb{R}$, $\ell\geq0$ and $M>0$ we can find smooth pairs $u_n$ of mean zero such that
	\begin{equation}\label{bounds for approximate eigenvectors}
		\|u_n\|_{H^s}=1,\qquad
		\|u_n\|_{H^{s+\ell}}\leq Cn^\ell,\qquad
		\|(\lambda_n-\Lambda)u_n\|_{H^{s+\ell}}\leq Cn^{-M}.
	\end{equation}
\end{lemma}

\begin{proof}
	We first reduce the construction to a scalar problem. To this end, observe that the symbol of $\mathcal{H}_h$ approaches $-i$ exponentially fast as the frequency tends to $+\infty$. With this in mind, we introduce the operators
	\begin{equation*}
		T_\lambda:=\lambda+\widetilde{\theta}\partial_x+\frac{i\gamma}{2},\qquad
		E_\lambda:=T_\lambda^2-i\widetilde{\chi}\partial_x+\frac{\gamma^2}{4},\qquad
		K_h:=\mathcal{H}_h+iI.
	\end{equation*}
	Given a smooth periodic function $v$, we set $U:=(\partial_xv,\psi_p)^\top$, where $\psi_p:=iP_0T_\lambda v$. The advantage of this choice is that, upon writing $\mathcal{H}_h=K_h-iI$ in \eqref{linearized equation for nu}--\eqref{linearized equation for psi}, we obtain
	\begin{equation}\label{residual}
		\begin{aligned}
			\bigl((\lambda-\Lambda)U\bigr)_1
			&=-K_h\partial_x\left(\psi_p+\frac{\gamma}{2}v\right),\\
			\bigl((\lambda-\Lambda)U\bigr)_2
			&=iP_0E_\lambda v
			-K_h\left(\frac{\gamma^2}{4}P_0v+\frac{\gamma}{2}\psi_p\right).
		\end{aligned}
	\end{equation}
	Indeed, the terms in the first component which do not involve $K_h$ add up to $\partial_x(T_\lambda v+i\psi_p)=\partial_x[T_\lambda v]=0$. In obtaining the second component we have used the fact that $T_\lambda$ takes constants to constants, whence $P_0T_\lambda P_0T_\lambda=P_0T_\lambda^2$.

	We are thus led to look for a highly oscillatory function $v$, with frequencies concentrated on the positive half-line, for which $E_\lambda v$ is small. It will be convenient to make a change of independent variable so that the coefficient of the derivative in $T_\lambda$ is constant. More precisely, we let
	\begin{equation}\label{change of variables}
		\omega:=\frac{2\pi}{\int_0^{2\pi}\widetilde{\theta}^{-1}\,dx},\qquad
		y(x):=\omega\int_0^x \widetilde{\theta}(\sigma)^{-1}\,d\sigma,\qquad
		q(y):=\frac{\omega\widetilde{\chi}(x(y))}{\widetilde{\theta}(x(y))}.
	\end{equation}
	As $\widetilde{\theta}$ does not change sign, we have $y_x=\omega/\widetilde{\theta}>0$ and hence $q(y(x))$ has the same sign as $\widetilde{\chi}(x)$. Moreover, our choice of $\omega$ ensures that $y(x+2\pi)=y(x)+2\pi$, so that $y$ defines a diffeomorphism of the circle. In terms of this new variable we have
	\begin{equation}\label{scalar operator}
		E_\lambda=\left(\lambda+\omega\partial_y+\frac{i\gamma}{2}\right)^2
		-iq\partial_y+\frac{\gamma^2}{4}.
	\end{equation}
	Let us first assume that $q$ is nonconstant. We claim that we can choose $y_0\in\{q<0\}$ so that $(\sqrt{-q})'(y_0)/\omega<0$. Indeed, if $q$ is strictly negative everywhere, then $\sqrt{-q}$ is a nonconstant periodic function. Otherwise, on any component of $\{q<0\}$, $\sqrt{-q}$ is positive in the interior and vanishes at both endpoints. In either case its derivative takes both signs. Fixing a sufficiently small interval $I\Subset\{q<0\}$ containing $y_0$, we define a real-valued function $\varphi$ on $I$ and a sequence $\lambda_n$ by
	\begin{equation}\label{phase function}
		\varphi'(y):=\frac{\sqrt{-q(y)}-\sqrt{-q(y_0)}}{\omega},\quad
		\varphi(y_0)=0,\qquad
		\lambda_n:=-i\omega n-\frac{i\gamma}{2}+\sqrt{-nq(y_0)}.
	\end{equation}
	Notice that $\varphi$ has a strict local maximum at $y_0$. Indeed, $\varphi'(y_0)=0$ and, by our choice of $y_0$, $\varphi''(y_0)<0$. Shrinking $I$ if necessary, we therefore have $-C(y-y_0)^2\leq\varphi(y)\leq-c(y-y_0)^2$ on $I$ for some $C\geq c>0$. We choose a cutoff function $\vartheta\in C_c^\infty(I)$ which is identically one in a neighborhood of $y_0$. In particular, $\varphi\leq-\delta<0$ on $\operatorname{supp}\vartheta'\cup\operatorname{supp}\vartheta''$ for some $\delta>0$.

	To see the reason for the particular choice in \eqref{phase function}, observe that conjugating $T_{\lambda_n}$ by $e^{iny+\sqrt{n}\varphi}$ gives $\omega\partial_y+\sqrt{n}\sqrt{-q}$. The terms of order $n$ in \eqref{scalar operator} thus cancel, and we are left with
	\begin{equation}\label{conjugated operator}
		E_{\lambda_n}(e^{iny+\sqrt{n}\varphi}A)
		= e^{iny+\sqrt{n}\varphi}(\sqrt{n}\,\mathcal{T}_1A+\mathcal{T}_0A),
	\end{equation}
	where
	\begin{equation*}
		\mathcal{T}_1:=2\omega\sqrt{-q}\,\partial_y
		+\omega(\sqrt{-q})'-iq\varphi',\qquad
		\mathcal{T}_0:=\omega^2\partial_y^2-iq\partial_y+\frac{\gamma^2}{4}.
	\end{equation*}
	Since $2\omega\sqrt{-q}$ is bounded away from zero on $I$, we can successively solve the first-order initial value problems
	\begin{equation*}
		\mathcal{T}_1A_0=0,\quad A_0(y_0)=1,\qquad
		\mathcal{T}_1A_{j+1}=-\mathcal{T}_0A_j,\quad A_{j+1}(y_0)=0.
	\end{equation*}
	For each fixed integer $N\geq0$ we now set
	\begin{equation*}
		v_{n,N}(x):=\vartheta(y) e^{iny+\sqrt{n}\varphi(y)}
		\sum_{j=0}^N n^{-j/2}A_j(y)\Big|_{y=y(x)}.
	\end{equation*}
	Substituting in \eqref{conjugated operator}, we find that the only term in $E_{\lambda_n}v_{n,N}$ in which no derivative falls on $\vartheta$ is $n^{-N/2}\vartheta e^{iny+\sqrt{n}\varphi}\mathcal{T}_0A_N$ evaluated at $y=y(x)$. All the remaining terms are exponentially small in any fixed Sobolev norm, since on the support of the derivatives of $\vartheta$ we have $\exp(\sqrt{n}\varphi)\leq\exp(-\delta\sqrt{n})$.

	It remains to justify our treatment of $K_h$. The following elementary observation will also allow us to deal with Sobolev spaces of negative order. Consider a function $F_n(x):=e^{iny(x)}B_n(x)$, where $\|\partial_x^jB_n\|_\infty\leq C_jn^{L+j/2}$ for every $j$, and choose $d,D$ so that $0<d\leq y_x\leq D$. For $k\notin[dn/2,2Dn]$, the derivative of the phase in the integral defining $\widehat{F}_n(k)$ satisfies $|ny_x-k|\geq c_1(n+|k|)$ for some $c_1>0$. The reciprocal of this derivative, together with each of its derivatives of fixed order, is therefore $O((n+|k|)^{-1})$. Integrating by parts $J$ times, we obtain
	\begin{equation}\label{Fourier tails}
		|\widehat{F}_n(k)|\leq C_Jn^{L+J/2}(n+|k|)^{-J}.
	\end{equation}
	Squaring and summing \eqref{Fourier tails} with the appropriate weights, we find, for $J$ sufficiently large,
	\begin{equation*}
		\left(\sum_{k\notin[dn/2,2Dn]}(1+k^2)^\sigma
		|\widehat{F}_n(k)|^2\right)^{1/2}
		\leq C_{\sigma,J} n^{L+\max\{\sigma,0\}+1/2-J/2}.
	\end{equation*}
	On the other hand, for $k\in[dn/2,2Dn]$ the symbol $i(1-\tanh(kh))$ of $K_h$ is exponentially small in $n$. Since we may take $J$ arbitrarily large, it follows that the part of $F_n$ outside this interval of frequencies, including its mean, as well as $K_hF_n$, is $O(n^{-M})$ in any fixed Sobolev space for every $M>0$. In particular, if $\|F_n\|_2$ is bounded below by a power of $n$, we have $\|F_n\|_{H^\sigma}\asymp n^\sigma\|F_n\|_2$ for all $\sigma\in\mathbb{R}$. The upper bound continues to hold, up to a rapidly decreasing error, without this additional assumption.

	We now apply this observation to $v_{n,N}$ and to the expressions obtained by differentiating it in \eqref{residual}. In each case the amplitude satisfies the bounds on $B_n$ above. Recalling that $A_0(y_0)=1$ and using the quadratic bounds on $\varphi$, we make the change of variables $z:=n^{1/4}(y-y_0)$ to obtain
	\begin{equation*}
		\|v_{n,N}\|_2\asymp n^{-1/8},\qquad
		\|\partial_xv_{n,N}\|_2\asymp n^{7/8},\qquad
		\|P_0T_{\lambda_n}v_{n,N}\|_2=O(n^{3/8}).
	\end{equation*}
	Here the leading contribution to $\partial_xv_{n,N}$ comes from differentiating $\exp(in y)$, which introduces a factor of order $n$. In $T_{\lambda_n}v_{n,N}$ this term cancels with the corresponding term in $\lambda_n v_{n,N}$, leaving a factor of at most order $\sqrt{n}$. Thus, setting $U_{n,N}:=(\partial_xv_{n,N},iP_0T_{\lambda_n}v_{n,N})^\top$, we find that for any $\sigma\in\mathbb{R}$,
	\begin{equation}\label{scaling estimates}
		\|U_{n,N}\|_{H^\sigma}\asymp n^{\sigma+7/8},\qquad
		\|(\lambda_n-\Lambda)U_{n,N}\|_{H^\sigma}
		\leq C_{\sigma,N}n^{\sigma-N/2-1/8}.
	\end{equation}
	For the second estimate we have used the bound $C_N n^{-N/2-1/8}$ on the $L^2$ norm of the leading term in $E_{\lambda_n}v_{n,N}$. By \eqref{Fourier tails}, the terms in \eqref{residual} involving $K_h$, as well as the means removed by $P_0$, decay faster than any power of $n$. Choosing $N$ so that $N/2+1\geq\ell+M$ and dividing $U_{n,N}$ by its $H^s$ norm now gives \eqref{bounds for approximate eigenvectors}.

	Finally, if $q$ is constant, it is necessarily negative. In this case we can solve the scalar equation exactly by taking
	\begin{equation*}
		v_n(x):=e^{iny(x)},\qquad
		\lambda_n:=-i\omega n-\frac{i\gamma}{2}
		+\sqrt{-qn-\frac{\gamma^2}{4}}
	\end{equation*}
	for all sufficiently large $n$. Indeed, $E_{\lambda_n}v_n=0$, and the corresponding pair $U$ has $H^\sigma$ norm comparable to $n^{\sigma+1}$. Applying \eqref{Fourier tails} to the remaining terms in \eqref{residual} and normalizing as above gives \eqref{bounds for approximate eigenvectors} also in this case.
\end{proof}

\subsection{Completeness and exact solutions}
In order to pass from the approximate eigenvectors of Lemma~\ref{lem: approximate eigenvectors} to solutions of the evolution problem, we will make use of the following completeness result. We point out that here we make no assumption on the sign of $\widetilde{\chi}$.

\begin{lemma}\label{lem: density}
	Suppose that $\widetilde{\theta}$ and $\widetilde{\chi}$ are real and smooth, with $\inf|\widetilde{\theta}|>0$. Consider $\Lambda$ as an operator on $\mathscr{H}:=L^2_0(\mathbb{T};\mathbb{C})^2$ with domain $H^1_0(\mathbb{T};\mathbb{C})^2$. Then the generalized eigenvectors of $\Lambda$ are smooth and their linear span $\mathcal{E}$ is dense in $H^s_0$ for all $s\in\mathbb{R}$. Moreover, each element of $\mathcal{E}$ is contained in a finite-dimensional $\Lambda$-invariant subspace consisting of smooth functions.
\end{lemma}

\begin{proof}
	We begin by observing that, for any integer $k\geq0$, we have the regularity estimate
	\begin{equation}\label{regularity estimate}
		\|U\|_{H^{k+1}}\leq C_k\bigl(\|\Lambda U\|_{H^k}+\|U\|_{H^k}\bigr).
	\end{equation}
	Indeed, suppose that $U,\Lambda U\in H^k_0$, where we understand $\Lambda U$ in the sense of distributions. From the second component of $\Lambda U$ we obtain a bound on $P_0(\widetilde{\theta}\partial_x\psi_p)$ in $H^k$. Since $[\widetilde{\theta}\partial_x\psi_p]=-[\widetilde{\theta}'\psi_p]$ and $\widetilde{\theta}$ is bounded away from zero, this gives the desired bound on $\partial_x\psi_p$. Returning to the first component, we can now estimate $\partial_x(\widetilde{\theta}\nu_p)$ and hence $\partial_x\nu_p$ in $H^k$. In particular, $\Lambda$ is a closed, densely defined operator with graph norm equivalent to the $H^1$ norm. Iterating \eqref{regularity estimate} gives $D(\Lambda^k)=H^k_0$ for each $k\geq1$.

	We next estimate the resolvent of $\Lambda$ away from the imaginary axis. Consider first the scalar operator $D:=-\widetilde{\theta}\partial_x$ on all of $L^2(\mathbb{T};\mathbb{C})$. By the change of variables \eqref{change of variables}, $D$ is conjugate to $-\omega\partial_y$. Thus, for $\operatorname{Re}\lambda\neq0$, its resolvent $R_D(\lambda):=(\lambda-D)^{-1}$ satisfies $\|R_D(\lambda)\|_{L^2\to L^2}\leq C/|\operatorname{Re}\lambda|$. The two transport operators which arise in our problem act on functions of mean zero and are given by $D_1:=-\partial_x(\widetilde{\theta}\,\cdot)$ and $D_2:=-P_0\widetilde{\theta}\partial_x$. We claim that their resolvents $R_j(\lambda):=(\lambda-D_j)^{-1}$ are given by
	\begin{equation}\label{transport resolvents}
		R_1(\lambda)f=\widetilde{\theta}^{-1}R_D(\lambda)(\widetilde{\theta} f),\qquad
		R_2(\lambda)f=P_0R_D(\lambda)f.
	\end{equation}
	For $D_1$ this follows by multiplying the resolvent equation by $\widetilde{\theta}$ and observing, upon integration of the original equation, that its solution has mean zero. For $D_2$, the identity $DP_0=D$ gives a right inverse. If $u\in H^1_0$ belongs to the kernel of $\lambda-D_2$, then $(\lambda-D)u$ is constant. As $R_D(\lambda)$ maps constants to constants, $u$ must itself be constant and hence zero. From \eqref{transport resolvents} and the equations for the two resolvents, estimating the missing mean for $D_2$ as in the proof of \eqref{regularity estimate}, we conclude that
	\begin{equation}\label{resolvent bounds}
		\|R_j(\lambda)\|_{L^2\to L^2}\leq\frac{C}{|\operatorname{Re}\lambda|},\qquad
		\|R_j(\lambda)\|_{L^2\to H^1}
		\leq C\left(1+\frac{1+|\lambda|}{|\operatorname{Re}\lambda|}\right).
	\end{equation}
	We now separate the terms of order one in $\Lambda$ by writing
	\begin{equation*}
		\Lambda_\tr:=
		\begin{pmatrix}
			D_1 & \mathcal{H}_h\partial_x\\
			0 & D_2
		\end{pmatrix},
		\qquad B:=\Lambda-\Lambda_\tr\in\mathcal{L}(\mathscr{H}).
	\end{equation*}
	By triangularity we have
	\begin{equation*}
		(\lambda-\Lambda_\tr)^{-1}
		=
		\begin{pmatrix}
			R_1 & R_1\mathcal{H}_h\partial_xR_2\\
			0 & R_2
		\end{pmatrix}.
	\end{equation*}
	Fix $\delta>0$ and suppose that $|\operatorname{Re}\lambda|\geq \delta|\lambda|$ and $|\lambda|\geq1$. The second estimate in \eqref{resolvent bounds} gives a uniform bound on $R_2$ from $L^2_0$ to $H^1_0$ in this region. In particular, the derivative in the upper right entry causes no loss in the decay rate, and all three nonzero entries are $O_\delta(|\lambda|^{-1})$ as operators on $L^2_0$. Since $B$ is bounded, a Neumann series for the inverse of $I-B(\lambda-\Lambda_\tr)^{-1}$ gives
	\begin{equation}\label{minimal growth}
		\lambda\in\rho(\Lambda),\qquad
		\|(\lambda-\Lambda)^{-1}\|_{\mathscr{H}\to\mathscr{H}}
		\leq C_\delta|\lambda|^{-1}
	\end{equation}
	provided $|\operatorname{Re}\lambda|\geq\delta|\lambda|$ and $|\lambda|$ is sufficiently large.

	We can now apply the completeness theorem of Dunford and Schwartz \cite[Corollary~XI.9.31]{DS} as stated in \cite[Theorem~2.1]{Krainer}. Indeed, the inclusion of $D(\Lambda)$, equipped with its graph norm, into $\mathscr{H}$ is Hilbert--Schmidt by the equivalence of norms proved above and the convergence of $\sum_{k\neq0}(1+k^2)^{-1}$. For an inclusion in the Schatten class $\mathfrak{S}_2$, it suffices to exhibit rays of minimal resolvent growth such that the angle between any two successive rays is at most $\pi/2$. By \eqref{minimal growth} we may take the six rays $\arg\lambda=j\pi/3$, $j=0,\ldots,5$, for which the angle between successive rays is $\pi/3<\pi/2$. This proves the density of $\mathcal{E}$ in $\mathscr{H}$.

	To obtain density in the remaining spaces, we first note that \eqref{regularity estimate} applied successively to the members of a Jordan chain implies that they are all smooth. Fix $z_0\in\rho(\Lambda)$ and let $R_0:=(z_0-\Lambda)^{-1}$. For any integer $k\geq0$, $R_0^k$ is a bounded isomorphism of $\mathscr{H}$ onto $H^k_0$. Moreover, $R_0^k\mathcal{E}=\mathcal{E}$, since $R_0$ acts invertibly on the span of each Jordan chain. Given $f\in H^k_0$, we may thus approximate $(z_0-\Lambda)^kf$ in $\mathscr{H}$ by elements of $\mathcal{E}$ and apply $R_0^k$ to obtain the desired approximation to $f$ in $H^k_0$. The result for arbitrary $s\in\mathbb{R}$ follows from the density of $H^k_0$ in $H^s_0$ for $k\geq s$. Finally, for a given element of $\mathcal{E}$ we need only take the span of the finitely many Jordan chains entering into its representation to obtain the required invariant subspace.
\end{proof}

\subsection{Proof of the criterion}
\begin{proof}[Proof of Theorem~\ref{thm: Hadamard instability}]
	Fix $s\in\mathbb{R}$ and $\ell\geq0$. We would like to replace the pairs $u_n$ of Lemma~\ref{lem: approximate eigenvectors} by elements of $\mathcal{E}$ without appreciably increasing the error in \eqref{bounds for approximate eigenvectors}. To this end we take $M=2$ in that lemma and fix an integer $k\geq\max\{s+\ell+1,0\}$. By Lemma~\ref{lem: density} we can choose $v_n\in\mathcal{E}$ such that $\|v_n-u_n\|_{H^k}\leq n^{-4}$. As $\Lambda$ is of order one and $|\lambda_n|=O(n)$, we have, for all sufficiently large $n$,
	\begin{equation}\label{initial data}
		\|v_n\|_{H^s}\geq\tfrac{1}{2},\qquad
		\|v_n\|_{H^{s+\ell}}\leq Cn^\ell,\qquad
		\|r_n\|_{H^{s+\ell}}\leq Cn^{-2},\quad
		r_n:=(\lambda_n-\Lambda)v_n.
	\end{equation}
	By Lemma~\ref{lem: density}, there exists a finite-dimensional $\Lambda$-invariant subspace $F_n$ of $\mathcal{E}$ containing $v_n$, and hence also $r_n$. On this space we can solve the evolution problem for all real times by setting $S_n(t):=\exp(t\Lambda|_{F_n})$. Applying the variation of constants formula in $F_n$, we obtain
	\begin{equation}\label{Duhamel formula}
		e^{\lambda_nt}v_n=S_n(t)v_n
		+\int_0^t e^{\lambda_n\tau}S_n(t-\tau)r_n\,d\tau.
	\end{equation}
	We would like the exponential on the left-hand side of \eqref{Duhamel formula} to compensate for the factor $n^\ell$ in \eqref{initial data} in a time tending to zero. Writing $\alpha_n:=\operatorname{Re}\lambda_n\asymp\sqrt{n}$, we therefore take $\theta_n:=(\ell+2)\log n/\alpha_n\to0$ and let
	\begin{equation*}
		\mathcal{R}_n:=
		\max_{f\in\{v_n,r_n\}\setminus\{0\}}\;
		\max_{0\leq t\leq\theta_n}
		\frac{\|S_n(t)f\|_{H^s}}{\|f\|_{H^{s+\ell}}}.
	\end{equation*}
	Notice that we have allowed both $v_n$ and $r_n$ as initial data in the definition of $\mathcal{R}_n$. We can therefore estimate both terms on the right-hand side of \eqref{Duhamel formula} in terms of the same quantity. Taking $t=\theta_n$, dividing by $\exp(\alpha_n\theta_n)$ and using \eqref{initial data}, we find
	\begin{equation*}
		\frac{1}{2}\leq\mathcal{R}_n
		\left(Cn^\ell e^{-\alpha_n\theta_n}+\frac{Cn^{-2}}{\alpha_n}\right)
		\leq C\mathcal{R}_n n^{-2}.
	\end{equation*}
	In particular, $\mathcal{R}_n\geq cn^2$. By continuity the maximum is attained at some $f_n$ and $t_n\in[0,\theta_n]$. Since at $t=0$ the quotient is at most one, we have $t_n>0$ for $n$ sufficiently large. The solutions
	\begin{equation*}
		W_n(t):=\frac{S_n(t)f_n}{\sqrt{\mathcal{R}_n}\,\|f_n\|_{H^{s+\ell}}}
	\end{equation*}
	then satisfy $\|W_n(0)\|_{H^{s+\ell}}=\mathcal{R}_n^{-1/2}\to0$ and $\|W_n(t_n)\|_{H^s}=\mathcal{R}_n^{1/2}\to\infty$. As $\Lambda$ preserves real-valued functions, the real and imaginary parts of $W_n$ are themselves solutions. At time $t_n$ at least one of these has $H^s$ norm greater than or equal to $\|W_n(t_n)\|_{H^s}/\sqrt{2}$, while the initial $H^{s+\ell}$ norm of either is at most that of $W_n(0)$. Choosing this part for each $n$ and taking $\ell:=\max\{r-s,0\}$ gives \eqref{norm inflation}.

	This immediately rules out the estimate in the statement of the theorem. Finally, suppose that a realization of $\Lambda$ on $H^\sigma_0$ agreeing with \eqref{linearized equation for nu}--\eqref{linearized equation for psi} on smooth pairs of mean zero generated a $C_0$-semigroup. By uniqueness of classical solutions, applying this semigroup to the initial data just constructed would give precisely the above solutions. Local boundedness of the semigroup contradicts \eqref{norm inflation} with $r=s=\sigma$.
\end{proof}

\begin{remark}[The varying conformal modulus]\label{rem: conformal modulus}
	Let us return to the case where $\widetilde{\theta}$ and $\widetilde{\chi}$ are obtained by linearizing about a smooth embedded wave as in Section~\ref{sect: Linearization}. In passing to the variables $(\nu_p,\psi_p)$ we have eliminated the variation $h_p$ of the conformal mean depth. We explain how to recover $h_p$ and, at the same time, verify that the solutions of Theorem~\ref{thm: Hadamard instability} give rise to solutions of the full linearized water wave problem.

	Given a real-valued solution $(\nu_p,\psi_p)$, we fix the freedom in the choice of horizontal coordinate by setting
	\begin{equation}\label{reconstruction of the perturbation}
		R:=\frac{\Upsilon_p}{\widetilde{\Upsilon}_x}
		=-\mathcal{H}_h^{-1}P_0\!\left(\frac{\nu_p}{\widetilde{J}}\right)
		+i\frac{\nu_p}{\widetilde{J}}
		\quad\text{on }\Gamma,\qquad
		h_p:=\left[\frac{\nu_p}{\widetilde{J}}\right].
	\end{equation}
	By the formulas in Section~\ref{subsect: Hilbert transform}, $R$ extends to a periodic holomorphic function in the strip whose imaginary part is equal to $h_p$ on the bed. Similarly, letting
	\begin{equation*}
		q:=\psi_p+\frac{\gamma}{2}\partial_x^{-1}\nu_p
	\end{equation*}
	we obtain a periodic holomorphic function $B$ with trace $q-i\mathcal{H}_hq$ on $\Gamma$ and with imaginary part zero on the bed. Solving \eqref{eq: holomorphic variation} for the variations of the conformal map and the complex potential gives
	\begin{equation*}
		\Upsilon_p:=\widetilde{\Upsilon}_x R,\qquad
		\phi_p+i\zeta_p:=B+(\widetilde{\phi}_x+i\widetilde{\zeta}_x)R .
	\end{equation*}
	Both functions are periodic, as required to keep the potential increment fixed. Taking imaginary parts on the bed, we obtain $\eta_p=h_p\widetilde{\xi}_x$ and $\zeta_p=h_p\widetilde{\phi}_x$. Since the horizontal mean of a periodic holomorphic function is independent of the height at which it is evaluated, this gives $[\eta_p]=h_p$ and $[\zeta_p]=\widetilde{\kappa} h_p$. On the upper boundary $\Gamma$ we recover \eqref{eq: traces} with $\widetilde{\Phi}_p=q$ and $\widetilde{Z}_p=-\mathcal{H}_hq$. In particular,
	\begin{equation*}
		\zeta_p=\gamma\widetilde{\eta}\eta_p+\widetilde{\theta}\nu_p-\mathcal{H}_hq.
	\end{equation*}
	It remains to check the two boundary conditions on the free surface. First, \eqref{linearized equation for nu} gives $\partial_t\nu_p=-\widetilde{J}\mathcal{W}_p$, where $\mathcal{W}_p$ is defined in \eqref{eq: Wp}. Differentiating \eqref{reconstruction of the perturbation} with respect to time, we obtain $\partial_t R=\mathcal{H}_h^{-1}P_0\mathcal{W}_p-i\mathcal{W}_p$ on $\Gamma$ and $\partial_t h_p=-[\mathcal{W}_p]$. Multiplying the first identity by $\widetilde{\Upsilon}_x$, we recover \eqref{eq: kin linearized} with the normalization \eqref{kin2}, while the second gives the evolution equation for the depth in \eqref{constraints}. Next, setting $E_p(t):=[\widetilde{\theta} q_x+\widetilde{\chi}\nu_p]$ in \eqref{eq: bernoulli variation 2}, we see that the linearized dynamic boundary condition follows from \eqref{linearized equation for psi}. In the fluid, the real and imaginary parts of $B$ expressed in physical coordinates give the Eulerian variations of the potential and its harmonic conjugate, respectively. The variation of the pressure is then determined by linearizing \eqref{bernoulli}.

	Finally, on the spaces of traces satisfying our volume and gauge conditions, the map
	\begin{equation*}
		(\nu_p,\psi_p)\longmapsto
		\left(\frac{\nu_p}{\sqrt{\widetilde{J}}},q\right)
	\end{equation*}
	and its inverse are bounded in $H^s$ for every $s\in\mathbb{R}$. We therefore obtain \eqref{norm inflation} for the pair consisting of the normal displacement of the free surface and the trace of the Eulerian variation of the potential. In particular, nowhere in this argument have we imposed the additional constraint $h_p=0$.
\end{remark}

\subsection{The case of a positive Taylor coefficient}
We conclude this section by considering waves for which the Taylor coefficient is strictly positive on the entire free surface. The following energy estimate precludes the conclusion of Theorem~\ref{thm: Hadamard instability} for such waves. We emphasize that the constant in the estimate depends on $T$, so that the estimate is quite consistent with the existence of exponentially growing modes.

\begin{lemma}\label{lem: energy estimate}
	Fix $h>0$ and $\gamma\in\mathbb{R}$, and suppose that $\widetilde{\theta},\widetilde{\chi}$ are smooth, real-valued and periodic, with $\inf\widetilde{\chi}>0$. Then for each $T>0$ there exists a constant $C_T$ such that all smooth solutions of \eqref{linearized equation for nu}--\eqref{linearized equation for psi} of mean zero satisfy
	\begin{equation}\label{energy estimate}
		\|U(t)\|_{L^2}\leq C_T\|U(0)\|_{H^{1/2}},\qquad 0\leq t\leq T .
	\end{equation}
\end{lemma}

\begin{proof}
	It is convenient here to work with the trace of the Eulerian variation of the potential. Writing $G:=\mathcal{H}_h\partial_x$, $\nu:=\nu_p$ and $q:=\psi_p+\frac{\gamma}{2}\partial_x^{-1}\nu$, we have
	\begin{equation*}
		\nu_t=Gq-\partial_x(\widetilde{\theta}\nu),\qquad
		q_t=-P_0(\widetilde{\theta} q_x+\widetilde{\chi}\nu)+\gamma\mathcal{H}_h q.
	\end{equation*}
	As the symbol of $G$ is $k\tanh(hk)$ and $[q]=0$, the positivity of $\widetilde{\chi}$ gives
	\begin{equation*}
		E(t):=\langle\widetilde{\chi}\nu,\nu\rangle+\langle Gq,q\rangle
		\asymp \|\nu\|_{L^2}^2+\|q\|_{H^{1/2}}^2 .
	\end{equation*}
	Differentiating $E$ with respect to time, we see that the two terms involving both $\nu$ and $q$ cancel. Moreover, the term involving $\gamma$ vanishes since $\mathcal{H}_h$ is skew-adjoint and commutes with $G$. Integrating the remaining terms by parts, we find
	\begin{equation*}
		E'(t)=\int_{\mathbb{T}}
		(\widetilde{\chi}'\widetilde{\theta}-\widetilde{\chi}\widetilde{\theta}')
		|\nu|^2\,dx+
		\big\langle\big(\widetilde{\theta}'G
		-[G,\widetilde{\theta}]\partial_x\big)q,q\big\rangle ,
	\end{equation*}
	where $[G,\widetilde{\theta}]$ denotes the commutator of $G$ with multiplication by $\widetilde{\theta}$. To estimate the last term, we claim that $[G,\widetilde{\theta}]$ is bounded on $H^{-1/2}$. Indeed, since the symbol of $G$ is Lipschitz, the $(k,j)$ entry of the matrix of the commutator in Fourier variables is bounded in absolute value by $C|k-j|\,|\widehat{\widetilde{\theta}}(k-j)|$. Introducing the weights for the $H^{-1/2}$ norm gives at most an additional factor of $(1+|k-j|)^{1/2}$. The resulting convolution kernel is summable by the smoothness of $\widetilde{\theta}$, proving the claim. Pairing $H^{-1/2}$ with $H^{1/2}$, we thus obtain $|E'|\leq CE$. Integrating this inequality and recalling that $\partial_x^{-1}$ maps $L^2_0$ into $H^1_0$ gives \eqref{energy estimate}.
\end{proof}

\section{The spectral problem on the branch}\label{sect: Spectral problem}

In this section, we come back to the branch $\mathcal C$ (cf.~Section~\ref{subsect: Presentation}) and derive the eigenvalue problem satisfied by a Floquet mode, written on Fourier coefficients. This allows us to study the spectral stability with respect to co-periodic perturbations (case $\mu = 0$) or localized perturbations (all $\mu\in(-\frac{1}{2},\frac{1}{2}]$). In the rest of the section, we fix $g=1$, $\gamma=-5$ and $h=2$. For ease of notation, we drop the tildes on the steady wave, but keep them on the Eulerian variations $\widetilde\Phi_p$, $\widetilde Z_p$ and $\widetilde P_p$.

Recall that $\partial_t\mathbf U_p=\Lambda\mathbf U_p$, where $\mathbf U_p=(\nu_p,\psi_p)^\top$ and $\Lambda=\mathcal J\mathcal A$ (cf.~Sections~\ref{subsect: Hamiltonian structure} and~\ref{sect: Hadamard instability}). Given $m\in(m_T,\bar m]$, a co-periodic eigenvalue is a $\lambda\in\mathbb C$ such that
\begin{align*}
 \Lambda\mathbf U_p=\lambda\mathbf U_p,\qquad
 \mathbf U_p\in H^1(\mathbb T;\mathbb C)^2\setminus\{0\},\qquad
 [\nu_p]=[\psi_p]=0 .
\end{align*}
The two conditions on the means fix the volume of fluid and the additive constant of the potential (cf.~\eqref{def: psi}). Moreover, we recall that such a formulation allows for variations in the conformal depth $h_p=e^{\lambda t}[\nu_p/J]$, see also Remark~\ref{rem: conformal modulus}. Finally, in order to study stability with respect to localized perturbations, we will use Floquet--Bloch analysis (see~\cite{Kuchment,KP}). Introducing the Floquet--Bloch parameter $\mu \in (-\frac{1}{2}, \frac{1}{2}]$, such a study amounts to considering perturbations which are multiplied by $e^{2\pi i\mu}$ after one period, the case $\mu = 0$ corresponding to co-periodic perturbations.

\subsection{The eigenvalue problem in Fourier series}\label{subsect: Fourier series}

Given $\mu\in(-1/2,1/2]$, we look for solutions of the form
\begin{align*}
 \begin{pmatrix}\nu_p\\ \widetilde\Phi_p\end{pmatrix}(t,x)
 =e^{\lambda t}\begin{pmatrix}f\\-ip\end{pmatrix}(x)
 =e^{\lambda t}\sum_{j\in\mathbb Z}
 \begin{pmatrix}f_j\\-ip_j\end{pmatrix}e^{i(j+\mu)x}.
\end{align*}
 Since $\mu$ is fixed, we identify a function with its Fourier coefficients, so that the derivative $D_x$ is the multiplication by $i(j+\mu)$ at the index $j$. In particular, $-iD_x$ and $\tanh(-2iD_x)$ are the multiplications by $j+\mu$ and $\tanh(2(j+\mu))$. In the proof of Lemma~\ref{lem: Floquet modes} below, we show that the linearized equations reduce to
\begin{equation}\label{eq: frequency variables}
 -D_x(\theta f+\tanh(-2iD_x)p)=\lambda f,\qquad -\theta D_xp-i\big(\chi f-5\tanh(-2iD_x)p\big)=\lambda p .
\end{equation}
Since $\theta$ is not constant, the terms of order one $-D_x(\theta f)$ and $-\theta D_xp$ are not diagonal in Fourier coefficients. Therefore, we use the change of variables
\begin{align*}
 u\bydef\theta f+\tanh(-2iD_x)p,\qquad\text{that is,}\qquad f=a(u-\tanh(-2iD_x)p),\qquad a\bydef\frac1\theta ,
\end{align*}
so that $e^{\lambda t}u=\zeta_p-\gamma\eta\eta_p$ by \eqref{eq: zeta combination}. Multiplying the second equation in \eqref{eq: frequency variables} by $a$ and letting $b\bydef\chi/\theta^2$, we obtain
\begin{equation}\label{spectral problem}
 -D_xu=\lambda a(u-\tanh(-2iD_x)p),\qquad -D_xp-ib(u-\tanh(-2iD_x)p)+5ia\tanh(-2iD_x)p=\lambda ap ,
\end{equation}
where the terms of order one, $-D_xu$ and $-D_xp$, are now diagonal in Fourier coefficients. More precisely, we have the following result.
\begin{lemma}\label{lem: Floquet modes}
 Let $\mu\neq0$. The linearized Euler equations admit a nontrivial smooth Floquet mode of exponent $\mu$, preserving the vorticity and having time dependence $e^{\lambda t}$, if and only if there exists a nontrivial smooth pair $(u,p)$ of the same exponent satisfying \eqref{spectral problem}. Moreover, the normal displacement and the trace of the Eulerian variation of the potential are given by $e^{\lambda t}a(u-\tanh(-2iD_x)p)/\sqrt J$ and $-ie^{\lambda t}p$ respectively.
\end{lemma}
\begin{proof}
 Since the perturbation preserves the vorticity, the variation of the velocity is the gradient of a harmonic function $\widetilde\Phi_p$, with $\partial_Y\widetilde\Phi_p=0$ on the bed by \eqref{kinematic bottom}. Since $e^{2\pi i\mu}\neq1$, we can choose the additive constant so that $\widetilde\Phi_p(t,X+2\pi,Y)=e^{2\pi i\mu}\widetilde\Phi_p(t,X,Y)$. Now, let $\widetilde Z_p$ be the harmonic conjugate of $\widetilde\Phi_p$ vanishing on the bed. As in Section~\ref{subsect: Hilbert transform}, the Fourier coefficients of $\widetilde\Phi_p$ and $\widetilde Z_p$ in the strip are given by $-ip_j\cosh(ky)/\cosh(2k)$ and $p_j\sinh(ky)/\cosh(2k)$, where $k=j+\mu$. Consequently, $\widetilde Z_p=i\tanh(-2iD_x)\widetilde\Phi_p$ and $\sqrt J\,\partial_{\mathbf n}\widetilde\Phi_p=-iD_x\tanh(-2iD_x)\widetilde\Phi_p$ on $\Gamma$.

 Then, the right-hand side of \eqref{kinematic top} is $-\partial_x(\Psi(t,\xi,\eta))$, and the variation of $\Psi(t,\xi,\eta)$ is $\widetilde Z_p+\theta\nu_p$ by \eqref{eq: base velocity}. For the dynamic boundary condition, we use \eqref{eq: bernoulli variation}, \eqref{eq: transport} and \eqref{eq: pressure}, where $E_p=0$ since all the other terms have Floquet exponent $\mu\neq0$. We obtain
 \begin{equation}\label{evolution equations for the modes}
  \partial_t\nu_p=-iD_x\tanh(-2iD_x)\widetilde\Phi_p-\partial_x(\theta\nu_p),\qquad
  \partial_t\widetilde\Phi_p=-\chi\nu_p-\theta\partial_x\widetilde\Phi_p-i\gamma\tanh(-2iD_x)\widetilde\Phi_p .
 \end{equation}
 Substituting $(\nu_p,\widetilde\Phi_p)=e^{\lambda t}(f,-ip)$ and using that $\gamma=-5$, we obtain \eqref{eq: frequency variables}, and thus \eqref{spectral problem}. Conversely, given a solution of \eqref{spectral problem}, we recover the variation of the velocity using the above harmonic extensions, and the variation of the pressure by linearizing \eqref{bernoulli}. The linearized boundary conditions then follow from \eqref{evolution equations for the modes}. Finally, if $f=0$, then $D_x\tanh(-2iD_x)p=0$ by \eqref{eq: frequency variables}, so that $p=0$ and $u=0$.
\end{proof}

Note that \eqref{spectral problem} makes sense for $\mu=0$ as well, in which case we keep both Fourier coefficients at $j=0$. The next lemma shows that this does not change the nonzero eigenvalues.
\begin{lemma}\label{lem: co-periodic modes}
 Let $\mu=0$ and $\lambda\neq0$. Then \eqref{spectral problem} possesses a nontrivial smooth solution if and only if $\lambda$ is an eigenvalue of $\Lambda$ on the pairs of mean zero. Moreover, the corresponding perturbation preserves the volume and the increment of the potential.
\end{lemma}
\begin{proof}
 Taking the mean in \eqref{eq: frequency variables}, we get $[f]=0$ and $\lambda[p]=-[\theta D_xp+i\chi f]$. Since $D_x$ and $\tanh(-2iD_x)$ vanish on constants, $q\bydef-iP_0p$ satisfies
 \begin{align*}
  \lambda f=\mathcal H_2\partial_x q-\partial_x(\theta f),\qquad
  \lambda q=-P_0(\chi f+\theta\partial_x q)+\gamma\mathcal H_2q .
 \end{align*}
 These are the equations in the proof of Lemma~\ref{lem: energy estimate} with $\nu_p=f$ and $\psi_p=q-\frac{\gamma}{2}\partial_x^{-1}f$, the sign of $\chi$ being only used there to estimate the energy. Conversely, given an eigenvector of $\Lambda$, which is smooth by Lemma~\ref{lem: density}, we recover $f$ and $P_0p=iq$, and the mean equation determines $[p]$ since $\lambda\neq0$. We conclude the proof using Remark~\ref{rem: conformal modulus}.
\end{proof}

Since $\eta$ is real and even, so are $a$ and $b$. Consequently, conjugating the Fourier coefficients of a solution of \eqref{spectral problem} gives a solution for $-\overline\lambda$, so that $-\overline\lambda$ is an eigenvalue whenever $\lambda$ is. Moreover, $(u(x),p(x))\mapsto(u(-x),-p(-x))$ changes $(\mu,\lambda)$ into $(-\mu,-\lambda)$. In particular, for $\mu\in\{0,1/2\}$, the eigenvalues come in quadruplets $\lambda,\overline\lambda,-\lambda,-\overline\lambda$, since $-(j+1/2)=(-j-1)+1/2$.

In the rest of the paper, we write \eqref{spectral problem} as
\begin{equation}\label{undivided problem}
 (F-\lambda G)V=0,\quad
 F\bydef\begin{pmatrix}-D_x&0\\-ib&-D_x+i(5a+b)\tanh(-2iD_x)\end{pmatrix},\quad
 G\bydef\begin{pmatrix}a&-a\tanh(-2iD_x)\\0&a\end{pmatrix},
\end{equation}
where $V\bydef(u,p)^\top$ and the products by $a$ and $b$ are discrete convolutions. At $m=\bar m$, we have $\theta=A$ and $\chi=1$, so that $a=1/A$ and $b=1/A^2$. Consequently, \eqref{undivided problem} is diagonal by blocks in Fourier coefficients, and the two eigenvalues associated to the mode $j$ are $-i\omega_\pm(j+\mu)$, where
\begin{align*}
 \omega_\pm(k)\bydef Ak-\frac52\tanh(2k)\pm\sqrt{k\tanh(2k)+\frac{25}4\tanh(2k)^2}\in\mathbb R .
\end{align*}
In particular, all the eigenvalues are purely imaginary at $m=\bar m$. Since the eigenvalues off the imaginary axis come in pairs $\lambda,-\overline\lambda$, an eigenvalue can only leave the imaginary axis after colliding with another eigenvalue.

\subsection{Computation of $a$ and $b$ using first derivatives}

Let $W\bydef\zeta_y-\gamma\eta\xi_x$ on $\Gamma$, so that $\theta=W/J$ by \eqref{def: theta and chi}, and let $\beta$ be the angle of inclination of the free surface, that is $\xi_x+i\eta_x=\sqrt Je^{i\beta}$. By \eqref{eq: chi equivalent}, we have $W^2=(Q-2\eta)J$ and
\begin{equation}\label{eq: b and d}
 a=\frac{W}{Q-2\eta},\qquad
 b=\frac{\xi_x}{Q-2\eta}+\beta_x .
\end{equation}
Since $W=A>0$ at $m=\bar m$ (cf.~\eqref{laminar flow}), \eqref{nondegeneracy} implies that $W>0$ along the branch. However, the computation of $\beta_x$ requires two derivatives of the steady wave, whereas the constructive proofs of~\cite{CH} control the first derivatives only. In this section, we get rid of the second derivatives using the equations of the steady wave.

First, we recall some notation from~\cite{CH}. We denote by $\ell^1$ and $X$ the Banach spaces of complex sequences $v=(v_n)_{n\in\mathbb Z}$ with finite norms
\begin{align*}
 \|v\|_{\ell^1}\bydef\sum_{n\in\mathbb Z}|v_n|\qquad\text{and}\qquad
 \|v\|_X\bydef\sum_{n\in\mathbb Z}(1+|n|)|v_n| .
\end{align*}
Both $\ell^1$ and $X$ are Banach algebras for the discrete convolution $*$. As above, we identify a periodic function with its Fourier coefficients. Translating the strip of~\cite{CH} by $h$, a steady wave is given by $Q\in\mathbb R$ and the trace $\eta\in X$, which is real and even, with $[\eta]=2$ and $\zeta=m+\frac\gamma2\eta^2$ on $\Gamma$ (cf.~\eqref{eq: steady wave}). Then, $\eta_x=D_x\eta$, $\xi_x=\eta_y=D_y\eta$ and $\zeta_y=D_y\zeta$, where $D_x$ and $D_y$ are the Fourier multipliers given by
\begin{align*}
 (D_xv)_n=in v_n,\qquad (D_yv)_n=\omega_n v_n,\qquad
 \omega_0=\frac1h,\qquad \omega_n=|n|\coth(|n|h)\quad(n\neq0).
\end{align*}
In particular, $\|D_xv\|_{\ell^1},\|D_yv\|_{\ell^1}\leq\|v\|_X$ for all $v\in X$. Now, letting $\delta\bydef\eta-2$, we obtain
\begin{equation}\label{identity for W}
 \xi_x=1+D_y\delta,\qquad
 W=5+\frac m2+5\delta+5\left(\delta D_y\delta-\frac12D_y(\delta^2)\right).
\end{equation}
Consequently, the coefficient $a$ only involves $Q$, $\delta$ and $D_y\delta$. For $b$, we have the following result.
\begin{lemma}\label{lem: first derivatives}
 Along the branch $\mathcal C$, the coefficient $b$ satisfies
 \begin{equation}\label{identity for d}
  Wb=\xi_x a-5\eta_x^2+i\tanh(-2iD_x)\big((5\xi_x+a)\eta_x\big).
 \end{equation}
 In particular, $a$, $b$ and $\chi=b/a^2$ only involve first derivatives of the steady wave.
\end{lemma}
\begin{proof}
 By \eqref{eq: base velocity}, we have $U-iV=\theta(\xi_x-i\eta_x)=W/\Upsilon_x$ on the free surface. Let us consider the holomorphic function
 \begin{align*}
  \Xi\bydef\frac{\zeta_y+i\zeta_x}{\Upsilon_x}=(U-iV+\gamma Y)\circ\Upsilon .
 \end{align*}
 By \eqref{nondegeneracy}, $\Upsilon_x$ does not vanish on the closed strip, and both $\Xi$ and $\Upsilon_x$ are real on the bed. Moreover, $\Xi=W/\Upsilon_x+\gamma\eta$ on $\Gamma$. Differentiating and multiplying by $\Upsilon_x=\sqrt J e^{i\beta}$, we get
 \begin{align*}
  \Xi_x\Upsilon_x
  =W_x-W\left(\frac{J_x}{2J}+i\beta_x\right)+\gamma\eta_x(\xi_x+i\eta_x)
  =(\gamma\xi_x-a)\eta_x+i(\gamma\eta_x^2-W\beta_x),
 \end{align*}
 where we used that $W_x-WJ_x/(2J)=-J\eta_x/W=-a\eta_x$, since $W^2/J=Q-2\eta$.
 Since $\Xi_x\Upsilon_x$ is periodic, holomorphic and real on the bed, its imaginary part on $\Gamma$ is obtained by applying $-\mathcal H_2$ to its real part (cf.~Section~\ref{subsect: Hilbert transform}). Using that $\gamma=-5$, this implies that
 \begin{align*}
  \gamma\eta_x^2-W\beta_x=-i\tanh(-2iD_x)\big((5\xi_x+a)\eta_x\big).
 \end{align*}
 We conclude the proof using that $Wb=\xi_x a+W\beta_x$ by \eqref{eq: b and d}.
\end{proof}

Note that the proof of Lemma~\ref{lem: first derivatives} only involves functions in the strip. Consequently, \eqref{identity for W} and \eqref{identity for d} still hold for $-1\leq m\leq m_T$, which allows us to follow the eigenvalues beyond $m_T$. However, the conclusions for the physical problem are restricted to $m>m_T$.

\subsection{Localized perturbations}\label{subsect: localized}

In this section, we relate the eigenvalues of \eqref{spectral problem} to the spectrum for localized perturbations $(\nu_p,\widetilde\Phi_p)\in L^2(\mathbb R)^2$.
Taking the Fourier transform in $x$, the proof of Lemma~\ref{lem: Floquet modes} applies with $k\in\mathbb R$ and $E_p=0$. Consequently, \eqref{evolution equations for the modes} gives the operator $\Lambda_{\mathbb R}:H^1(\mathbb R)^2\to L^2(\mathbb R)^2$ defined as
\begin{equation}\label{eq: localized operator}
 \Lambda_{\mathbb R}\begin{pmatrix}f\\ q\end{pmatrix}
 \bydef\begin{pmatrix}
  -\partial_x(\theta f)+\mathcal H_2\partial_x q\\
  -\chi f-\theta\partial_x q+\gamma\mathcal H_2q
 \end{pmatrix},
\end{equation}
where $\mathcal H_2$ has symbol $-i\tanh(2k)$. As in the proof of Lemma~\ref{lem: density}, $\Lambda_{\mathbb R}$ is closed on $L^2(\mathbb R)^2$ with domain $H^1(\mathbb R)^2$. Now, given $U\in L^2(\mathbb R)^2$, let $\widehat U$ be its Fourier transform, with the factor $1/(2\pi)$ in the forward transform. Grouping the frequencies $j+\mu$, we have
\begin{equation}\label{eq: Bloch integral}
 U(x)=\int_{-1/2}^{1/2}e^{i\mu x}U_\mu(x)\,d\mu,\qquad
 U_\mu(x)\bydef\sum_{j\in\mathbb Z}\widehat U(j+\mu)e^{ijx},\qquad
 \|U\|_{L^2(\mathbb R)}^2=\int_{-1/2}^{1/2}\|U_\mu\|_{L^2(0,2\pi)}^2\,d\mu .
\end{equation}
Since multiplication by $\theta$ and $\chi$ shifts the frequencies by integers, $(\Lambda_{\mathbb R}U)_\mu=\Lambda_{\mathbb R,\mu}U_\mu$, where $\Lambda_{\mathbb R,\mu}$ is given by \eqref{eq: localized operator} on $H^1(\mathbb T)^2$, with the symbols evaluated at $j+\mu$. For $\mu\neq0$, the change of variables $(f,q)\mapsto(f,q-\frac{\gamma}{2}\partial_x^{-1}f)$, where $\partial_x^{-1}$ has symbol $1/(i(j+\mu))$, transforms $\Lambda_{\mathbb R,\mu}$ into $\mathcal J\mathcal A_\mu$, where $\mathcal A_\mu$ is obtained from \eqref{matrix A} by evaluating the symbols at $j+\mu$ and replacing $P_0$ by the identity. For $\mu=0$, if $\Lambda(\nu_p,\psi_p)^\top=\lambda(\nu_p,\psi_p)^\top$ with $\lambda\neq0$, the proof of Lemma~\ref{lem: co-periodic modes} provides the eigenvector of $\Lambda_{\mathbb R,0}$
\begin{equation}\label{eq: lift periodic}
 \begin{pmatrix}\nu_p\\ q-\lambda^{-1}[\chi\nu_p+\theta\partial_x q]\end{pmatrix},
 \qquad q\bydef\psi_p+\frac{\gamma}{2}\partial_x^{-1}\nu_p .
\end{equation}
\begin{proposition}\label{prop: localized}
 Let $\mu\in(-1/2,1/2]$. Every eigenvalue of $\Lambda_{\mathbb R,\mu}$ belongs to the approximate point spectrum of $\Lambda_{\mathbb R}$ on $L^2(\mathbb R)^2$. In particular, every nonzero eigenvalue of $\Lambda$ belongs to this spectrum.
\end{proposition}
\begin{proof}
 Let $V\in H^1(\mathbb T)^2$ satisfy $\Lambda_{\mathbb R,\mu_0}V=\lambda V$ and $\|V\|_{L^2(0,2\pi)}=1$. Since the derivatives of the symbols $ik$, $-i\tanh(2k)$ and $k\tanh(2k)$ are bounded on $\mathbb R$, there exists $C>0$ such that $\|(\Lambda_{\mathbb R,\mu}-\lambda)V\|_{L^2(0,2\pi)}\leq C|\mu-\mu_0|$. Now, let $I_n\bydef(-1/2,1/2)\cap(\mu_0-1/n,\mu_0+1/n)$ and define $U_n$ by \eqref{eq: Bloch integral}, with $(U_n)_\mu=V/\sqrt{|I_n|}$ on $I_n$ and zero elsewhere. Then $U_n\in H^1(\mathbb R)^2$, $\|U_n\|_{L^2(\mathbb R)}=1$ and $\|(\Lambda_{\mathbb R}-\lambda)U_n\|_{L^2(\mathbb R)}\leq C/n$. We conclude the proof using \eqref{eq: lift periodic}.
\end{proof}

\section{Enclosure of eigenvalues via Gershgorin disks}\label{sect: Existence of an unstable eigenvalue}

In this section, we present our computer-assisted approach for the enclosure of the eigenvalues of a problem of the form $(F-zG)V=0$, such as \eqref{undivided problem} with $z=\lambda$. Close to the bifurcation point, we apply it to a rescaled problem (cf.~Section~\ref{subsect: resonant branch}). It is based on a pseudo-diagonalization combined with a generalized Gershgorin circle theorem, as in~\cite{Cad25,vdAC,BCZ} (see also~\cite{FL,PBRT}). Since $F$ is unbounded and $G$ might not be invertible, we work with a shifted inverse. Given $s \in \mathbb C$ such that $F-sG$ is invertible, every solution of $(F-zG)V=0$ satisfies
\begin{align*}
 (F-sG)^{-1}GV=\frac1{z-s}V ,
\end{align*}
so that the solutions to $(F-zG)V=0$ are recovered thanks to the spectrum of $(F-sG)^{-1}G$. We now develop a generalized Gershgorin approach to enclose such a spectrum.

\subsection{A generalized Gershgorin circle theorem}

We use the sum norm on pairs of sequences, and simply write $\ell^1$ for $\ell^1(\mathbb Z;\mathbb C^2)$ and $X^2$ for $X\times X$. We assume that $F:X^2\to\ell^1$ and $G:\ell^1\to\ell^1$ are bounded, as is the case for \eqref{undivided problem}. Given $n=(i,j)\in\{1,2\}\times\mathbb Z$, we denote by $e_n$ the canonical vector of component $i$ and Fourier mode $j$, and we write $|n|\bydef|j|$.

Now, let $P$ be a bounded operator on $\ell^1$ with a bounded inverse. We define
\begin{align*}
 \mathcal D\bydef P^{-1}(F-sG)^{-1}GP .
\end{align*}
In practice, the columns of $P$ approximate the eigenvectors of $(F-sG)^{-1}G$, so that $\mathcal D$ is close to being diagonal. We denote by $B_r(z)$ the open disk of radius $r$ centered at $z\in\mathbb C$. Given an index $n$, the $n$-th Gershgorin disk is $B_n\bydef\{\zeta\in\mathbb C:|\zeta-\mathcal D_{n,n}|\leq r_n\}$, where
\begin{equation}\label{eq: Gershgorin disks}
 r_n\bydef\sum_{k\neq n}|\mathcal D_{k,n}| .
\end{equation}
We recall the generalized Gershgorin circle theorem in our notations (cf.~\cite{FL,Cad25,BCZ,PBRT}).
\begin{theorem}\label{th: Gershgorin}
Let $\mathcal D$ be compact on $\ell^1$, let $\mathcal I$ be a finite set of indices and let $B$ be an open disk such that $0\notin\overline B$. Suppose that $B_n\subset B$ for all $n\in\mathcal I$, and that the other Gershgorin disks are contained in a closed disk disjoint from $\overline B$. Then $B$ contains exactly $|\mathcal I|$ eigenvalues of $\mathcal D$, counted with algebraic multiplicity.
\end{theorem}
Note that the Gershgorin disks of indices in $\mathcal I$ are allowed to intersect. Moreover, given weights $(w_n)$ such that $0<\inf_n w_n\leq\sup_n w_n<\infty$, dividing each column $Pe_n$ by $w_n$ leaves the diagonal of $\mathcal D$ unchanged and replaces $r_n$ by $r_n(w)\bydef w_n^{-1}\sum_{k\neq n}w_k|\mathcal D_{k,n}|$. This can allow, in practice, to get disjoint disks when $w_n=1$ does not.
\subsection{Enclosure of the Gershgorin disks}
The main difficulty in applying the previous theorem is that the entries of $\mathcal D$ are not explicit. However, given a diagonal operator $\bar{\mathcal D}$, we have $|\mathcal D_{n,n}-\bar{\mathcal D}_{n,n}|+r_n=\|(\mathcal D-\bar{\mathcal D})e_n\|_{\ell^1}$. Consequently, it suffices to control the error between $\bar{\mathcal D}_{n,n}e_n$ and the column $\mathcal De_n$, which is the solution of
\begin{equation}\label{eq: column problem}
 f_n(V)=0,\qquad f_n(V)\bydef(F-sG)PV-GPe_n .
\end{equation}
Let $z_0\neq s$ be an approximate eigenvalue of $(F-zG)V=0$. For instance, if $Pe_n$ is an associated approximate eigenvector and $\bar{\mathcal D}_{n,n}=1/(z_0-s)$, then
\begin{equation}\label{eq: column residual}
 f_n(\bar{\mathcal D}_{n,n}e_n)=\frac{(F-z_0G)Pe_n}{z_0-s}
\end{equation}
is the residual of the approximate eigenpair. Similarly as in~\cite[Section~4.1]{BCZ}, we solve \eqref{eq: column problem} using an approximate inverse made of a finite part and a tail. Given $N\in\mathbb N$, let $\pi^{\leq N}$ and $\pi^{>N}$ be the projections on the Fourier modes $|j|\leq N$ and $|j|>N$ respectively, in both components. Given $K_1\in\mathbb N$, we choose
\begin{align*}
 P=P_K+\pi^{>K_1},\qquad \widehat A=A_K+A_\infty,\qquad A_\infty\bydef D_\infty^{-1}\pi^{>K_1},
\end{align*}
where $P_K=\pi^{\leq K_1}P_K\pi^{\leq K_1}$ and $A_K=\pi^{\leq K_1}A_K\pi^{\leq K_1}$ are matrices, $A_K$ being an approximate inverse of $\pi^{\leq K_1}(F-sG)P_K$. Moreover, $D_\infty$ is block diagonal in Fourier coefficients, vanishes on $|j|\leq K_1$, is invertible from $\pi^{>K_1}X^2$ to $\pi^{>K_1}\ell^1$, and $F-D_\infty$ is bounded on $\ell^1$ (cf.~\cite{code}). The following lemma provides an enclosure of all the Gershgorin disks at once.
\begin{lemma}\label{lem: inverse columns}
Let $(x_n)$ be weights such that $0<\inf_n x_n\leq\sup_n x_n<\infty$, and let $\|V\|_x\bydef\sum_n x_n|V_n|$. Moreover, let $\bar{\mathcal D}$ be a diagonal operator, let $(\bar r_n)$ be positive radii, and let $Y_n,Z_n$ be constants satisfying
\begin{align*}
 Y_n\geq\|\widehat A f_n(\bar{\mathcal D}_{n,n}e_n)\|_x\qquad\text{and}\qquad
 Z_n\geq\|e_n-\widehat A(F-sG)Pe_n\|_x
\end{align*}
for all $n$. If
\begin{equation}\label{eq: column test}
 q\bydef\sup_n\frac1{x_n}\left(Z_n+\frac{Y_n}{\bar r_n}\right)<1,
\end{equation}
then $P$ and $F-sG$ are invertible and $\mathcal D$ is compact. Moreover, defining $w_n\bydef x_n-Z_n$, we have
\begin{equation}\label{eq: disk inclusion}
 |\mathcal D_{n,n}-\bar{\mathcal D}_{n,n}|+r_n(w)\leq q\bar r_n<\bar r_n
 \qquad\text{for all }n .
\end{equation}
\end{lemma}
\begin{proof}
Let $\mathcal N\bydef I-\widehat A(F-sG)P=\pi^{\leq K_1}-\widehat A\big((F-sG)P-D_\infty\big)$. Since the term in parentheses is bounded on $\ell^1$, $\mathcal N$ maps $\ell^1$ into $X^2$. Moreover, \eqref{eq: column test} gives $\|\mathcal NV\|_x\leq\sum_n Z_n|V_n|\leq q\|V\|_x$ for all $V\in\ell^1$. Hence, $I-\mathcal N$ is invertible on $\ell^1$ by a Neumann series argument, and on $X^2$ since $V-\mathcal NV\in X^2$ implies $V\in X^2$. In particular, $P_K$ is injective and $A_K$ is surjective, so that both matrices are invertible, and so is $F-sG$. The compactness of $\mathcal D$ follows from the compact embedding of $X^2$ in $\ell^1$. Now, we have $(1-q)x_n\leq w_n\leq x_n$ and
\begin{align*}
 \|V\|_w=\|V\|_x-\sum_n Z_n|V_n|\leq\|(I-\mathcal N)V\|_x\qquad\text{for all }V\in\ell^1 .
\end{align*}
Taking $V=\mathcal De_n-\bar{\mathcal D}_{n,n}e_n$, so that $(I-\mathcal N)V=-\widehat Af_n(\bar{\mathcal D}_{n,n}e_n)$ by \eqref{eq: column problem}, we get
\begin{align*}
 w_n\big(|\mathcal D_{n,n}-\bar{\mathcal D}_{n,n}|+r_n(w)\big)\leq Y_n\leq\bar r_n(qx_n-Z_n)\leq q\bar r_n w_n .
\end{align*}
This concludes the proof.
\end{proof}

\subsection{Uniqueness of the eigenvalues in a given disk}

The previous analysis encloses the eigenvalues of $(F-zG)V=0$ for given operators $F$ and $G$. In Section~\ref{sect: Verification}, $F$ and $G$ depend on the parameter of the branch ($\ep$ or $m$), or on the Floquet exponent $\mu$ in Section~\ref{subsect: irrotational}, and our goal is to enclose branches of eigenvalues. To do so, we divide the range of the parameter into subintervals, and we verify the assumptions of Lemma~\ref{lem: inverse columns} on each subinterval, uniformly in the parameter (cf.~Section~\ref{subsect: approximation coefficients}). In order to join the eigenvalues enclosed on two adjacent subintervals, we need a local uniqueness result at their common endpoint. To this end, we use two radii $0<r<\rho$, and we increase the radius of $B_r(z_0)$ up to $\rho$ without enclosing any additional eigenvalue. This is achieved in the following proposition.
\begin{proposition}\label{lem: gershgorin}
Let $0<r<\rho$ and let $\mathcal I$ be a set of indices with $|n|\leq K_1$. Suppose that \eqref{eq: column test} holds with
\begin{equation}\label{eq: two disks}
 (\bar{\mathcal D}_{n,n},\bar r_n)=
 \begin{cases}
 \displaystyle\left(\frac1{z_0-s},\frac{r}{|z_0-s|(r+|z_0-s|)}\right)&\text{if }n\in\mathcal I,\\[6pt]
 \displaystyle\left(0,\frac1{\rho+|z_0-s|}\right)&\text{otherwise}.
 \end{cases}
\end{equation}
Then $(F-zG)V=0$ possesses exactly $|\mathcal I|$ eigenvalues in $B_r(z_0)$, counted with algebraic multiplicity. Moreover, all the other eigenvalues satisfy $|z-z_0|>\rho$.
\end{proposition}
\begin{proof}
The distance between the two disks in \eqref{eq: two disks} is equal to $\frac{\rho-r}{(r+|z_0-s|)(\rho+|z_0-s|)}>0$. Using Lemma~\ref{lem: inverse columns} and Theorem~\ref{th: Gershgorin}, the first disk contains exactly $|\mathcal I|$ eigenvalues of $\mathcal D$, and the other eigenvalues belong to the second disk. Indeed, let $\mathcal D_0$ be the diagonal part of $\mathcal D$ and let $\zeta$ be outside the two open disks. By \eqref{eq: disk inclusion}, both radii can be multiplied by $q<1$, so that $r_n(w)\leq q|\zeta-\mathcal D_{n,n}|$ for all $n$. Hence, $(\mathcal D-\mathcal D_0)(\zeta I-\mathcal D_0)^{-1}$ has norm at most $q$ for $\|\cdot\|_w$, and $\zeta I-\mathcal D$ is invertible by a Neumann series argument. Now, if $\zeta=1/(z-s)$ belongs to the first disk, then $|\zeta|>1/(r+|z_0-s|)$ and
\begin{align*}
 |z-z_0|=\frac{|z_0-s|}{|\zeta|}\left|\zeta-\frac1{z_0-s}\right|<r .
\end{align*}
If $\zeta\neq0$ belongs to the second disk, then $|z-z_0|\geq|\zeta|^{-1}-|z_0-s|>\rho$. Finally, the multiplicities are preserved since $P^{-1}(F-sG)^{-1}(F-zG)P=I-(z-s)\mathcal D$ on $X^2$, and the generalized eigenvectors of $\mathcal D$ associated to nonzero eigenvalues belong to $X^2$.
\end{proof}

Suppose now that we have enclosed the same number of eigenvalues on two adjacent subintervals. Denoting by $z_0,z'_0$ the centers at the common endpoint and by $r,\rho$ and $r',\rho'$ the corresponding radii, it suffices to verify that
\begin{equation}\label{eq: periodic junction}
 |z_0-z'_0|+r<\rho'\qquad\text{or}\qquad |z_0-z'_0|+r'<\rho .
\end{equation}
Indeed, in the first case, $B_r(z_0)\subset B_{\rho'}(z'_0)$ and the only eigenvalues in $B_{\rho'}(z'_0)$ are those in $B_{r'}(z'_0)$. This is the analogue for eigenvalues of the gluing argument of~\cite[Lemma~7.1]{CH}. Finally, note that the eigenvectors are smooth. Indeed, solving for $D_xu$ and $D_xp$ in \eqref{spectral problem} gives one additional power of $1+|j|$ in the summability of the coefficients, since the steady wave is smooth (cf.~\cite[Lemma~4.10]{CH}).
\section{Continuation of the eigenvalues}\label{sect: Verification}
In this section, we present our computer-assisted proofs along the branch $\mathcal C$ of~\cite{CH}, from the bifurcation point $\bar m$ up to $m=-0.9$, where the profiles are already self-intersecting. On each subinterval of the parameter, we compute approximate eigenpairs, which give $z_0$ and $P_K$, and an approximate inverse $A_K$. Then, we verify \eqref{eq: column test} with the radii \eqref{eq: two disks}, uniformly on the subinterval, and we join consecutive subintervals using \eqref{eq: periodic junction}. All the bounds are evaluated using interval arithmetic in Julia~\cite{Julia}, with \texttt{IntervalArithmetic.jl}~\cite{IA} and \texttt{RadiiPolynomial.jl}~\cite{RP}. The codes are available at~\cite{code}, and the parameters of the proofs are given in Table~\ref{tab: parameters}.

\begin{table}[htbp]
\centering\small
\setlength{\tabcolsep}{4.5pt}
\begin{tabular}{llrrrlr}
\toprule
Statement & Interval & Subint. & $K_0$ & $K_1$ & $(r,\rho,s-z_0)$ & $q$\\
\midrule
Proposition~\ref{prop: resonant branch} & $[0,1/20]$ & $400$ & $13$ & $16$ & $(1/10,3/10,-5i/16)$ & $0.694$\\
 & $[0,10^{-8}]$ & $1$ & $13$ & $16$ & $(1/4750,3/10,-5i/16)$ & $0.356$\\
 & $\{1/20\}$ & & $13$ & $16$ & $(1/1000,3/10,-5i/16)$ & $0.570$\\
\midrule
Theorem~\ref{thm: fixed exponent} & Table~\ref{tab: fixed exponent} & & & & $(0.06,0.08,-0.08i)$ & \\
\midrule
Proposition~\ref{prop: periodic quartet} & $[0.03977,0.04008]$ & $1$ & $22$ & $20$ & $(1/5,1/4,-i/4)$ & $0.281$\\
Table~\ref{tab: periodic disks}, first row & $[0.018,0.043]$ & $25$ & $24$ & $34$ & $(0.05,0.07,-0.05i)$ & $0.623$\\
\midrule
Theorem~\ref{thm: additional frequencies} & $[0,0.055]$ & & $22$ & $20$ & & \\
\quad collision, $k\leq10$ & $[\ep_k^{-}-\tau_k,\ep_k^{+}+\tau_k]$ & & & & $(0.2,0.25,-0.25i)$ & \\
\quad collision, $k\geq11$ & $[\ep_k^{-}-\tau_k,\ep_k^{+}+\tau_k]$ & & & & $(0.28,0.31,-0.38i)$ & \\
\quad separation & $\{\ep_k^{-},\ep_k^{+}\}$ & & & & & $0.763$\\
\quad after the collision & $\ep\geq \ep_k^{+}+\tau_k$ & & & & & $0.991$\\
\midrule
Theorem~\ref{thm: irrotational}(i) & $[0.001,0.3265]$ & $113$ & $48$ & $24$ & $(r,3r/2,r)$ & $0.681$\\
\quad collision & $[0.3265,0.327]$ & $1$ & $48$ & $24$ & $(0.02,0.03,0.02)$ & $0.218$\\
Theorem~\ref{thm: irrotational}(ii) & $[0.0532,1/2]$ & $20$ & $400$ & $190$ & $(r,3r/2,r)$ & $0.816$\\
\quad collision & $[0.0525,0.0532]$ & $1$ & $500$ & $250$ & $(1/45,1/30,1/45)$ & $0.849$\\
Theorem~\ref{thm: irrotational}(iii) & $[0,1/2]$ & $12$ & $600$ & $240$ & $(r,3r/2,r)$ & $0.840$\\
\bottomrule
\end{tabular}
\caption{Parameters of the computer-assisted proofs of Section~\ref{sect: Verification} and upper bounds for $q$ in \eqref{eq: column test}. Here, $\bar a,\bar b$ have order $K_0$, and the finite parts of $P$ and $\widehat A$ correspond to the modes $|j|\leq K_1$, up to a translation of the Fourier indices. For Theorem~\ref{thm: irrotational}, the parameter is $\mu$ instead of $\ep$, and $r$ depends on the subinterval, with $r\leq2\cdot10^{-4}$, $r\leq5\cdot10^{-3}$ and $r\leq8\cdot10^{-3}$ in parts~(i), (ii) and (iii), respectively. The other parameters of Theorem~\ref{thm: fixed exponent} are given in Table~\ref{tab: fixed exponent}.}\label{tab: parameters}
\end{table}

\subsection{Approximation of the coefficients}\label{subsect: approximation coefficients}

On each subinterval, we compute trigonometric polynomials $\bar a,\bar b$ of order $K_0$, affine in the parameter, and constants $r_a,r_b$ such that
\begin{equation}\label{eq: errors c d}
 \|a-\bar a\|_{\ell^1}\leq r_a\qquad\text{and}\qquad\|b-\bar b\|_{\ell^1}\leq r_b .
\end{equation}
By \eqref{identity for W} and Lemma~\ref{lem: first derivatives}, $a$ and $b$ only involve $Q$, $\eta$, $D_x\eta$ and $D_y\eta$, which are enclosed in~\cite{CH}. More precisely, for $0\leq\ep\leq\ep_0\bydef\sqrt{\bar m+1/10}$, we have
\begin{equation}\label{local parameter}
 \eta=2+\ep\eta_1+\ep^2\eta_2,\qquad Q=4+(A-\ep^2/2)^2+\ep^2 Q_2,
\end{equation}
where $Q_2\in\mathbb R$, $\eta_1\in X$ is supported on $\{\pm1\}$ and $\eta_2\in X$ on $\{|j|\geq2\}$, and \cite[Theorem~8.2]{CH} provides an approximation of $(Q_2,\eta_1,\eta_2)$, polynomial in the Chebyshev variable $u\bydef2\ep/\ep_0-1$, with an explicit error bound. For $m\leq-1/10$, \cite[Theorem~8.3]{CH} provides an approximation of $(Q,\eta)$ on each interval $[m_{i+1},m_i]$, where $m_i\bydef-(i+1)/10$. Then, we control $W$ and $Q-2\eta$ using that $\ell^1$ is a Banach algebra and that $\|D_xv\|_{\ell^1},\|D_yv\|_{\ell^1}\leq\|v\|_X$ for $v\in X$, and the quotients $a=W/(Q-2\eta)$ and $b=(Wb)/W$ using a Neumann series, as in~\cite[Lemma~4.11]{CH}. The bounds $Y_n$ and $Z_n$ of Lemma~\ref{lem: inverse columns} are obtained as in~\cite[Section~4.3]{CH}.

\subsection{The branch of eigenvalues bifurcating from $\lambda_*$}\label{subsect: resonant branch}

At $m=\bar m$, the eigenvalues are purely imaginary and, by the symmetry $\lambda\mapsto-\overline\lambda$, a simple eigenvalue remains on the imaginary axis for small amplitudes. Hence, for a fixed Floquet exponent, a branch of unstable eigenvalues can only bifurcate from a multiple eigenvalue at $m=\bar m$. Since $\omega_+(k)-\omega_-(k+2)\simeq-2A+\sqrt{k+25/4}+\sqrt{k+2+25/4}$ for large $k$, with $A\simeq5$ by \eqref{laminar flow}, two eigenvalues coincide for $k\simeq18$.
\begin{lemma}\label{lem: resonance}
There exists $\mu_*\in(-0.11526,-0.11525)$ such that
\begin{equation}\label{resonance condition}
 \omega_+(18+\mu_*)=\omega_-(20+\mu_*).
\end{equation}
Moreover, $\lambda_*\bydef-i\omega_+(18+\mu_*)$ is purely imaginary and satisfies $-92.0594<\operatorname{Im}\lambda_*<-92.0593$.
\end{lemma}
\begin{proof}
We verify that $\mu\mapsto\omega_+(18+\mu)-\omega_-(20+\mu)$ changes sign on a subinterval of $(-0.11526,-0.11525)$, which we use to enclose $\mu_*$ in the rest of the section (cf.~\cite{code}).
\end{proof}

Now, let $\mu=\mu_*$. By \eqref{local parameter}, \eqref{identity for W} and Lemma~\ref{lem: first derivatives}, we write
\begin{equation}\label{coefficient expansions}
 a=a_0+\ep a_1+\ep^2 a_2,\qquad b=b_0+\ep b_1+\ep^2 b_2,
\end{equation}
where $a_0=1/A$, $b_0=1/A^2$, $a_1,b_1$ are supported on $\{\pm1\}$, and $a_2,b_2$ are well defined at $\ep=0$. Accordingly, $F-\lambda_*G=F_0+\ep F_1+\ep^2F_2$, where $F_0$ corresponds to $m=\bar m$ and $F_1$ only involves $a_1$ and $b_1$. By \eqref{resonance condition}, the blocks of $F_0$ at $18$ and $20$ are singular. Let $R_c$ (resp. $L_c$) be made of a vector of the kernel (resp. left kernel) of each of these blocks, with first (resp. second) component one, which is possible since the upper right entry $\lambda_*a_0\tanh(2(j+\mu_*))$ does not vanish, and let $R_o$ (resp. $L_o$) be made of the canonical columns (resp. rows), except the first column (resp. second row) at $18$ and $20$. Then,
\begin{equation}\label{critical cancellations}
 F_0R_c=0,\qquad L_cF_0=0,\qquad L_cF_1R_c=0,
\end{equation}
where the last equality holds since the columns of $F_1R_c$ are supported at $17$, $19$ and $21$. Writing
\begin{equation}\label{rescaled frequency}
 \lambda=\lambda_*+512\ep^2 z,
\end{equation}
with $512$ chosen so that $|z|\simeq1$, and $V=R_cV_c+\ep R_oV_o$, the equations obtained with $L_c$ (resp. $L_o$) can be divided by $\ep^2$ (resp. $\ep$). We obtain
\begin{equation}\label{divided problem}
 \left[
 \begin{pmatrix}
 L_cF_2R_c & L_c(F_1+\ep F_2)R_o\\
 L_o(F_1+\ep F_2)R_c & L_o(F-\lambda_*G)R_o
 \end{pmatrix}
 -512z\begin{pmatrix}
 L_cGR_c & \ep L_cGR_o\\
 \ep L_oGR_c & \ep^2 L_oGR_o
 \end{pmatrix}
 \right]\begin{pmatrix}V_c\\V_o\end{pmatrix}=0,
\end{equation}
which is equivalent to \eqref{undivided problem} for $\ep>0$ and, thanks to the exact equality in \eqref{resonance condition}, is well defined at $\ep=0$. We apply Section~\ref{sect: Existence of an unstable eigenvalue} to \eqref{divided problem}, where $G$ is replaced by $512$ times the second operator, the entries of $V_c$ replace the components omitted in $R_o$, and $D_\infty$ is given by the blocks of $F_0$ in the tail.
\begin{proposition}\label{prop: resonant branch}
 There exists a continuous function $z:[0,1/20]\to\mathbb C$ such that, for every $\ep\in[0,1/20]$, $z(\ep)$ is the unique eigenvalue of \eqref{divided problem} in $B_{1/5}(23/20+7i/50)$ and is simple. In particular, for $0<\ep\leq1/20$, \eqref{spectral problem} possesses two simple eigenvalues $\lambda(\ep)$ and $-\overline{\lambda(\ep)}$ converging to $\lambda_*$ as $\ep\to0$, with
 \begin{equation}\label{resonant growth}
  \lambda(\ep)=\lambda_*+512\ep^2z(\ep),\qquad
  \operatorname{Re}\lambda(\ep)>486.4\ep^2 .
 \end{equation}
 Moreover, $624.52<\operatorname{Re}\lambda(\ep)/\ep^2<624.74$ for $0<\ep\leq10^{-8}$.
\end{proposition}
\begin{proof}
Let $z_*\bydef23/20+7i/50$. We apply Proposition~\ref{lem: gershgorin} with $\mathcal I=\{n_0\}$ and verify that $B_r(z_0)\subset B_{1/5}(z_*)\subset B_\rho(z_0)$ on each subinterval. Hence, $B_{1/5}(z_*)$ contains exactly one eigenvalue $z(\ep)$, which is simple and continuous in $\ep$. Then, \eqref{resonant growth} follows from $\operatorname{Re}z(\ep)>19/20$, and the second eigenvalue is given by the symmetry $\lambda\mapsto-\overline\lambda$. The last estimate is obtained similarly on $[0,10^{-8}]$, with a smaller radius $r$.
\end{proof}

\subsection{Continuation at fixed Floquet exponent}\label{subsect: fixed exponent}

We keep $\mu=\mu_*$ and follow the eigenvalue of Proposition~\ref{prop: resonant branch} up to $m=-0.9$.
\begin{theorem}\label{thm: fixed exponent}
Let $\mu_*$ and $\lambda_*$ be given by Lemma~\ref{lem: resonance}. There exists a continuous function $\lambda:[-0.9,\bar m]\to\mathbb C$, with $\lambda(\bar m)=\lambda_*$, such that $\lambda(m)$ and $-\overline{\lambda(m)}$ are simple eigenvalues of \eqref{spectral problem} for every $m<\bar m$ in this interval. Moreover, we have
\begin{equation}\label{eq: fixed growth}
 \operatorname{Im}\lambda(m)<-65,\qquad
 \operatorname{Re}\lambda(m)>
 \begin{cases}
 486.4(\bar m-m),&0<\ep<1/20,\\
 1.33,&\ep\geq1/20 .
 \end{cases}
\end{equation}
\end{theorem}
\begin{proof}
By Proposition~\ref{prop: resonant branch}, it remains to consider $\ep\geq1/20$. We apply Proposition~\ref{lem: gershgorin} to \eqref{undivided problem} with $\mathcal I=\{n_0\}$ on the subintervals of Table~\ref{tab: fixed exponent}, where $z_0$ and $P_Ke_{n_0}$ are affine in the parameter in order to reduce \eqref{eq: column residual}. We obtain $\operatorname{Im}z_0+r<-65$ and the lower bounds of Table~\ref{tab: fixed exponent}, and we verify \eqref{eq: periodic junction} at each common endpoint, using Proposition~\ref{prop: resonant branch} with the smaller radius of Table~\ref{tab: parameters} at $\ep=1/20$. At $\ep=\ep_0$, $m=-1/10$ corresponds to the same wave~\cite[Theorem~8.3]{CH}. We conclude using the symmetry $\lambda\mapsto-\overline\lambda$.
\end{proof}

\begin{table}[htbp]
\centering\small
\begin{tabular}{lrrrrr}
\toprule
Interval & $K_1$ & $K_0$ & Subintervals & $q$ & $\operatorname{Re}\lambda$\\
\midrule
$[1/20,\ep_0]$ &55&32&110&0.589&1.330\\
$[-0.2,-0.1]$ &68&36&44&0.676&7.693\\
$[-0.3,-0.2]$ &79&40&34&0.652&8.981\\
$[-0.4,-0.3]$ &91&42&30&0.664&9.771\\
$[-0.5,-0.4]$ &101&44&25&0.680&10.265\\
$[-0.6,-0.5]$ &111&46&22&0.689&10.571\\
$[-0.7,-0.6]$ &119&50&20&0.706&10.752\\
$[-0.8,-0.7]$ &127&52&20&0.719&10.847\\
$[-0.9,-0.8]$ &135&54&20&0.728&10.872\\
\bottomrule
\end{tabular}
\caption{Parameters, upper bounds for $q$ in \eqref{eq: column test} and lower bounds for $\operatorname{Re}\lambda$ in the proof of Theorem~\ref{thm: fixed exponent}. The parameter is $\ep$ in the first row and $m$ in the other rows.}\label{tab: fixed exponent}
\end{table}

\subsection{Co-periodic perturbations and perturbations of twice the period}\label{subsect: Co-periodic perturbations}

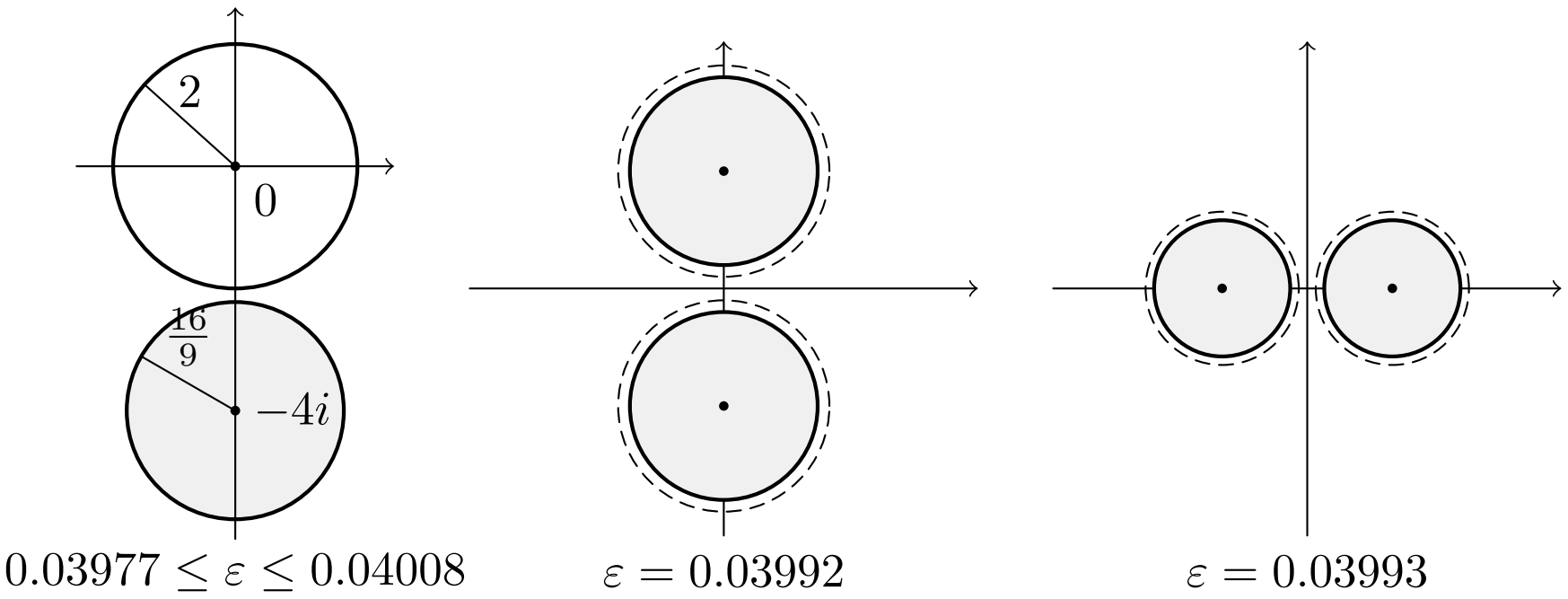
\begin{figure}[htbp]
\centering
\begin{tikzpicture}[font=\small,line cap=round,line join=round]
\begin{scope}[yshift=.9cm,scale=.45]
 \fill[black!6] (0,-4) circle[radius=1.77778];
 \draw[->,thin] (-2.6,0)--(2.6,0);
 \draw[->,thin] (0,-6.1)--(0,2.6);
 \draw[thick] (0,-4) circle[radius=1.77778];
 \draw[thick] (0,0) circle[radius=2];
 \fill (0,-4) circle[radius=.08] node[right] {$-4i$};
 \fill (0,0) circle[radius=.08] node[below right] {$0$};
 \draw (0,-4)--++(150:1.77778) node[midway,above] {$\frac{16}9$};
 \draw (0,0)--++(138:2) node[midway,above] {$2$};
 \node at (0,-6.65) {$0.03977\leq\ep\leq0.04008$};
\end{scope}
\begin{scope}[xshift=3.6cm,scale=.175]
 \draw[->,thin] (-10.7,0)--(10.7,0);
 \draw[->,thin] (0,-10.4)--(0,10.4);
 \foreach \y in {4.93768,-4.94640}{
    \draw[densely dashed] (0,\y) circle[radius=4.44784];
    \draw[thick,fill=black!6] (0,\y) circle[radius=3.95363];
    \fill (0,\y) circle[radius=.20];}
 \node at (0,-11.9) {$\ep=0.03992$};
\end{scope}
\begin{scope}[xshift=7.9cm,scale=.175]
 \draw[->,thin] (-10.7,0)--(10.7,0);
 \draw[->,thin] (0,-10.4)--(0,10.4);
 \foreach \x in {-3.58322,3.58322}{
    \draw[densely dashed] (\x,.00436) circle[radius=3.22490];
    \draw[thick,fill=black!6] (\x,.00436) circle[radius=2.86658];
    \fill (\x,.00436) circle[radius=.20];}
 \node at (0,-11.9) {$\ep=0.03993$};
\end{scope}
\end{tikzpicture}
\caption{Collision of the two co-periodic eigenvalues of Proposition~\ref{prop: periodic quartet}. On the left, the two disks of \eqref{eq: two disks} in the plane of the shifted inverse. The shaded disk contains the two Gershgorin disks corresponding to the chosen columns. In the middle and on the right, the separate enclosures at the two ends of the interval of Table~\ref{tab: collisions} for $k=2$, in the plane of $10^3(\lambda-z_0)$, where $z_0$ is the center for the pair. The solid and dashed circles correspond to $r$ and $\rho$, respectively.}\label{fig: pair of disks}
\end{figure}

\begin{figure}[htbp]
\centering
\begin{tikzpicture}[font=\small,line join=round,line cap=round]
\begin{scope}[x=.135cm,y=6.3cm]
\foreach \k in {4.7,4.9,5.1}{
 \draw[black!15] (0,\k)--(50,\k);
 \node[left] at (0,\k) {$\k$};}
\draw[->] (0,4.6)--(53,4.6) node[right] {$\ep$};
\draw[->] (0,4.6)--(0,5.27) node[above] {$-\operatorname{Im}\lambda$};
\foreach \k/\a in {0/0,10/0.01,20/0.02,30/0.03,40/0.04,50/0.05}
 \draw (\k,4.6)--++(0,-.011) node[below] {$\a$};
\draw[black!55,densely dotted] (39.925,4.6)--(39.925,5.25);
\node[above] at (15,5.183) {$\lambda_2$};
\node[below] at (15,4.677) {$\lambda_1$};
\draw[very thick] plot coordinates {
   (0.000000,4.656016) (1.996300,4.656319) (5.789250,4.658577) (9.202900,4.662546) (12.275200,4.667776)
   (15.040250,4.673927) (17.528800,4.680740) (19.768500,4.688013) (21.784200,4.695591) (23.598350,4.703348)
   (25.231100,4.711187) (26.700550,4.719031) (28.023050,4.726819) (29.213300,4.734502) (30.284500,4.742043)
   (31.248600,4.749414) (32.116300,4.756593) (32.897200,4.763563) (33.600000,4.770313) (34.232550,4.776836)
   (34.801850,4.783127) (35.314200,4.789184) (35.775350,4.795007) (36.190400,4.800598) (36.563950,4.805960)
   (36.900150,4.811097) (37.202700,4.816014) (37.475000,4.820716) (37.720100,4.825210) (37.940650,4.829502)
   (38.139100,4.833597) (38.317700,4.837504) (38.478450,4.841229) (38.623150,4.844781) (38.753400,4.848165)
   (38.870600,4.851387) (38.976050,4.854453) (39.071000,4.857374) (39.156500,4.860154) (39.233450,4.862799)
   (39.302700,4.865314) (39.365000,4.867705) (39.421050,4.869977) (39.471500,4.872137) (39.516900,4.874190)
   (39.557750,4.876140) (39.594500,4.877992) (39.627600,4.879752) (39.657400,4.881425) (39.684200,4.883012)
   (39.708350,4.884522) (39.730100,4.885956) (39.749650,4.887316) (39.767250,4.888607) (39.783100,4.889834)
   (39.797350,4.890997) (39.810150,4.892099) (39.821650,4.893142) (39.832000,4.894132) (39.841350,4.895075)
   (39.849800,4.895973) (39.857400,4.896824) (39.864250,4.897633) (39.870400,4.898398) (39.875900,4.899120)
   (39.880850,4.899803) (39.885300,4.900450) (39.889300,4.901063) (39.892900,4.901643) (39.896150,4.902194)
   (39.899100,4.902721) (39.901750,4.903219) (39.904150,4.903694) (39.906300,4.904141) (39.908200,4.904557)
   (39.909900,4.904948) (39.911450,4.905322) (39.912850,4.905677) (39.914100,4.906009) (39.915250,4.906330)
   (39.916300,4.906638) (39.917250,4.906930) (39.918100,4.907205) (39.918850,4.907459) (39.919500,4.907689)
   (39.919900,4.907837)};
\draw[very thick] plot coordinates {
   (0.000000,5.204790) (1.996300,5.204398) (5.789250,5.201482) (9.202900,5.196371) (12.275200,5.189671)
   (15.040250,5.181839) (17.528800,5.173224) (19.768500,5.164095) (21.784200,5.154659) (23.598350,5.145078)
   (25.231100,5.135474) (26.700550,5.125943) (28.023050,5.116557) (29.213300,5.107371) (30.284500,5.098424)
   (31.248600,5.089747) (32.116300,5.081358) (32.897200,5.073272) (33.600000,5.065494) (34.232550,5.058029)
   (34.801850,5.050876) (35.314200,5.044031) (35.775350,5.037489) (36.190400,5.031243) (36.563950,5.025285)
   (36.900150,5.019607) (37.202700,5.014200) (37.475000,5.009052) (37.720100,5.004155) (37.940650,4.999498)
   (38.139100,4.995072) (38.317700,4.990867) (38.478450,4.986872) (38.623150,4.983077) (38.753400,4.979472)
   (38.870600,4.976052) (38.976050,4.972805) (39.071000,4.969723) (39.156500,4.966797) (39.233450,4.964020)
   (39.302700,4.961386) (39.365000,4.958888) (39.421050,4.956519) (39.471500,4.954272) (39.516900,4.952141)
   (39.557750,4.950121) (39.594500,4.948205) (39.627600,4.946388) (39.657400,4.944663) (39.684200,4.943030)
   (39.708350,4.941478) (39.730100,4.940006) (39.749650,4.938613) (39.767250,4.937291) (39.783100,4.936036)
   (39.797350,4.934848) (39.810150,4.933725) (39.821650,4.932661) (39.832000,4.931653) (39.841350,4.930694)
   (39.849800,4.929782) (39.857400,4.928917) (39.864250,4.928096) (39.870400,4.927320) (39.875900,4.926589)
   (39.880850,4.925897) (39.885300,4.925242) (39.889300,4.924623) (39.892900,4.924036) (39.896150,4.923479)
   (39.899100,4.922947) (39.901750,4.922445) (39.904150,4.921966) (39.906300,4.921515) (39.908200,4.921096)
   (39.909900,4.920702) (39.911450,4.920325) (39.912850,4.919968) (39.914100,4.919633) (39.915250,4.919310)
   (39.916300,4.919001) (39.917250,4.918707) (39.918100,4.918430) (39.918850,4.918175) (39.919500,4.917944)
   (39.919900,4.917796)};
\draw[very thick] plot coordinates {
   (39.930200,4.912807) (39.930600,4.912807) (39.931000,4.912806) (39.931450,4.912806) (39.931950,4.912806)
   (39.932500,4.912805) (39.933100,4.912805) (39.933750,4.912804) (39.934500,4.912803) (39.935300,4.912803)
   (39.936150,4.912802) (39.937100,4.912801) (39.938150,4.912800) (39.939300,4.912799) (39.940550,4.912798)
   (39.941950,4.912797) (39.943500,4.912796) (39.945200,4.912794) (39.947100,4.912792) (39.949200,4.912791)
   (39.951500,4.912789) (39.954000,4.912786) (39.956750,4.912784) (39.959800,4.912781) (39.963150,4.912778)
   (39.966800,4.912775) (39.970800,4.912772) (39.975200,4.912768) (39.980050,4.912764) (39.985400,4.912759)
   (39.991300,4.912754) (39.997800,4.912748) (40.004950,4.912742) (40.012800,4.912735) (40.021400,4.912728)
   (40.030850,4.912719) (40.041250,4.912710) (40.052700,4.912700) (40.065300,4.912689) (40.079150,4.912677)
   (40.094400,4.912664) (40.111200,4.912649) (40.129700,4.912633) (40.150050,4.912615) (40.172400,4.912595)
   (40.197000,4.912574) (40.224050,4.912550) (40.253800,4.912524) (40.286550,4.912495) (40.322550,4.912464)
   (40.362150,4.912429) (40.405700,4.912390) (40.453600,4.912348) (40.506300,4.912302) (40.564250,4.912250)
   (40.628000,4.912194) (40.698150,4.912132) (40.775300,4.912063) (40.860150,4.911988) (40.953500,4.911904)
   (41.056200,4.911812) (41.169200,4.911711) (41.293500,4.911599) (41.430200,4.911476) (41.580550,4.911340)
   (41.745950,4.911190) (41.927900,4.911024) (42.128050,4.910841) (42.348200,4.910639) (42.590350,4.910415)
   (42.856750,4.910167) (42.998150,4.910035) (43.025000,4.910010) (43.076750,4.909961) (43.132123,4.909910)
   (43.191371,4.909854) (43.254767,4.909794) (43.322601,4.909730) (43.395183,4.909662) (43.472846,4.909589)
   (43.555945,4.909510) (43.644861,4.909426) (43.740001,4.909335) (43.841801,4.909239) (43.950727,4.909135)
   (44.067278,4.909023) (44.191988,4.908904) (44.325427,4.908775) (44.468207,4.908638) (44.620981,4.908490)
   (44.784450,4.908331) (44.959361,4.908161) (45.146517,4.907978) (45.346773,4.907781) (45.561047,4.907570)
   (45.790320,4.907343) (46.035643,4.907099) (46.298138,4.906836) (46.579007,4.906554) (46.879538,4.906249)
   (47.201105,4.905922) (47.545183,4.905569) (47.913345,4.905189) (48.307280,4.904779) (48.728789,4.904338)
   (49.179804,4.903861) (49.662391,4.903346)};
\end{scope}
\begin{scope}[shift={(9cm,28.98cm)},x=6.85cm,y=.35cm]
\foreach \k in {3,6,9,12}{
 \draw[black!15] (0,\k)--(.97,\k);
 \node[left] at (0,\k) {$\k$};}
\draw[->] (0,0)--(1.005,0) node[right] {$\ep$};
\draw[->] (0,0)--(0,12.1) node[above] {$\operatorname{Re}\lambda$};
\foreach \k in {0,0.2,0.4,0.6,0.8}
 \draw (\k,0)--++(0,-.2) node[below] {$\k$};
\node[above left] at (.49,9.05) {$\mu=\mu_*$};
\node[above left] at (.69,2.55) {$\mu=0$};
\draw[very thick] plot coordinates {
   (0.000000,0.000000) (0.000063,0.000002) (0.002563,0.004102) (0.005063,0.016009) (0.007562,0.035726)
   (0.010063,0.063247) (0.012563,0.098557) (0.015062,0.141618) (0.017563,0.192359) (0.020063,0.250662)
   (0.022562,0.316347) (0.025063,0.389158) (0.027563,0.468749) (0.030062,0.554682) (0.032563,0.646422)
   (0.035063,0.743347) (0.037562,0.844761) (0.040063,0.949917) (0.042563,1.058048) (0.045062,1.168389)
   (0.047563,1.280208) (0.051379,1.452259) (0.059655,1.822402) (0.067931,2.177753) (0.076207,2.511808)
   (0.084483,2.822992) (0.092759,3.112158) (0.101035,3.381130) (0.109311,3.631980) (0.117587,3.866714)
   (0.125863,4.087155) (0.134139,4.294912) (0.142415,4.491386) (0.150691,4.677799) (0.158967,4.855210)
   (0.167243,5.024544) (0.175519,5.186611) (0.183795,5.342125) (0.192070,5.491717) (0.200346,5.635948)
   (0.208622,5.775320) (0.216898,5.910284) (0.225174,6.041242) (0.233450,6.168562) (0.241726,6.292573)
   (0.250002,6.413571) (0.258278,6.531827) (0.266554,6.647580) (0.274830,6.761047) (0.283106,6.872420)
   (0.291382,6.981867) (0.299658,7.089537) (0.307934,7.195556) (0.316210,7.300031) (0.324486,7.403052)
   (0.332762,7.504690) (0.341038,7.605001) (0.349314,7.704024) (0.358242,7.809439) (0.367635,7.918780)
   (0.376794,8.023858) (0.385735,8.124968) (0.394474,8.222363) (0.403024,8.316261) (0.411395,8.406853)
   (0.419600,8.494309) (0.427648,8.578780) (0.435546,8.660403) (0.443305,8.739304) (0.450929,8.815597)
   (0.458427,8.889387) (0.465804,8.960775) (0.473066,9.029851) (0.481955,9.112758) (0.491024,9.195443)
   (0.499928,9.274734) (0.508676,9.350786) (0.517277,9.423741) (0.525736,9.493735) (0.534062,9.560895)
   (0.542260,9.625342) (0.550335,9.687188) (0.558294,9.746541) (0.566142,9.803504) (0.574394,9.861738)
   (0.583033,9.920877) (0.591547,9.977323) (0.599940,10.031194) (0.608217,10.082604) (0.616383,10.131660)
   (0.624442,10.178465) (0.632399,10.223114) (0.640256,10.265699) (0.648018,10.306307) (0.656451,10.348791)
   (0.665528,10.392645) (0.674483,10.434023) (0.683321,10.473046) (0.692046,10.509827) (0.700663,10.544473)
   (0.709174,10.577085) (0.717585,10.607760) (0.726086,10.637221) (0.735416,10.667800) (0.744630,10.696223)
   (0.753731,10.722602) (0.762723,10.747038) (0.771610,10.769632) (0.780397,10.790473) (0.789085,10.809647)
   (0.798391,10.828634) (0.807730,10.846108) (0.816963,10.861858) (0.826092,10.875972) (0.835122,10.888534)
   (0.844054,10.899619) (0.852894,10.909301) (0.861643,10.917647) (0.870303,10.924721) (0.878879,10.930581)
   (0.887371,10.935284) (0.895783,10.938881) (0.904117,10.941421) (0.912375,10.942950) (0.920559,10.943511)
   (0.928670,10.943145) (0.936711,10.941888) (0.944684,10.939778) (0.952590,10.936847) (0.960431,10.933127)};
\draw[thick,dashed] plot coordinates {
   (0.000000,0.000000) (0.039920,0.000000) (0.039930,0.003686) (0.039932,0.004707) (0.039936,0.005980)
   (0.039942,0.007575) (0.039952,0.009643) (0.039967,0.012249) (0.039991,0.015539) (0.040031,0.019727)
   (0.040094,0.025034) (0.040197,0.031797) (0.040362,0.040394) (0.040628,0.051340) (0.041056,0.065317)
   (0.041746,0.083227) (0.042857,0.106300) (0.043025,0.109414) (0.043323,0.114743) (0.043740,0.121878)
   (0.044325,0.131332) (0.045147,0.143721) (0.046298,0.159795) (0.047913,0.180474) (0.050179,0.206925)
   (0.053356,0.240681) (0.057813,0.283808) (0.064063,0.339143) (0.072829,0.410588) (0.085125,0.503421)
   (0.102370,0.624492) (0.125880,0.777768) (0.150880,0.929104) (0.175880,1.070024) (0.200880,1.201375)
   (0.225880,1.323731) (0.250880,1.437562) (0.275880,1.543290) (0.300880,1.641315) (0.325880,1.732028)
   (0.344862,1.796260) (0.362455,1.852370) (0.379570,1.903931) (0.396116,1.951055) (0.414054,1.999251)
   (0.430838,2.041741) (0.445581,2.077081) (0.455802,2.100533) (0.462952,2.116443) (0.467983,2.127401)
   (0.471537,2.135025) (0.474055,2.140368) (0.485948,2.164970) (0.501126,2.194886) (0.514110,2.219216)
   (0.526906,2.242106) (0.539740,2.264027) (0.550096,2.280989) (0.557362,2.292517) (0.562485,2.300465)
   (0.566110,2.306001) (0.568680,2.309882) (0.571792,2.314534) (0.583247,2.331214) (0.594789,2.347341)
   (0.604659,2.360614) (0.615576,2.374762) (0.625555,2.387227) (0.634512,2.398050) (0.640822,2.405474)
   (0.645283,2.410626) (0.648445,2.414230) (0.650690,2.416765) (0.653053,2.419413) (0.662023,2.429272)
   (0.669328,2.437084) (0.676752,2.444831) (0.683873,2.452085) (0.690995,2.459174) (0.698238,2.466219)
   (0.704483,2.472165) (0.711445,2.478659) (0.716367,2.483167) (0.719857,2.486321) (0.722334,2.488541)
   (0.724095,2.490110) (0.729014,2.494446) (0.734996,2.499636) (0.741711,2.505356) (0.747569,2.510258)
   (0.753442,2.515095) (0.760038,2.520435) (0.765795,2.525019) (0.771569,2.529550) (0.777457,2.534102)
   (0.782279,2.537781) (0.785699,2.540365) (0.788128,2.542187) (0.789855,2.543477) (0.793076,2.545868)
   (0.798718,2.550014) (0.803825,2.553723) (0.809569,2.557846) (0.814589,2.561410) (0.819631,2.564953)
   (0.825303,2.568897) (0.830261,2.572312) (0.835242,2.575711) (0.840330,2.579153) (0.844501,2.581954)
   (0.847463,2.583932) (0.849568,2.585332) (0.851066,2.586325) (0.854082,2.588318) (0.859007,2.591555)
   (0.864039,2.594839) (0.868397,2.597666) (0.873274,2.600812) (0.877784,2.603705) (0.881874,2.606316)
   (0.886482,2.609246) (0.890956,2.612077) (0.895013,2.614635) (0.899585,2.617507) (0.902991,2.619640)
   (0.905411,2.621153) (0.907133,2.622228) (0.908319,2.622968) (0.912596,2.625631) (0.916583,2.628108)
   (0.920594,2.630595) (0.924698,2.633135) (0.928256,2.635334) (0.932244,2.637797) (0.936324,2.640314)
   (0.939862,2.642495) (0.943828,2.644938) (0.947500,2.647200) (0.951020,2.649369) (0.954966,2.651800)
   (0.957769,2.653528) (0.959763,2.654757) (0.961182,2.655633)};
\end{scope}
\end{tikzpicture}
\caption{On the left, the imaginary parts of the two co-periodic eigenvalues of Proposition~\ref{prop: periodic quartet} near their collision, with the opposite sign. On the right, the growth rate of the mode of Theorem~\ref{thm: fixed exponent} and that of the co-periodic mode $\lambda_2$, as functions of $\ep=\sqrt{\bar m-m}$. The curves interpolate approximate eigenvalues, and the enclosures are given in Sections~\ref{subsect: resonant branch}--\ref{subsect: Co-periodic perturbations}.}
\label{fig:continuation}
\end{figure}
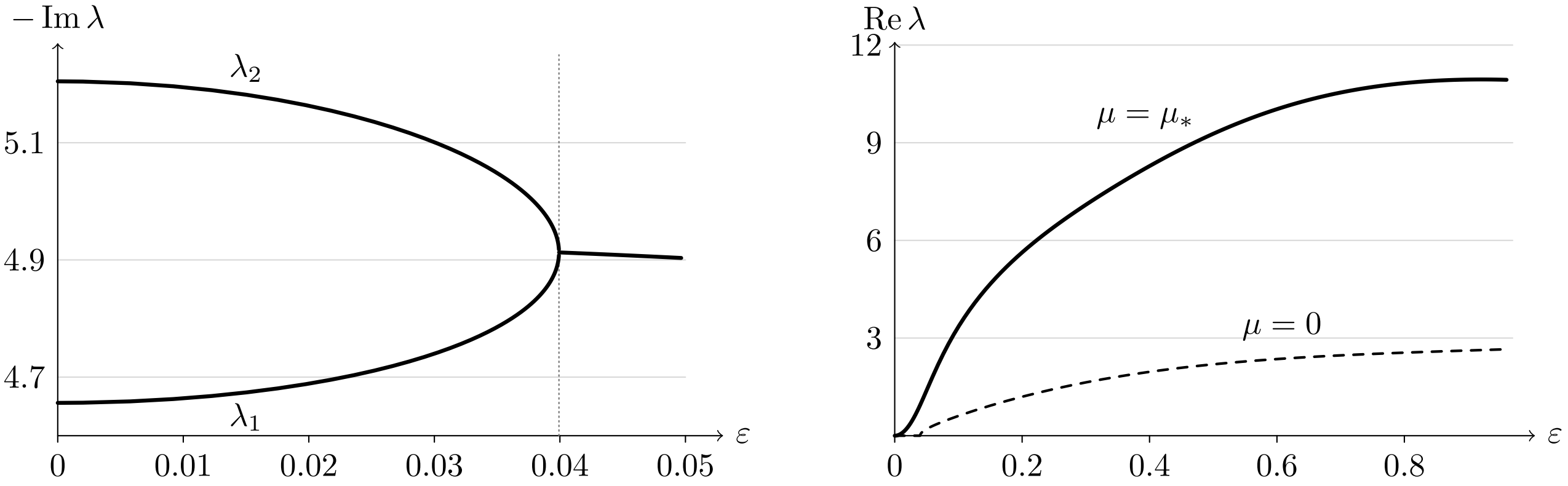

Let $\mu=0$. As $\ep$ increases, the eigenvalues $-i\omega_-(2)$ and $-i\omega_+(1)$ of the laminar flow get closer and collide (cf.~Figure~\ref{fig:continuation}).
\begin{proposition}\label{prop: periodic quartet}
 For $\mu=0$, there exist two continuous functions $\lambda_1,\lambda_2:[-0.9,\bar m]\to\mathbb C$, with $\lambda_1(\bar m)=-i\omega_-(2)$ and $\lambda_2(\bar m)=-i\omega_+(1)$, such that $\pm\lambda_1(m)$ and $\pm\lambda_2(m)$ are eigenvalues of \eqref{spectral problem}, counted with multiplicity. Moreover, writing $\ep=\sqrt{\bar m-m}$, we have the following.
 \begin{enumerate}[label=\rm(\roman*),leftmargin=2.2em,itemsep=3pt]
  \item For $0\leq\ep\leq0.03977$, the four eigenvalues are purely imaginary and simple.
  \item For some $\ep\in(0.03992,0.03993)$, $\lambda_1(m)=\lambda_2(m)$ is a double eigenvalue.
  \item For $\ep\geq0.04008$, the four eigenvalues are simple and form a quadruplet with $\lambda_1(m)=-\overline{\lambda_2(m)}$ and $\operatorname{Re}\lambda_2(m)>0$. Moreover, $\operatorname{Re}\lambda_2(m)>0.1084$ for $\ep\geq0.043$.
 \end{enumerate}
\end{proposition}
\begin{proof}
It suffices to follow the eigenvalues with negative imaginary part. For $\ep\leq0.03977$, we enclose them separately in disks centered on the imaginary axis, so that they are purely imaginary by the symmetry $\lambda\mapsto-\overline\lambda$. On $[0.03977,0.04008]$, we apply Proposition~\ref{lem: gershgorin} with $\mathcal I=\{n_1,n_2\}$, where $P_Ke_{n_1}$ and $P_Ke_{n_2}$ span an approximate invariant plane and $z_0$ is the half sum of the two approximate eigenvalues (cf.~Figure~\ref{fig: pair of disks}). Then, $B_r(z_0)$ contains exactly two eigenvalues, as well as their separate enclosures at both endpoints. Inverting the restriction of the shifted inverse to the associated spectral subspace, and adding $s$, we obtain a two-dimensional operator whose eigenvalues are the two eigenvalues of interest. By the symmetry $\lambda\mapsto-\overline\lambda$, its trace $\tr$ is purely imaginary and its determinant $\det$ is real, both continuous in $\ep$, so that we take
\begin{align*}
 \lambda_1=\frac{\tr-\sqrt{\tr^2-4\det}}2,\qquad
 \lambda_2=\frac{\tr+\sqrt{\tr^2-4\det}}2,
\end{align*}
with $\sqrt{\tr^2-4\det}=-i\sqrt{4\det-\tr^2}$ if $\tr^2<4\det$. Enclosing the eigenvalues separately at $\ep=0.03992$ and $\ep=0.03993$ (cf.~Figure~\ref{fig: pair of disks}), we obtain that $\tr^2-4\det=(\lambda_1-\lambda_2)^2$ changes sign, which gives the double eigenvalue. Finally, for $\ep\geq0.04008$, we follow the eigenvalue in the right half-plane, which gives the second and third rows of Table~\ref{tab: periodic disks}.
\end{proof}

\begin{table}[htbp]
\centering\small
\begin{tabular}{clrrr}
\toprule
$\mu$ & Interval & Subintervals & $\operatorname{Re}\lambda$ & $q$\\
\midrule
$0$ & $0.018\leq\ep\leq0.043$ &25&0.16566&0.623\\
$0$ & $0.043\leq\ep\leq\ep_0$ &64&0.10844&0.506\\
$0$ & $-0.9\leq m\leq-0.1$ &127&1.75415&0.275\\
\midrule
$1/2$ & $1/20\leq\ep\leq\ep_0$ &62&0.11392&0.348\\
$1/2$ & $-0.9\leq m\leq-0.1$ &127&1.04653&0.292\\
\bottomrule
\end{tabular}
\caption{Lower bounds for the real part of a simple eigenvalue and upper bounds for $q$ in \eqref{eq: column test}. The eigenvalue in the first row is different from the one in the next two rows.}\label{tab: periodic disks}
\end{table}

Since $\lambda_1$ and $\lambda_2$ are purely imaginary for small $\ep$, the first row of Table~\ref{tab: periodic disks} follows another eigenvalue, which, heuristically, comes from the collision of $-i\omega_+(18)$ and $-i\omega_-(20)$, close to each other since $\mu_*$ is close to zero. Similarly, the last two rows correspond to $\mu=1/2$ and to the eigenvalues starting from $-i\omega_-(3/2)$ and $-i\omega_+(1/2)$ (cf.~Section~\ref{subsect: additional frequencies}).

\subsection{Proof of Theorem~\ref{thm: spectral instability}}\label{subsect: Proof of spectral instability}

By Theorem~\ref{thm: fixed exponent} and Lemma~\ref{lem: Floquet modes}, we obtain \eqref{growth rate} with a single value of $\mu$, since $\operatorname{Re}\lambda(m)>\min\{486.4(\bar m-m),1.33\}$. For $\ep\geq1/20$, Table~\ref{tab: periodic disks} also provides a growing perturbation of twice the period. Moreover, since $\bar m-(0.018)^2>0.02460$, the first three rows of Table~\ref{tab: periodic disks} provide a co-periodic eigenvalue with $\operatorname{Re}\lambda>0.1084$ for $m_T<m\leq0.02460$, which proves part~(ii) by Lemma~\ref{lem: co-periodic modes}.

Now, let $0<\ep<1/20$ be fixed. The operators $F$ and $G$ in \eqref{undivided problem} depend continuously on $\mu$, and so does $(F-sG)^{-1}G$, so that the simple eigenvalue persists for $\mu$ close to $\mu_*$, with a positive real part. Choosing such a $\mu\notin\mathbb Z$ rational, we obtain a growing mode whose period is $2\pi$ times the denominator of $\mu$. Its first variation of the volume vanishes since the corresponding roots of unity sum to zero, and its potential is periodic. Finally, Proposition~\ref{prop: localized} gives the assertion on the approximate point spectrum. \hfill$\square$
\begin{remark}\label{rem: localized growth}
Growing localized solutions can also be constructed directly. Let $\lambda$ be a simple eigenvalue obtained above at $\mu_0\in\{\mu_*,0\}$, and let $0<\alpha<\operatorname{Re}\lambda$. By continuity, there exist a neighborhood of $\mu_0$ and continuous functions $\mu\mapsto\lambda(\mu)$ and $\mu\mapsto w_\mu\in H^1(\mathbb T)^2$ such that $\Lambda_{\mathbb R,\mu}w_\mu=\lambda(\mu)w_\mu$, $\|w_\mu\|_{L^2(0,2\pi)}=1$ and $\operatorname{Re}\lambda(\mu)>\alpha$. Let $\vartheta$ be a nonzero smooth function supported in this neighborhood and disjoint from its reflection about zero. By \eqref{eq: Bloch integral}, the function
\begin{align*}
 U(t,x)\bydef\int_{-1/2}^{1/2}\vartheta(\mu)e^{i\mu x+\lambda(\mu)t}w_\mu(x)\,d\mu
\end{align*}
solves $\partial_t U=\Lambda_{\mathbb R}U$ and satisfies $\|U(t)\|_{L^2(\mathbb R)}\geq e^{\alpha t}\|U(0)\|_{L^2(\mathbb R)}$ for all $t\geq0$, and so does the real-valued solution $U+\overline U$, since $U$ and $\overline U$ are orthogonal.
\end{remark}

\subsection{Continuation of nine co-periodic and nine antiperiodic families}\label{subsect: additional frequencies}

We now follow several pairs of eigenvalues as in Proposition~\ref{prop: periodic quartet}. Given $k\in\{1,\ldots,18\}$, we take $\mu=0$ if $k$ is even and $\mu=1/2$ if $k$ is odd, so that $k/2$ and $k/2+1$ are consecutive Fourier frequencies. In particular, $\lambda_{2,1}=\lambda_1$ and $\lambda_{2,2}=\lambda_2$ below.
\begin{theorem}\label{thm: additional frequencies}
For each $1\leq k\leq18$, there exist two continuous functions $\lambda_{k,1},\lambda_{k,2}:[-0.9,\bar m]\to\mathbb C$ with $\lambda_{k,1}(\bar m)=-i\omega_-(k/2+1)$ and $\lambda_{k,2}(\bar m)=-i\omega_+(k/2)$, such that $\pm\lambda_{k,1}(m)$ and $\pm\lambda_{k,2}(m)$ are eigenvalues of \eqref{spectral problem} for this choice of $\mu$, counted with multiplicity. For each $\mu$, the nine families are disjoint. Moreover, let $\ep_k^{-}$ and $\alpha_k$ be given in Table~\ref{tab: collisions}, let $\ep_k^{+}\bydef\ep_k^{-}+10^{-5}$, and let $\tau_k\bydef0.00015$ for $k\leq10$ and $\tau_k\bydef0.00006$ otherwise. Then, writing $\ep=\sqrt{\bar m-m}$, we have the following.
\begin{enumerate}[label=\rm(\roman*),leftmargin=2.2em,itemsep=3pt]
\item For $0\leq\ep\leq \ep_k^{-}-\tau_k$, the four eigenvalues are purely imaginary and simple.
\item For some $\ep\in(\ep_k^{-},\ep_k^{+})$, $\lambda_{k,1}(m)=\lambda_{k,2}(m)$ is a double eigenvalue.
\item For $\ep\geq \ep_k^{+}+\tau_k$, the four eigenvalues are simple and off the imaginary axis, with $\lambda_{k,1}(m)=-\overline{\lambda_{k,2}(m)}$ and $\operatorname{Re}\lambda_{k,2}(m)>0$. Moreover, $\operatorname{Re}\lambda_{k,2}(m)>\alpha_k$ for $\ep\geq0.055$.
\end{enumerate}
\end{theorem}

\begin{table}[htbp]
\centering
\begin{tabular}{crcc@{\hspace{1.1cm}}crcc}
\toprule
\multicolumn{4}{c}{$\mu=0$}&\multicolumn{4}{c}{$\mu=1/2$}\\
\cmidrule(lr){1-4}\cmidrule(lr){5-8}
$k$ & $k/2$ & $\ep_k^{-}$ & $\alpha_k$ & $k$ & $k/2$ & $\ep_k^{-}$ & $\alpha_k$\\
\midrule
2 & 1 & 0.039920 & 0.237 & 1 & $1/2$ & 0.041470 & 0.128\\
4 & 2 & 0.039522 & 0.357 & 3 & $3/2$ & 0.039501 & 0.278\\
6 & 3 & 0.040090 & 0.486 & 5 & $5/2$ & 0.039747 & 0.426\\
8 & 4 & 0.041000 & 0.581 & 7 & $7/2$ & 0.040512 & 0.538\\
10 & 5 & 0.042159 & 0.641 & 9 & $9/2$ & 0.041549 & 0.615\\
12 & 6 & 0.043588 & 0.666 & 11 & $11/2$ & 0.042836 & 0.658\\
14 & 7 & 0.045373 & 0.650 & 13 & $13/2$ & 0.044428 & 0.663\\
16 & 8 & 0.047687 & 0.581 & 15 & $15/2$ & 0.046448 & 0.623\\
18 & 9 & 0.050901 & 0.474 & 17 & $17/2$ & 0.049144 & 0.519\\
\bottomrule
\end{tabular}
\caption{For each $k$, we enclose a collision in $(\ep_k^{-},\ep_k^{-}+10^{-5})$ and give a lower bound $\alpha_k$ on the growth rate for $\ep\geq0.055$.}\label{tab: collisions}
\end{table}

\begin{proof}
We proceed as in the proof of Proposition~\ref{prop: periodic quartet}. We enclose the two eigenvalues in disjoint disks centered on the imaginary axis on $[0,\ep_k^{-}-\tau_k]$ and at $\ep=\ep_k^{-}$, in the same disk on $[\ep_k^{-}-\tau_k,\ep_k^{+}+\tau_k]$, and in a disk strictly to the right of the imaginary axis and its reflection at $\ep=\ep_k^{+}$ (cf.~Figure~\ref{fig: pair of disks} for $k=2$). For $\ep\geq\ep_k^{+}+\tau_k$, we follow the eigenvalue with positive real part, and $\alpha_k$ is the minimum of $\operatorname{Re}z_0-r$ over the subintervals with $\ep\geq0.055$. Finally, for $k\leq16$, the enclosures of indices $k$ and $k+2$ have disjoint imaginary parts, which proves the disjointness of the families.
\end{proof}

Together with Theorem~\ref{thm: fixed exponent}, we obtain $74$ branches of eigenvalues along $\mathcal C$, counted with multiplicity. We do not know whether each collision is unique. Moreover, the growth rate need not increase with the amplitude (cf.~Figure~\ref{fig: many branches}).
\begin{corollary}\label{cor: nonmonotone growth}
The function $\ep\mapsto\operatorname{Re}\lambda_{18,2}(\bar m-\ep^2)$ has a local maximum followed by a local minimum in $(0,0.21)$. More precisely, we have
\begin{equation}\label{eq: nonmonotone growth}
 \operatorname{Re}\lambda_{18,2}(\bar m-0.1^2)>1.48,\qquad
 \operatorname{Re}\lambda_{18,2}(\bar m-0.155^2)<0.86,\qquad
 \operatorname{Re}\lambda_{18,2}(\bar m-0.21^2)>3.24 .
\end{equation}
\end{corollary}
\begin{proof}
The estimates \eqref{eq: nonmonotone growth} follow from the enclosures in the proof of Theorem~\ref{thm: additional frequencies}, and we conclude using that $\operatorname{Re}\lambda_{18,2}(\bar m)=0$.
\end{proof}

\begin{figure}[htbp]
\centering
\begin{tikzpicture}[font=\small,line cap=round,line join=round]
\begin{scope}[x=7cm,y=.57cm]
\foreach \y in {2,4,6,8}{
 \draw[black!14] (0,\y)--(.965,\y);
 \node[left] at (0,\y) {$\y$};}
\draw[->] (0,0)--(1,0) node[right] {$\ep$};
\draw[->] (0,0)--(0,8.5) node[above] {$\operatorname{Re}\lambda$};
\foreach \x in {0,0.2,0.4,0.6,0.8}
 \draw (\x,0)--++(0,-.12) node[below] {$\x$};
\draw[black!65,thin] plot coordinates {
(0.039920,0.00000) (0.039931,0.00407) (0.039932,0.00471) (0.039934,0.00544) (0.039937,0.00627)
(0.039941,0.00722) (0.039945,0.00834) (0.039952,0.00964) (0.039960,0.01113) (0.039971,0.01284)
(0.039985,0.01481) (0.040005,0.01710) (0.040031,0.01973) (0.040065,0.02276) (0.040111,0.02626)
(0.040172,0.03031) (0.040254,0.03499) (0.040362,0.04039) (0.040506,0.04664) (0.040698,0.05387)
(0.040954,0.06224) (0.041293,0.07195) (0.041746,0.08323) (0.042348,0.09635) (0.042998,0.10892)
(0.043132,0.11136) (0.043323,0.11474) (0.043556,0.11878) (0.043842,0.12357) (0.044192,0.12923)
(0.044621,0.13590) (0.045147,0.14372) (0.045790,0.15287) (0.046579,0.16353) (0.047545,0.17592)
(0.048729,0.19029) (0.050179,0.20693) (0.051955,0.22618) (0.054131,0.24848) (0.056797,0.27431)
(0.060062,0.30429) (0.064063,0.33914) (0.068964,0.37977) (0.074967,0.42725) (0.082322,0.48284)
(0.091332,0.54803) (0.102370,0.62449) (0.115891,0.71407) (0.130880,0.80893) (0.145880,0.89971)
(0.160880,0.98667) (0.175880,1.07002) (0.190880,1.14994) (0.205880,1.22655) (0.220880,1.29996)
(0.235880,1.37026) (0.250880,1.43756) (0.265880,1.50195) (0.280880,1.56350) (0.295880,1.62231)
(0.310880,1.67846) (0.325880,1.73203) (0.337985,1.77344) (0.348666,1.80867) (0.358803,1.84099)
(0.368967,1.87233) (0.379570,1.90393) (0.390241,1.93462) (0.399582,1.96060) (0.410839,1.99083)
(0.419804,2.01409) (0.430838,2.04174) (0.440331,2.06470) (0.447932,2.08255) (0.454042,2.09655)
(0.458969,2.10763) (0.462952,2.11644) (0.466178,2.12349) (0.468795,2.12915) (0.470921,2.13371)
(0.472649,2.13739) (0.474055,2.14037) (0.481023,2.15491) (0.488864,2.17084) (0.498391,2.18961)
(0.506034,2.20422) (0.514110,2.21922) (0.522336,2.23405) (0.528956,2.24568) (0.537184,2.25974)
(0.544331,2.27162) (0.550096,2.28099) (0.554757,2.28842) (0.558534,2.29435) (0.561598,2.29910)
(0.564086,2.30292) (0.566110,2.30600) (0.567756,2.30849) (0.569097,2.31051) (0.570226,2.31220)
(0.576871,2.32201) (0.583247,2.33121) (0.590012,2.34075) (0.596933,2.35026) (0.602524,2.35778)
(0.609497,2.36695) (0.615576,2.37476) (0.620984,2.38157) (0.627608,2.38974) (0.632964,2.39620)
(0.637302,2.40135) (0.640822,2.40547) (0.643680,2.40878) (0.646005,2.41145) (0.647896,2.41361)
(0.649436,2.41535) (0.650690,2.41676) (0.651712,2.41791) (0.654480,2.42100) (0.660229,2.42732)
(0.665254,2.43275) (0.669328,2.43708) (0.673672,2.44164) (0.678139,2.44626) (0.682125,2.45032)
(0.687023,2.45524) (0.690995,2.45917) (0.695232,2.46332) (0.699590,2.46752) (0.703128,2.47088)
(0.707561,2.47505) (0.711445,2.47866) (0.714599,2.48156) (0.717164,2.48389) (0.719251,2.48578)
(0.720950,2.48730) (0.722334,2.48854) (0.723462,2.48955) (0.724381,2.49036) (0.727548,2.49316)
(0.731658,2.49675) (0.734996,2.49964) (0.739181,2.50321) (0.742850,2.50632) (0.746129,2.50906)
(0.750164,2.51241) (0.753442,2.51509) (0.757553,2.51843) (0.761158,2.52133) (0.764380,2.52390)
(0.768346,2.52703) (0.771569,2.52955) (0.775012,2.53222) (0.778559,2.53495) (0.781442,2.53715)
(0.783789,2.53892) (0.785699,2.54036) (0.787254,2.54153) (0.788522,2.54248) (0.789555,2.54325)
(0.790397,2.54388) (0.793076,2.54587) (0.796127,2.54812) (0.799885,2.55087) (0.802939,2.55308)
(0.806204,2.55544) (0.809569,2.55785) (0.812305,2.55979) (0.815741,2.56222) (0.818756,2.56434)
(0.821980,2.56659) (0.825303,2.56890) (0.828005,2.57076) (0.831399,2.57309) (0.834378,2.57512)
(0.837044,2.57693) (0.840330,2.57915) (0.843002,2.58095) (0.845177,2.58241) (0.846949,2.58359)
(0.848392,2.58455) (0.849568,2.58533) (0.850527,2.58597) (0.851310,2.58649) (0.853126,2.58769)
(0.856258,2.58975) (0.859007,2.59156) (0.861948,2.59348) (0.864982,2.59545) (0.867450,2.59705)
(0.870551,2.59906) (0.873274,2.60081) (0.875712,2.60238) (0.878718,2.60430) (0.881164,2.60586)
(0.883782,2.60753) (0.886482,2.60925) (0.888901,2.61078) (0.891883,2.61266) (0.894309,2.61419)
(0.896906,2.61583) (0.899585,2.61751) (0.901766,2.61887) (0.903543,2.61999) (0.904991,2.62089)
(0.906171,2.62163) (0.907133,2.62223) (0.907917,2.62272) (0.908910,2.62334) (0.911767,2.62512)
(0.914093,2.62656) (0.916583,2.62811) (0.919152,2.62970) (0.921244,2.63100) (0.923874,2.63263)
(0.926185,2.63405) (0.928256,2.63533) (0.930811,2.63691) (0.932890,2.63820) (0.935505,2.63981)
(0.937803,2.64123) (0.939862,2.64249) (0.942402,2.64406) (0.944471,2.64533) (0.946685,2.64670)
(0.948972,2.64811) (0.951020,2.64937) (0.953548,2.65093) (0.955606,2.65219) (0.957282,2.65323)
(0.958649,2.65407) (0.959763,2.65476) (0.960672,2.65532) (0.961412,2.65577) (0.961628,2.65591)};
\draw[black!65,thin] plot coordinates {
(0.039522,0.00000) (0.039895,0.06087) (0.040861,0.11658) (0.041949,0.15802) (0.051133,0.36266)
(0.067435,0.60289) (0.082358,0.78614) (0.097281,0.95217) (0.112203,1.10617) (0.127126,1.25054)
(0.142048,1.38667) (0.156971,1.51550) (0.171894,1.63773) (0.186816,1.75390) (0.201739,1.86447)
(0.216661,1.96983) (0.231584,2.07029) (0.246506,2.16615) (0.261429,2.25763) (0.276352,2.34495)
(0.291274,2.42831) (0.306197,2.50787) (0.321119,2.58378) (0.336042,2.65618) (0.350964,2.72520)
(0.369177,2.80504) (0.387205,2.87949) (0.404431,2.94656) (0.420952,3.00731) (0.436849,3.06258)
(0.452187,3.11307) (0.467022,3.15936) (0.484694,3.21136) (0.504904,3.26686) (0.524336,3.31643)
(0.543073,3.36092) (0.561184,3.40100) (0.578730,3.43724) (0.595758,3.47012) (0.612314,3.50004)
(0.628433,3.52736) (0.644149,3.55235) (0.659491,3.57528) (0.674483,3.59638) (0.689150,3.61582)
(0.703511,3.63379) (0.717585,3.65042) (0.731388,3.66586) (0.744935,3.68022) (0.758240,3.69359)
(0.771316,3.70609) (0.784173,3.71777) (0.796824,3.72873) (0.809276,3.73902) (0.821540,3.74871)
(0.833623,3.75784) (0.845534,3.76648) (0.857279,3.77466) (0.868866,3.78241) (0.880300,3.78979)
(0.891587,3.79681) (0.902734,3.80352) (0.913744,3.80994) (0.924623,3.81608) (0.935376,3.82199)
(0.946006,3.82767) (0.956519,3.83314) (0.959997,3.83492)};
\draw[black!65,thin] plot coordinates {
(0.040090,0.00000) (0.040304,0.06162) (0.040482,0.08390) (0.040504,0.08624) (0.040915,0.12232)
(0.042894,0.22817) (0.057487,0.60593) (0.072410,0.86838) (0.087332,1.09188) (0.102255,1.29204)
(0.117177,1.47510) (0.132100,1.64449) (0.147023,1.80248) (0.161945,1.95074) (0.176868,2.09053)
(0.191790,2.22288) (0.206713,2.34861) (0.221635,2.46836) (0.236558,2.58269) (0.251481,2.69203)
(0.266403,2.79674) (0.281326,2.89711) (0.296248,2.99338) (0.311171,3.08575) (0.326093,3.17437)
(0.341016,3.25938) (0.356652,3.34471) (0.375283,3.44153) (0.393031,3.52900) (0.410012,3.60846)
(0.426317,3.68099) (0.442021,3.74743) (0.457186,3.80851) (0.471864,3.86482) (0.491523,3.93604)
(0.511463,4.00354) (0.530655,4.06419) (0.549176,4.11889) (0.567093,4.16837) (0.584461,4.21327)
(0.601327,4.25411) (0.617733,4.29136) (0.633715,4.32539) (0.649303,4.35657) (0.664526,4.38517)
(0.679408,4.41146) (0.693970,4.43568) (0.708233,4.45801) (0.722215,4.47864) (0.735931,4.49773)
(0.749396,4.51542) (0.762624,4.53183) (0.775625,4.54707) (0.788413,4.56126) (0.800996,4.57447)
(0.813385,4.58680) (0.825587,4.59831) (0.837612,4.60908) (0.849467,4.61916) (0.861159,4.62861)
(0.872694,4.63748) (0.884078,4.64581) (0.895318,4.65365) (0.906419,4.66104) (0.917385,4.66801)
(0.928221,4.67458) (0.938933,4.68081) (0.949523,4.68670) (0.959997,4.69228)};
\draw[black!65,thin] plot coordinates {
(0.041000,0.00000) (0.041174,0.06770) (0.042103,0.17318) (0.044070,0.29179) (0.053251,0.60401)
(0.067435,0.92569) (0.082358,1.19681) (0.097281,1.43111) (0.112203,1.64027) (0.127126,1.83040)
(0.142048,2.00541) (0.156971,2.16809) (0.171894,2.32051) (0.186816,2.46428) (0.201739,2.60068)
(0.216661,2.73071) (0.231584,2.85518) (0.246506,2.97472) (0.261429,3.08985) (0.276352,3.20094)
(0.291274,3.30831) (0.306197,3.41217) (0.321119,3.51267) (0.336042,3.60994) (0.350964,3.70404)
(0.369177,3.81466) (0.387205,3.91963) (0.404431,4.01572) (0.420952,4.10404) (0.436849,4.18549)
(0.452187,4.26079) (0.467022,4.33058) (0.484694,4.40986) (0.504904,4.49544) (0.524336,4.57273)
(0.543073,4.64272) (0.561184,4.70629) (0.578730,4.76415) (0.595758,4.81694) (0.612314,4.86519)
(0.628433,4.90938) (0.644149,4.94992) (0.659491,4.98717) (0.674483,5.02146) (0.689150,5.05306)
(0.703511,5.08222) (0.717585,5.10918) (0.731388,5.13412) (0.744935,5.15723) (0.758240,5.17866)
(0.771316,5.19855) (0.784173,5.21705) (0.796824,5.23426) (0.809276,5.25029) (0.821540,5.26523)
(0.833623,5.27917) (0.845534,5.29219) (0.857279,5.30436) (0.868866,5.31574) (0.880300,5.32641)
(0.891587,5.33640) (0.902734,5.34577) (0.913744,5.35456) (0.924623,5.36283) (0.935376,5.37060)
(0.946006,5.37791) (0.956519,5.38479) (0.959997,5.38699)};
\draw[black!65,thin] plot coordinates {
(0.042159,0.00000) (0.042470,0.10534) (0.044575,0.29781) (0.057487,0.77978) (0.072410,1.12944)
(0.087332,1.40920) (0.102255,1.64881) (0.117177,1.86054) (0.132100,2.05138) (0.147023,2.22593)
(0.161945,2.38750) (0.176868,2.53858) (0.191790,2.68115) (0.206713,2.81674) (0.221635,2.94661)
(0.236558,3.07176) (0.251481,3.19300) (0.266403,3.31095) (0.281326,3.42607) (0.296248,3.53870)
(0.311171,3.64905) (0.326093,3.75722) (0.341016,3.86325) (0.356652,3.97199) (0.375283,4.09829)
(0.393031,4.21509) (0.410012,4.32342) (0.426317,4.42412) (0.442021,4.51787) (0.457186,4.60528)
(0.471864,4.68689) (0.491523,4.79146) (0.511463,4.89194) (0.530655,4.98331) (0.549176,5.06656)
(0.567093,5.14255) (0.584461,5.21204) (0.601327,5.27569) (0.617733,5.33407) (0.633715,5.38772)
(0.649303,5.43708) (0.664526,5.48257) (0.679408,5.52453) (0.693970,5.56330) (0.708233,5.59915)
(0.722215,5.63235) (0.735931,5.66313) (0.749396,5.69169) (0.762624,5.71821) (0.775625,5.74288)
(0.788413,5.76583) (0.800996,5.78722) (0.813385,5.80715) (0.825587,5.82575) (0.837612,5.84311)
(0.849467,5.85934) (0.861159,5.87452) (0.872694,5.88873) (0.884078,5.90203) (0.895318,5.91450)
(0.906419,5.92619) (0.917385,5.93716) (0.928221,5.94746) (0.938933,5.95713) (0.949523,5.96623)
(0.959997,5.97479)};
\draw[black!65,thin] plot coordinates {
(0.043588,0.00000) (0.043865,0.11043) (0.045736,0.31118) (0.057487,0.81259) (0.072410,1.19405)
(0.087332,1.48791) (0.102255,1.73307) (0.117177,1.94514) (0.132100,2.13281) (0.147023,2.30174)
(0.161945,2.45600) (0.176868,2.59872) (0.191790,2.73243) (0.206713,2.85925) (0.221635,2.98097)
(0.236558,3.09918) (0.251481,3.21521) (0.266403,3.33015) (0.281326,3.44486) (0.296248,3.55989)
(0.311171,3.67555) (0.326093,3.79184) (0.341016,3.90855) (0.356652,4.03087) (0.375283,4.17587)
(0.393031,4.31233) (0.410012,4.44055) (0.426317,4.56088) (0.442021,4.67374) (0.457186,4.77956)
(0.471864,4.87879) (0.491523,5.00649) (0.511463,5.12968) (0.530655,5.24208) (0.549176,5.34480)
(0.567093,5.43879) (0.584461,5.52494) (0.601327,5.60400) (0.617733,5.67666) (0.633715,5.74354)
(0.649303,5.80518) (0.664526,5.86206) (0.679408,5.91461) (0.693970,5.96322) (0.708233,6.00823)
(0.722215,6.04996) (0.735931,6.08869) (0.749396,6.12467) (0.762624,6.15813) (0.775625,6.18927)
(0.788413,6.21828) (0.800996,6.24532) (0.813385,6.27056) (0.825587,6.29413) (0.837612,6.31616)
(0.849467,6.33676) (0.861159,6.35604) (0.872694,6.37410) (0.884078,6.39103) (0.895318,6.40690)
(0.906419,6.42179) (0.917385,6.43578) (0.928221,6.44892) (0.938933,6.46126) (0.949523,6.47288)
(0.959997,6.48380)};
\draw[black!65,thin] plot coordinates {
(0.045373,0.00000) (0.045608,0.10935) (0.047186,0.30695) (0.057487,0.80494) (0.072410,1.21335)
(0.087332,1.51263) (0.102255,1.75319) (0.117177,1.95391) (0.132100,2.12488) (0.147023,2.27245)
(0.161945,2.40116) (0.176868,2.51458) (0.191790,2.61592) (0.206713,2.70842) (0.221635,2.79578)
(0.236558,2.88258) (0.251481,2.97461) (0.266403,3.07860) (0.281326,3.20052) (0.296248,3.34224)
(0.311171,3.49937) (0.326093,3.66370) (0.341016,3.82775) (0.355055,3.97765) (0.364531,4.07540)
(0.375283,4.18266) (0.393031,4.35124) (0.410012,4.50336) (0.426317,4.64203) (0.442021,4.76970)
(0.457186,4.88826) (0.471864,4.99915) (0.484694,5.09326) (0.504904,5.23657) (0.524336,5.36885)
(0.543073,5.49124) (0.561184,5.60461) (0.578730,5.70963) (0.595758,5.80691) (0.612314,5.89702)
(0.628433,5.98050) (0.644149,6.05783) (0.659491,6.12951) (0.674483,6.19597) (0.689150,6.25763)
(0.703511,6.31487) (0.717585,6.36804) (0.731388,6.41747) (0.744935,6.46346) (0.758240,6.50627)
(0.771316,6.54617) (0.784173,6.58337) (0.796824,6.61809) (0.809276,6.65051) (0.821540,6.68081)
(0.833623,6.70915) (0.845534,6.73567) (0.857279,6.76051) (0.868866,6.78379) (0.880300,6.80563)
(0.891587,6.82611) (0.902734,6.84535) (0.913744,6.86342) (0.924623,6.88040) (0.935376,6.89638)
(0.946006,6.91142) (0.956519,6.92557) (0.959997,6.93010)};
\draw[black!65,thin] plot coordinates {
(0.047687,0.00000) (0.047868,0.09989) (0.049066,0.27897) (0.057487,0.74659) (0.072410,1.18003)
(0.087332,1.47396) (0.102255,1.69441) (0.117177,1.86268) (0.132100,1.98799) (0.147023,2.07390)
(0.161945,2.12002) (0.176868,2.12244) (0.191790,2.07822) (0.202982,2.05777) (0.210443,2.17638)
(0.217905,2.40350) (0.231584,2.80188) (0.246506,3.15779) (0.261429,3.45633) (0.276352,3.71517)
(0.291274,3.94448) (0.306197,4.15054) (0.321119,4.33748) (0.336042,4.50817) (0.350964,4.66472)
(0.369177,4.83887) (0.387205,4.99495) (0.404431,5.13046) (0.420952,5.24903) (0.436849,5.35348)
(0.452187,5.44604) (0.467022,5.52856) (0.479508,5.59321) (0.489824,5.64365) (0.504904,5.71318)
(0.524336,5.79695) (0.543073,5.87369) (0.561184,5.94647) (0.578730,6.01769) (0.595758,6.08891)
(0.612314,6.16073) (0.628433,6.23300) (0.644149,6.30505) (0.659491,6.37606) (0.674483,6.44524)
(0.689150,6.51198) (0.703511,6.57586) (0.717585,6.63663) (0.731388,6.69418) (0.744935,6.74851)
(0.758240,6.79968) (0.771316,6.84778) (0.784173,6.89297) (0.796824,6.93538) (0.809276,6.97517)
(0.821540,7.01251) (0.833623,7.04754) (0.845534,7.08041) (0.857279,7.11127) (0.868866,7.14024)
(0.880300,7.16746) (0.891587,7.19304) (0.902734,7.21709) (0.913744,7.23971) (0.924623,7.26100)
(0.935376,7.28104) (0.946006,7.29992) (0.956519,7.31772) (0.959997,7.32342)};
\draw[black,thick] plot coordinates {
(0.050901,0.00000) (0.051103,0.10642) (0.052444,0.29682) (0.057238,0.59904) (0.065446,0.89656)
(0.074399,1.11909) (0.083353,1.28525) (0.092306,1.41145) (0.101260,1.50422) (0.110214,1.56537)
(0.119167,1.59307) (0.128121,1.58086) (0.136328,1.52165) (0.140805,1.46062) (0.142297,1.43388)
(0.143789,1.40306) (0.145282,1.36739) (0.146774,1.32580) (0.148266,1.27675) (0.149758,1.21785)
(0.150878,1.16495) (0.151624,1.12413) (0.152370,1.07746) (0.153116,1.02311) (0.153676,0.97566)
(0.154049,0.94002) (0.154422,0.90077) (0.154701,0.86934) (0.154888,0.84839) (0.155028,0.83379)
(0.155121,0.82537) (0.155214,0.81882) (0.155308,0.81505) (0.155401,0.81497) (0.155494,0.81915)
(0.155587,0.82745) (0.155681,0.83910) (0.155774,0.85308) (0.155867,0.86848) (0.156007,0.89283)
(0.156194,0.92570) (0.156380,0.95778) (0.156660,1.00346) (0.157033,1.05964) (0.157406,1.11106)
(0.157779,1.15852) (0.158339,1.22370) (0.159085,1.30186) (0.159831,1.37240) (0.160577,1.43703)
(0.161696,1.52541) (0.163189,1.63107) (0.164681,1.72630) (0.169158,1.97006) (0.173634,2.17319)
(0.178111,2.35036) (0.184826,2.58310) (0.193780,2.85142) (0.202733,3.08662) (0.211687,3.29785)
(0.220641,3.49061) (0.229594,3.66855) (0.238548,3.83419) (0.247501,3.98938) (0.256455,4.13551)
(0.265408,4.27366) (0.274362,4.40469) (0.283315,4.52931) (0.292269,4.64806) (0.301222,4.76143)
(0.310176,4.86982) (0.319130,4.97355) (0.328083,5.07292) (0.337037,5.16818) (0.345990,5.25953)
(0.355055,5.34824) (0.364531,5.43708) (0.373766,5.52000) (0.382778,5.59758) (0.391583,5.67029)
(0.400194,5.73854) (0.408624,5.80270) (0.416883,5.86308) (0.424982,5.91996) (0.432930,5.97358)
(0.440734,6.02418) (0.448402,6.07194) (0.455941,6.11704) (0.463358,6.15965) (0.470658,6.19991)
(0.476894,6.23302) (0.482108,6.25979) (0.487266,6.28548) (0.492370,6.31013) (0.497421,6.33379)
(0.502422,6.35648) (0.507374,6.37826) (0.512277,6.39914) (0.517134,6.41918) (0.525923,6.45382)
(0.535345,6.48870) (0.544605,6.52077) (0.553710,6.55027) (0.562667,6.57741) (0.571485,6.60240)
(0.580168,6.62545) (0.588723,6.64676) (0.597155,6.66655) (0.605471,6.68501) (0.613673,6.70237)
(0.621767,6.71884) (0.629758,6.73465) (0.637648,6.75000) (0.645441,6.76513) (0.653142,6.78025)
(0.660753,6.79556) (0.668277,6.81124) (0.675718,6.82745) (0.683077,6.84432) (0.690358,6.86195)
(0.697563,6.88039) (0.704695,6.89965) (0.711755,6.91973) (0.718745,6.94056) (0.725668,6.96207)
(0.732526,6.98417) (0.739320,7.00675) (0.746053,7.02968) (0.752725,7.05287) (0.759338,7.07620)
(0.765895,7.09957) (0.772395,7.12288) (0.778842,7.14606) (0.785235,7.16903) (0.791577,7.19174)
(0.797869,7.21412) (0.804111,7.23615) (0.810305,7.25778) (0.816452,7.27899) (0.822554,7.29975)
(0.828610,7.32006) (0.834622,7.33990) (0.840592,7.35926) (0.846519,7.37815) (0.852405,7.39656)
(0.858251,7.41449) (0.864057,7.43195) (0.869824,7.44895) (0.875554,7.46548) (0.881246,7.48157)
(0.886902,7.49721) (0.892522,7.51242) (0.898106,7.52721) (0.903656,7.54158) (0.909173,7.55555)
(0.914655,7.56913) (0.920106,7.58232) (0.925524,7.59514) (0.930911,7.60760) (0.936266,7.61971)
(0.941592,7.63148) (0.946887,7.64291) (0.952153,7.65402) (0.957389,7.66482) (0.960865,7.67185)};

\node at (.68,7.77) {$k=18$};
\node at (.68,1.79) {$k=2$};
\end{scope}
\begin{scope}[shift={(9cm,0cm)},x=45cm,y=1.14cm]
\foreach \y in {1,2,3,4}{
 \draw[black!14] (0,\y)--(.146,\y);
 \node[left] at (0,\y) {$\y$};}
\draw[->] (0,0)--(.152,0) node[right] {$\ep$};
\draw[->] (0,0)--(0,4.25) node[above] {$\operatorname{Re}\lambda_{18,2}$};
\foreach \x/\v in {.02/0.10,.05/0.13,.08/0.16,.11/0.19,.14/0.22}
 \draw (\x,0)--++(0,-.06) node[below] {$\v$};
\draw[black,thick] plot coordinates {
(0.000368,1.23482) (0.003353,1.28525) (0.006337,1.33131) (0.009322,1.37330) (0.012306,1.41145)
(0.015291,1.44593) (0.018275,1.47683) (0.021260,1.50422) (0.024244,1.52813) (0.027229,1.54854)
(0.030214,1.56537) (0.033198,1.57852) (0.036183,1.58783) (0.039167,1.59307) (0.042152,1.59394)
(0.045136,1.59004) (0.048121,1.58086) (0.051105,1.56568) (0.054090,1.54357) (0.056328,1.52165)
(0.057820,1.50411) (0.059313,1.48388) (0.060805,1.46062) (0.062297,1.43388) (0.063789,1.40306)
(0.065282,1.36739) (0.066774,1.32580) (0.068266,1.27675) (0.069758,1.21785) (0.070878,1.16495)
(0.071624,1.12413) (0.072370,1.07746) (0.073116,1.02311) (0.073676,0.97566) (0.074049,0.94002)
(0.074422,0.90077) (0.074701,0.86934) (0.074888,0.84839) (0.075028,0.83379) (0.075121,0.82537)
(0.075214,0.81882) (0.075308,0.81505) (0.075401,0.81497) (0.075494,0.81915) (0.075587,0.82745)
(0.075681,0.83910) (0.075774,0.85308) (0.075867,0.86848) (0.076007,0.89283) (0.076194,0.92570)
(0.076380,0.95778) (0.076660,1.00346) (0.077033,1.05964) (0.077406,1.11106) (0.077779,1.15852)
(0.078339,1.22370) (0.079085,1.30186) (0.079831,1.37240) (0.080577,1.43703) (0.081696,1.52541)
(0.083189,1.63107) (0.084681,1.72630) (0.086173,1.81354) (0.087665,1.89441) (0.089158,1.97006)
(0.090650,2.04134) (0.092142,2.10888) (0.093634,2.17319) (0.095127,2.23467) (0.096619,2.29363)
(0.098111,2.35036) (0.099604,2.40506) (0.101842,2.48373) (0.104826,2.58310) (0.107811,2.67703)
(0.110795,2.76627) (0.113780,2.85142) (0.116764,2.93294) (0.119749,3.01124) (0.122733,3.08662)
(0.125718,3.15937) (0.128703,3.22971) (0.131687,3.29785) (0.134672,3.36395) (0.137656,3.42816)
(0.140641,3.49061) (0.143625,3.55143)};
\draw[black!40,densely dotted] (0.02000,0)--(0.02000,1.49339);
\fill (0.02000,1.49339) circle (1.65pt);
\draw[black!40,densely dotted] (0.07500,0)--(0.07500,0.83650);
\fill (0.07500,0.83650) circle (1.65pt);
\draw[black!40,densely dotted] (0.13000,0)--(0.13000,3.25980);
\fill (0.13000,3.25980) circle (1.65pt);

\end{scope}
\end{tikzpicture}
\caption{On the left, the growth rates of the nine co-periodic families of Theorem~\ref{thm: additional frequencies}. On the right, the growth rate $\operatorname{Re}\lambda_{18,2}$ for $k=18$ on a smaller interval in $\ep$. The curves interpolate approximate eigenvalues, and the three dots correspond to the estimates in \eqref{eq: nonmonotone growth}.}
\label{fig: many branches}
\end{figure}
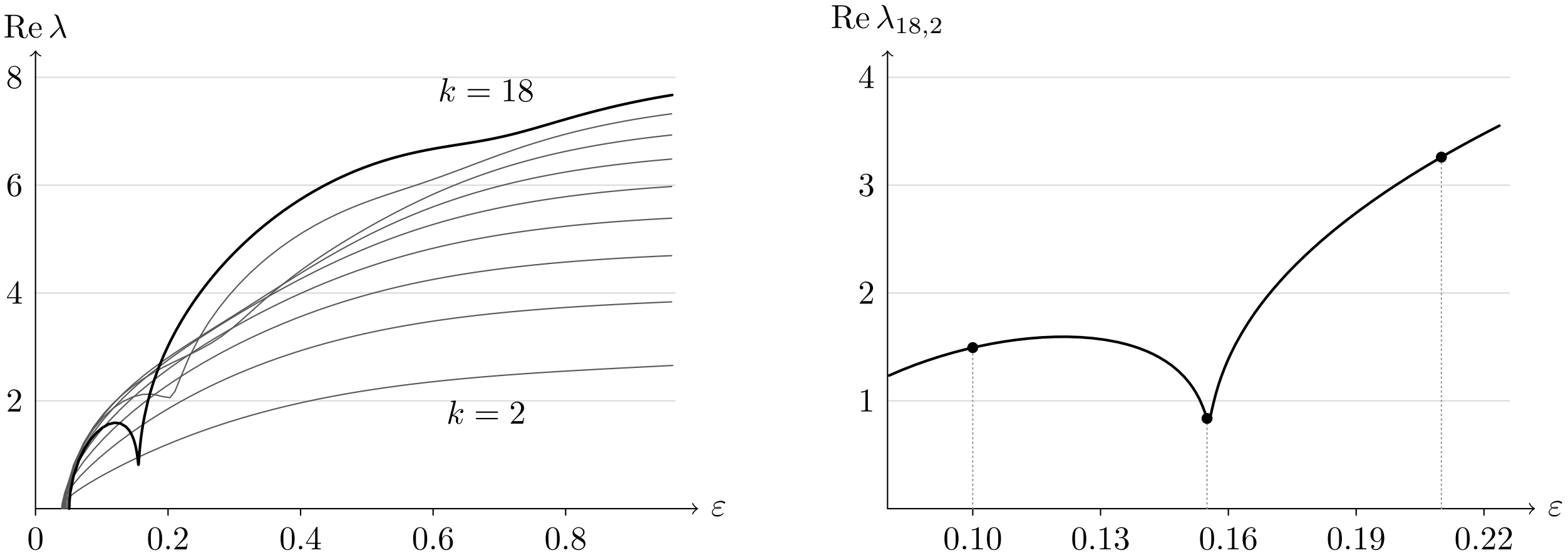

\subsection{Irrotational waves}\label{subsect: irrotational}

In this section, we let $\gamma=0$, $g=1$ and $h=2$, and we prove Theorem~\ref{thm: irrotational}.
\begin{proposition}\label{prop: irrotational waves}
Let $\gamma=0$, $g=1$ and $h=2$, and let $m\in\{-2.020,-2.145,-2.148\}$. There exists a smooth even irrotational steady wave $(Q,\eta)$, with $[\eta]=2$, such that
\begin{equation}\label{eq: irrotational enclosure}
 |Q-\bar Q|+\|\eta-\bar\eta\|_X\leq r_0,
\end{equation}
where $\bar Q\in\mathbb R$ and the trigonometric polynomial $\bar\eta$ are given in~\cite{code}, and where $r_0=3.66\cdot10^{-16}$, $1.81\cdot10^{-13}$ and $1.42\cdot10^{-12}$, respectively. Moreover, $\eta$ is decreasing on $(0,\pi)$, $\xi_x>0.8218$ and $Q-2\eta>0.0542$, so that the profile is a graph with crest at $x=0$ and trough at $x=\pi$, and there is no stagnation point on the free surface. Finally, the height $H=\eta(0)-\eta(\pi)$ satisfies $0.0716<H/(2\pi)<0.0717$, $0.1293<H/(2\pi)<0.1294$ and $0.1312<H/(2\pi)<0.1313$, respectively.
\end{proposition}
\begin{proof}
We write the steady problem as a zero-finding problem for $Q$ and the Fourier coefficients of $\eta$, which only involves products and the Fourier multipliers $D_x$ and $D_y$. A Newton--Kantorovich argument as in~\cite[Section~4]{CH}, with an approximate inverse made of a finite part and a diagonal tail, provides \eqref{eq: irrotational enclosure}. More precisely, we use the norm $\sum_{n\in\mathbb Z}(1+|n|)^2|v_n|$ instead of $\|v\|_X$, so that $|\eta_x-\bar\eta_x|\leq r_0|\sin x|$ since $|\sin(nx)|\leq n|\sin x|$. Hence, $\eta$ is decreasing on $(0,\pi)$ since we verify that $-\bar\eta_x/\sin x>r_0$ on this interval. The other bounds follow from \eqref{eq: irrotational enclosure} and explicit computations on $(\bar Q,\bar\eta)$, and the wave is smooth since $Q-2\eta>0$ and $\xi_x>0$ (cf.~\cite[Lemma~4.10]{CH}).
\end{proof}

Since $\gamma=0$, we have $W=m/2$, the term $5ia\tanh(-2iD_x)p$ disappears from \eqref{spectral problem}, and Lemmas~\ref{lem: Floquet modes} and~\ref{lem: co-periodic modes} and Proposition~\ref{prop: localized} still hold. Moreover, $a=J/W$ and $W^2b=\xi_xJ+i\tanh(-2iD_x)(J\eta_x)$ by the proof of Lemma~\ref{lem: first derivatives}, so that $a$ and $b$ only involve $\xi_x$ and $\eta_x$. We plot approximations of selected eigenvalues of the three waves as $\mu$ varies in Figure~\ref{fig: irrotational}.
\begin{proof}[Proof of Theorem~\ref{thm: irrotational}]
The waves are given by Proposition~\ref{prop: irrotational waves}, and we compute $\bar a,\bar b$ using the above identities. On each subinterval of $\mu$, we apply Proposition~\ref{lem: gershgorin} to \eqref{undivided problem} with $\mathcal I=\{n_0\}$ and the parameters of Table~\ref{tab: parameters}, where $z_0$ and $P_Ke_{n_0}$ are affine in $\mu$. Then, we join consecutive subintervals using \eqref{eq: periodic junction}, and the lower bounds on $\operatorname{Re}\lambda$ are given by the minimum of $\operatorname{Re}z_0-r$.

For $m=-2.020$ and $0.3265\leq\mu\leq0.327$, we enclose two eigenvalues in a disk centered on the imaginary axis, which contains the last disk above and its reflection, and we obtain the collision as in the proof of Proposition~\ref{prop: periodic quartet}, by enclosing them separately at $\mu=0.32665$ and $\mu=0.32666$. We proceed similarly for $m=-2.145$ and $0.0525\leq\mu\leq0.0532$, enclosing the eigenvalues separately at $\mu=0.0528$ and $\mu=0.0529$. For $\mu=1/2$, as well as for $\mu=0$ if $m=-2.148$, the eigenvalues come in quadruplets (cf.~Section~\ref{subsect: Fourier series}) and $B_\rho(z_0)$ contains the reflection of $B_r(z_0)$ about the real axis, so that $\lambda(\mu)$ is real. We conclude using Lemmas~\ref{lem: Floquet modes} and~\ref{lem: co-periodic modes} and Proposition~\ref{prop: localized}.
\end{proof}

Finally, Remark~\ref{rem: localized growth} applies with $\vartheta$ supported in $(0.05,0.29)$ for $m=-2.020$, in $(0.4,1/2)$ for $m=-2.145$ and in $(0,1/2)$ for $m=-2.148$, where $\alpha$ is given by the lower bounds of Theorem~\ref{thm: irrotational}. We leave open the behavior of the eigenvalues as $\mu\to0$ for $m=-2.020$, as well as the uniqueness of the collisions.

\begin{figure}[htbp]
\centering
\definecolor{water}{RGB}{0,105,119}
\definecolor{clay}{RGB}{185,69,31}
\definecolor{ink}{RGB}{33,51,70}
\begin{tikzpicture}[line join=round,line cap=round,text=ink,font=\footnotesize]
\begin{scope}[xshift=0.0cm]
\node[font=\small] at (1.97,4.4399999999999995) {$(a)\quad m=-2.020$};
\draw[ink!13,line width=.3pt] (0.6567,0.0000) -- ++(0,4.05);
\node[below=2pt,inner sep=1pt] at (0.6567,0.0000) {$-0.01$};
\draw[ink!47,line width=.45pt] (1.9700,0.0000) -- ++(0,4.05);
\node[below=2pt,inner sep=1pt] at (1.9700,0.0000) {$0$};
\draw[ink!13,line width=.3pt] (3.2833,0.0000) -- ++(0,4.05);
\node[below=2pt,inner sep=1pt] at (3.2833,0.0000) {$0.01$};
\draw[ink!13,line width=.3pt] (0.0000,0.5250) -- ++(3.94,0);
\node[left=2pt,inner sep=1pt] at (0.0000,0.5250) {$-0.1$};
\draw[ink!13,line width=.3pt] (0.0000,1.2750) -- ++(3.94,0);
\node[left=2pt,inner sep=1pt] at (0.0000,1.2750) {$-0.05$};
\draw[ink!47,line width=.45pt] (0.0000,2.0250) -- ++(3.94,0);
\node[left=2pt,inner sep=1pt] at (0.0000,2.0250) {$0$};
\draw[ink!13,line width=.3pt] (0.0000,2.7750) -- ++(3.94,0);
\node[left=2pt,inner sep=1pt] at (0.0000,2.7750) {$0.05$};
\draw[ink!13,line width=.3pt] (0.0000,3.5250) -- ++(3.94,0);
\node[left=2pt,inner sep=1pt] at (0.0000,3.5250) {$0.1$};
\draw[ink!52,line width=.4pt] (0,0) rectangle (3.94,4.05);
\node at (1.97,-0.69) {$\mathrm{Re}\,\lambda$};
\node[rotate=90] at (-1.03,2.025) {$\mathrm{Im}\,\lambda$};
\draw[water,line width=1.1pt] (1.9700,2.0250) -- (1.5225,2.3050) -- (1.3557,2.4129) -- (1.2139,2.5074) -- 
 (1.0800,2.6003) -- (0.9703,2.6800) -- (0.8685,2.7580) -- (0.7755,2.8342) -- (0.6921,2.9084) -- 
 (0.6190,2.9805) -- (0.5569,3.0501) -- (0.5128,3.1079) -- (0.4883,3.1454) -- (0.4726,3.1729) -- 
 (0.4479,3.2265) -- (0.4390,3.2525) -- (0.4325,3.2780) -- (0.4284,3.3030) -- (0.4265,3.3334) -- 
 (0.4279,3.3591) -- (0.4317,3.3823) -- (0.4379,3.4049) -- (0.4498,3.4341) -- (0.4616,3.4554) -- 
 (0.4809,3.4828) -- (0.4981,3.5027) -- (0.5247,3.5283) -- (0.5473,3.5469) -- (0.5809,3.5706) -- 
 (0.6088,3.5878) -- (0.6492,3.6097) -- (0.7289,3.6454) -- (0.7794,3.6643) -- (0.8333,3.6821) -- 
 (0.9353,3.7107) -- (1.0630,3.7391) -- (1.1834,3.7604) -- (1.3295,3.7805) -- (1.4830,3.7962) -- 
 (1.6421,3.8074) -- (1.8051,3.8141) -- (1.9700,3.8163);
\draw[clay,line width=1.1pt] (1.9700,2.0250) -- (1.5225,1.7450) -- (1.3557,1.6371) -- (1.2139,1.5426) -- 
 (1.0800,1.4497) -- (0.9703,1.3700) -- (0.8685,1.2920) -- (0.7755,1.2158) -- (0.6921,1.1416) -- 
 (0.6190,1.0695) -- (0.5569,0.9999) -- (0.5128,0.9421) -- (0.4883,0.9046) -- (0.4726,0.8771) -- 
 (0.4479,0.8235) -- (0.4390,0.7975) -- (0.4325,0.7720) -- (0.4284,0.7470) -- (0.4265,0.7166) -- 
 (0.4279,0.6909) -- (0.4317,0.6677) -- (0.4379,0.6451) -- (0.4498,0.6159) -- (0.4616,0.5946) -- 
 (0.4809,0.5672) -- (0.4981,0.5473) -- (0.5247,0.5217) -- (0.5473,0.5031) -- (0.5809,0.4794) -- 
 (0.6088,0.4622) -- (0.6492,0.4403) -- (0.7289,0.4046) -- (0.7794,0.3857) -- (0.8333,0.3679) -- 
 (0.9353,0.3393) -- (1.0630,0.3109) -- (1.1834,0.2896) -- (1.3295,0.2695) -- (1.4830,0.2538) -- 
 (1.6421,0.2426) -- (1.8051,0.2359) -- (1.9700,0.2337);
\filldraw[fill=ink,draw=white,line width=.55pt] (1.9700,2.0250) circle (2.4pt);
\draw[water,line width=1.1pt] (1.9700,2.0250) -- (2.4175,2.3050) -- (2.5843,2.4129) -- (2.7261,2.5074) -- 
 (2.8600,2.6003) -- (2.9697,2.6800) -- (3.0715,2.7580) -- (3.1645,2.8342) -- (3.2479,2.9084) -- 
 (3.3210,2.9805) -- (3.3831,3.0501) -- (3.4272,3.1079) -- (3.4517,3.1454) -- (3.4674,3.1729) -- 
 (3.4921,3.2265) -- (3.5010,3.2525) -- (3.5075,3.2780) -- (3.5116,3.3030) -- (3.5135,3.3334) -- 
 (3.5121,3.3591) -- (3.5083,3.3823) -- (3.5021,3.4049) -- (3.4902,3.4341) -- (3.4784,3.4554) -- 
 (3.4591,3.4828) -- (3.4419,3.5027) -- (3.4153,3.5283) -- (3.3927,3.5469) -- (3.3591,3.5706) -- 
 (3.3312,3.5878) -- (3.2908,3.6097) -- (3.2111,3.6454) -- (3.1606,3.6643) -- (3.1067,3.6821) -- 
 (3.0047,3.7107) -- (2.8770,3.7391) -- (2.7566,3.7604) -- (2.6105,3.7805) -- (2.4570,3.7962) -- 
 (2.2979,3.8074) -- (2.1349,3.8141) -- (1.9700,3.8163);
\draw[clay,line width=1.1pt] (1.9700,2.0250) -- (2.4175,1.7450) -- (2.5843,1.6371) -- (2.7261,1.5426) -- 
 (2.8600,1.4497) -- (2.9697,1.3700) -- (3.0715,1.2920) -- (3.1645,1.2158) -- (3.2479,1.1416) -- 
 (3.3210,1.0695) -- (3.3831,0.9999) -- (3.4272,0.9421) -- (3.4517,0.9046) -- (3.4674,0.8771) -- 
 (3.4921,0.8235) -- (3.5010,0.7975) -- (3.5075,0.7720) -- (3.5116,0.7470) -- (3.5135,0.7166) -- 
 (3.5121,0.6909) -- (3.5083,0.6677) -- (3.5021,0.6451) -- (3.4902,0.6159) -- (3.4784,0.5946) -- 
 (3.4591,0.5672) -- (3.4419,0.5473) -- (3.4153,0.5217) -- (3.3927,0.5031) -- (3.3591,0.4794) -- 
 (3.3312,0.4622) -- (3.2908,0.4403) -- (3.2111,0.4046) -- (3.1606,0.3857) -- (3.1067,0.3679) -- 
 (3.0047,0.3393) -- (2.8770,0.3109) -- (2.7566,0.2896) -- (2.6105,0.2695) -- (2.4570,0.2538) -- 
 (2.2979,0.2426) -- (2.1349,0.2359) -- (1.9700,0.2337);
\filldraw[fill=ink,draw=white,line width=.55pt] (1.9700,2.0250) circle (2.4pt);
\end{scope}
\begin{scope}[xshift=5.51cm]
\node[font=\small] at (1.97,4.4399999999999995) {$(b)\quad m=-2.145$};
\draw[ink!13,line width=.3pt] (0.7388,0.0000) -- ++(0,4.05);
\node[below=2pt,inner sep=1pt] at (0.7388,0.0000) {$-0.1$};
\draw[ink!47,line width=.45pt] (1.9700,0.0000) -- ++(0,4.05);
\node[below=2pt,inner sep=1pt] at (1.9700,0.0000) {$0$};
\draw[ink!13,line width=.3pt] (3.2012,0.0000) -- ++(0,4.05);
\node[below=2pt,inner sep=1pt] at (3.2012,0.0000) {$0.1$};
\draw[ink!13,line width=.3pt] (0.0000,0.4050) -- ++(3.94,0);
\node[left=2pt,inner sep=1pt] at (0.0000,0.4050) {$-0.08$};
\draw[ink!13,line width=.3pt] (0.0000,1.2150) -- ++(3.94,0);
\node[left=2pt,inner sep=1pt] at (0.0000,1.2150) {$-0.04$};
\draw[ink!47,line width=.45pt] (0.0000,2.0250) -- ++(3.94,0);
\node[left=2pt,inner sep=1pt] at (0.0000,2.0250) {$0$};
\draw[ink!13,line width=.3pt] (0.0000,2.8350) -- ++(3.94,0);
\node[left=2pt,inner sep=1pt] at (0.0000,2.8350) {$0.04$};
\draw[ink!13,line width=.3pt] (0.0000,3.6450) -- ++(3.94,0);
\node[left=2pt,inner sep=1pt] at (0.0000,3.6450) {$0.08$};
\draw[ink!52,line width=.4pt] (0,0) rectangle (3.94,4.05);
\node at (1.97,-0.69) {$\mathrm{Re}\,\lambda$};
\node[rotate=90] at (-1.03,2.025) {$\mathrm{Im}\,\lambda$};
\draw[water,line width=1.1pt] (1.9700,0.4410) -- (1.8497,0.4423) -- (1.7475,0.4455) -- (1.6469,0.4508) -- 
 (1.5485,0.4586) -- (1.4530,0.4692) -- (1.3760,0.4803) -- (1.2871,0.4969) -- (1.2161,0.5137) -- 
 (1.1481,0.5333) -- (1.0832,0.5560) -- (1.0216,0.5818) -- (0.9632,0.6111) -- (0.9189,0.6369) -- 
 (0.8664,0.6722) -- (0.8170,0.7110) -- (0.7707,0.7529) -- (0.7274,0.7980) -- (0.6792,0.8558) -- 
 (0.6349,0.9172) -- (0.5945,0.9816) -- (0.5576,1.0484) -- (0.5191,1.1283) -- (0.4852,1.2094) -- 
 (0.4556,1.2908) -- (0.4303,1.3714) -- (0.4061,1.4614) -- (0.3846,1.5586) -- (0.3684,1.6499) -- 
 (0.3557,1.7425) -- (0.3464,1.8391) -- (0.3410,1.9338) -- (0.3393,2.0250);
\draw[clay,line width=1.1pt] (1.9700,3.6090) -- (1.8497,3.6077) -- (1.7475,3.6045) -- (1.6469,3.5992) -- 
 (1.5485,3.5914) -- (1.4530,3.5808) -- (1.3760,3.5697) -- (1.2871,3.5531) -- (1.2161,3.5363) -- 
 (1.1481,3.5167) -- (1.0832,3.4940) -- (1.0216,3.4682) -- (0.9632,3.4389) -- (0.9189,3.4131) -- 
 (0.8664,3.3778) -- (0.8170,3.3390) -- (0.7707,3.2971) -- (0.7274,3.2520) -- (0.6792,3.1942) -- 
 (0.6349,3.1328) -- (0.5945,3.0684) -- (0.5576,3.0016) -- (0.5191,2.9217) -- (0.4852,2.8406) -- 
 (0.4556,2.7592) -- (0.4303,2.6786) -- (0.4061,2.5886) -- (0.3846,2.4914) -- (0.3684,2.4001) -- 
 (0.3557,2.3075) -- (0.3464,2.2109) -- (0.3410,2.1162) -- (0.3393,2.0250);
\filldraw[fill=white,draw=ink,line width=.85pt] (0.3393,2.0250) circle (2.1pt);
\draw[water,line width=1.1pt] (1.9700,0.4410) -- (2.0903,0.4423) -- (2.1925,0.4455) -- (2.2931,0.4508) -- 
 (2.3915,0.4586) -- (2.4870,0.4692) -- (2.5640,0.4803) -- (2.6529,0.4969) -- (2.7239,0.5137) -- 
 (2.7919,0.5333) -- (2.8568,0.5560) -- (2.9184,0.5818) -- (2.9768,0.6111) -- (3.0211,0.6369) -- 
 (3.0736,0.6722) -- (3.1230,0.7110) -- (3.1693,0.7529) -- (3.2126,0.7980) -- (3.2608,0.8558) -- 
 (3.3051,0.9172) -- (3.3455,0.9816) -- (3.3824,1.0484) -- (3.4209,1.1283) -- (3.4548,1.2094) -- 
 (3.4844,1.2908) -- (3.5097,1.3714) -- (3.5339,1.4614) -- (3.5554,1.5586) -- (3.5716,1.6499) -- 
 (3.5843,1.7425) -- (3.5936,1.8391) -- (3.5990,1.9338) -- (3.6007,2.0250);
\draw[clay,line width=1.1pt] (1.9700,3.6090) -- (2.0903,3.6077) -- (2.1925,3.6045) -- (2.2931,3.5992) -- 
 (2.3915,3.5914) -- (2.4870,3.5808) -- (2.5640,3.5697) -- (2.6529,3.5531) -- (2.7239,3.5363) -- 
 (2.7919,3.5167) -- (2.8568,3.4940) -- (2.9184,3.4682) -- (2.9768,3.4389) -- (3.0211,3.4131) -- 
 (3.0736,3.3778) -- (3.1230,3.3390) -- (3.1693,3.2971) -- (3.2126,3.2520) -- (3.2608,3.1942) -- 
 (3.3051,3.1328) -- (3.3455,3.0684) -- (3.3824,3.0016) -- (3.4209,2.9217) -- (3.4548,2.8406) -- 
 (3.4844,2.7592) -- (3.5097,2.6786) -- (3.5339,2.5886) -- (3.5554,2.4914) -- (3.5716,2.4001) -- 
 (3.5843,2.3075) -- (3.5936,2.2109) -- (3.5990,2.1162) -- (3.6007,2.0250);
\filldraw[fill=white,draw=ink,line width=.85pt] (3.6007,2.0250) circle (2.1pt);
\end{scope}
\begin{scope}[xshift=11.02cm]
\node[font=\small] at (1.97,4.4399999999999995) {$(c)\quad m=-2.148$};
\draw[ink!13,line width=.3pt] (0.2570,0.0000) -- ++(0,4.05);
\node[below=2pt,inner sep=1pt] at (0.2570,0.0000) {$-0.2$};
\draw[ink!13,line width=.3pt] (1.1135,0.0000) -- ++(0,4.05);
\node[below=2pt,inner sep=1pt] at (1.1135,0.0000) {$-0.1$};
\draw[ink!47,line width=.45pt] (1.9700,0.0000) -- ++(0,4.05);
\node[below=2pt,inner sep=1pt] at (1.9700,0.0000) {$0$};
\draw[ink!13,line width=.3pt] (2.8265,0.0000) -- ++(0,4.05);
\node[below=2pt,inner sep=1pt] at (2.8265,0.0000) {$0.1$};
\draw[ink!13,line width=.3pt] (3.6830,0.0000) -- ++(0,4.05);
\node[below=2pt,inner sep=1pt] at (3.6830,0.0000) {$0.2$};
\draw[ink!13,line width=.3pt] (0.0000,0.4050) -- ++(3.94,0);
\node[left=2pt,inner sep=1pt] at (0.0000,0.4050) {$-0.08$};
\draw[ink!13,line width=.3pt] (0.0000,1.2150) -- ++(3.94,0);
\node[left=2pt,inner sep=1pt] at (0.0000,1.2150) {$-0.04$};
\draw[ink!47,line width=.45pt] (0.0000,2.0250) -- ++(3.94,0);
\node[left=2pt,inner sep=1pt] at (0.0000,2.0250) {$0$};
\draw[ink!13,line width=.3pt] (0.0000,2.8350) -- ++(3.94,0);
\node[left=2pt,inner sep=1pt] at (0.0000,2.8350) {$0.04$};
\draw[ink!13,line width=.3pt] (0.0000,3.6450) -- ++(3.94,0);
\node[left=2pt,inner sep=1pt] at (0.0000,3.6450) {$0.08$};
\draw[ink!52,line width=.4pt] (0,0) rectangle (3.94,4.05);
\node at (1.97,-0.69) {$\mathrm{Re}\,\lambda$};
\node[rotate=90] at (-1.03,2.025) {$\mathrm{Im}\,\lambda$};
\draw[water,line width=1.1pt] (1.0343,2.0250) -- (1.0320,1.9514) -- (1.0260,1.8872) -- (1.0169,1.8261) -- 
 (1.0032,1.7609) -- (0.9900,1.7118) -- (0.9690,1.6487) -- (0.9451,1.5902) -- (0.9190,1.5375) -- 
 (0.8915,1.4910) -- (0.8561,1.4416) -- (0.8275,1.4088) -- (0.7919,1.3755) -- (0.7568,1.3504) -- 
 (0.7362,1.3389) -- (0.7159,1.3299) -- (0.6831,1.3202) -- (0.6641,1.3174) -- (0.6456,1.3167) -- 
 (0.6158,1.3198) -- (0.5822,1.3301) -- (0.5509,1.3468) -- (0.5219,1.3691) -- (0.4953,1.3962) -- 
 (0.4672,1.4330) -- (0.4423,1.4742) -- (0.4204,1.5186) -- (0.3989,1.5722) -- (0.3811,1.6272) -- 
 (0.3650,1.6891) -- (0.3526,1.7493) -- (0.3420,1.8183) -- (0.3348,1.8851) -- (0.3303,1.9564) -- 
 (0.3289,2.0250);
\draw[clay,line width=1.1pt] (1.0343,2.0250) -- (1.0320,2.0986) -- (1.0260,2.1628) -- (1.0169,2.2239) -- 
 (1.0032,2.2891) -- (0.9900,2.3382) -- (0.9690,2.4013) -- (0.9451,2.4598) -- (0.9190,2.5125) -- 
 (0.8915,2.5590) -- (0.8561,2.6084) -- (0.8275,2.6412) -- (0.7919,2.6745) -- (0.7568,2.6996) -- 
 (0.7362,2.7111) -- (0.7159,2.7201) -- (0.6831,2.7298) -- (0.6641,2.7326) -- (0.6456,2.7333) -- 
 (0.6158,2.7302) -- (0.5822,2.7199) -- (0.5509,2.7032) -- (0.5219,2.6809) -- (0.4953,2.6538) -- 
 (0.4672,2.6170) -- (0.4423,2.5758) -- (0.4204,2.5314) -- (0.3989,2.4778) -- (0.3811,2.4228) -- 
 (0.3650,2.3609) -- (0.3526,2.3007) -- (0.3420,2.2317) -- (0.3348,2.1649) -- (0.3303,2.0936) -- 
 (0.3289,2.0250);
\filldraw[fill=ink,draw=white,line width=.55pt] (1.0343,2.0250) circle (2.4pt);
\filldraw[fill=white,draw=ink,line width=.85pt] (0.3289,2.0250) circle (2.1pt);
\draw[water,line width=1.1pt] (2.9057,2.0250) -- (2.9080,1.9514) -- (2.9140,1.8872) -- (2.9231,1.8261) -- 
 (2.9368,1.7609) -- (2.9500,1.7118) -- (2.9710,1.6487) -- (2.9949,1.5902) -- (3.0210,1.5375) -- 
 (3.0485,1.4910) -- (3.0839,1.4416) -- (3.1125,1.4088) -- (3.1481,1.3755) -- (3.1832,1.3504) -- 
 (3.2038,1.3389) -- (3.2241,1.3299) -- (3.2569,1.3202) -- (3.2759,1.3174) -- (3.2944,1.3167) -- 
 (3.3242,1.3198) -- (3.3578,1.3301) -- (3.3891,1.3468) -- (3.4181,1.3691) -- (3.4447,1.3962) -- 
 (3.4728,1.4330) -- (3.4977,1.4742) -- (3.5196,1.5186) -- (3.5411,1.5722) -- (3.5589,1.6272) -- 
 (3.5750,1.6891) -- (3.5874,1.7493) -- (3.5980,1.8183) -- (3.6052,1.8851) -- (3.6097,1.9564) -- 
 (3.6111,2.0250);
\draw[clay,line width=1.1pt] (2.9057,2.0250) -- (2.9080,2.0986) -- (2.9140,2.1628) -- (2.9231,2.2239) -- 
 (2.9368,2.2891) -- (2.9500,2.3382) -- (2.9710,2.4013) -- (2.9949,2.4598) -- (3.0210,2.5125) -- 
 (3.0485,2.5590) -- (3.0839,2.6084) -- (3.1125,2.6412) -- (3.1481,2.6745) -- (3.1832,2.6996) -- 
 (3.2038,2.7111) -- (3.2241,2.7201) -- (3.2569,2.7298) -- (3.2759,2.7326) -- (3.2944,2.7333) -- 
 (3.3242,2.7302) -- (3.3578,2.7199) -- (3.3891,2.7032) -- (3.4181,2.6809) -- (3.4447,2.6538) -- 
 (3.4728,2.6170) -- (3.4977,2.5758) -- (3.5196,2.5314) -- (3.5411,2.4778) -- (3.5589,2.4228) -- 
 (3.5750,2.3609) -- (3.5874,2.3007) -- (3.5980,2.2317) -- (3.6052,2.1649) -- (3.6097,2.0936) -- 
 (3.6111,2.0250);
\filldraw[fill=ink,draw=white,line width=.55pt] (2.9057,2.0250) circle (2.4pt);
\filldraw[fill=white,draw=ink,line width=.85pt] (3.6111,2.0250) circle (2.1pt);
\end{scope}
\end{tikzpicture}
\caption{Continuation in $\mu$ for three irrotational waves. We plot selected eigenvalues $\lambda$ for $0<\mu<1/2$ in blue and for $-1/2<\mu<0$ in orange. The dots and circles correspond to $\mu=0$ and $\mu=1/2$, respectively. Note the change of scale on the horizontal axis. The curves interpolate approximate eigenvalues, which are enclosed by Theorem~\ref{thm: irrotational} except for $|\mu|<0.001$ in $(a)$.}
\label{fig: irrotational}
\end{figure}
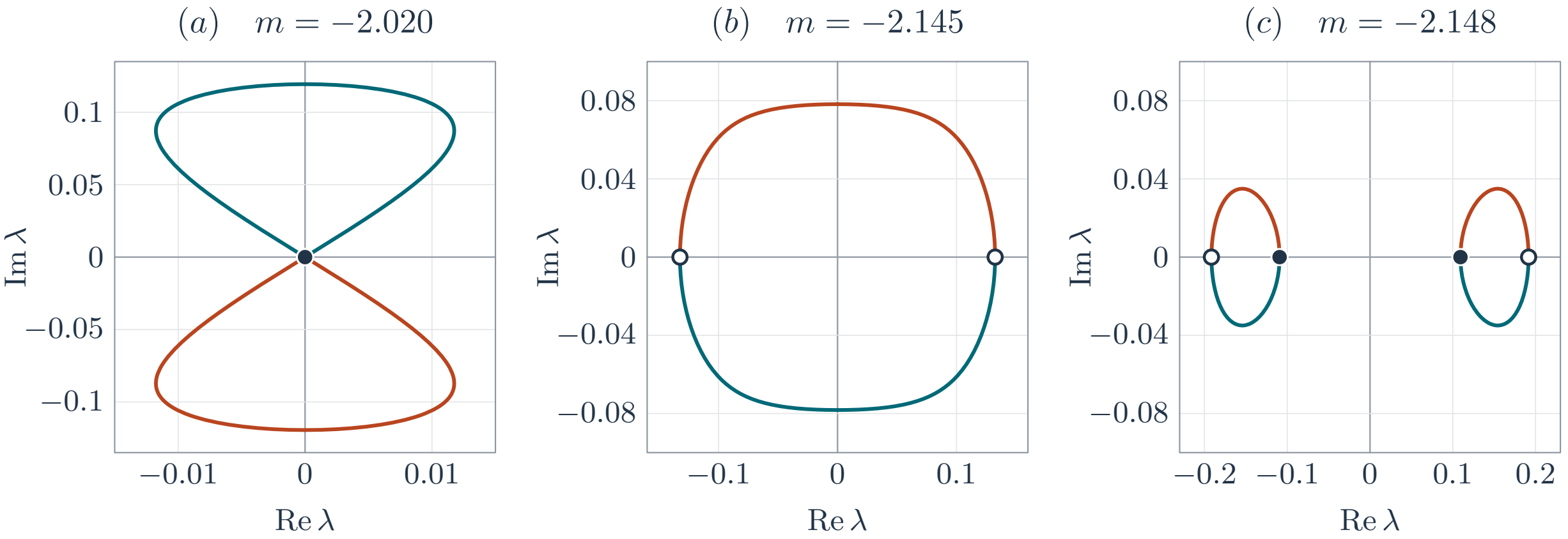

\subsection{Continuation in $m$ and in the Floquet exponent $\mu$}\label{subsect: two continuations}

We illustrate how the co-periodic spectrum of the wave of Figure~\ref{fig:spectrum} is connected to the flat wave and to the other Floquet exponents (cf.~Figure~\ref{fig: two continuations}). The continuation in $m$ is given by Theorem~\ref{thm: additional frequencies}, whereas the continuation in $\mu$ is approximate. At $m=-0.85$, we observe that starting at $\overline{\lambda_{2,2}(-0.85)}$ and decreasing $\mu$ to $-1/2$, we arrive at the same antiperiodic eigenvalue as starting at $\overline{\lambda_{4,2}(-0.85)}$ and increasing $\mu$ to $1/2$. Note that the two antiperiodic problems only differ by a translation of the Fourier indices.

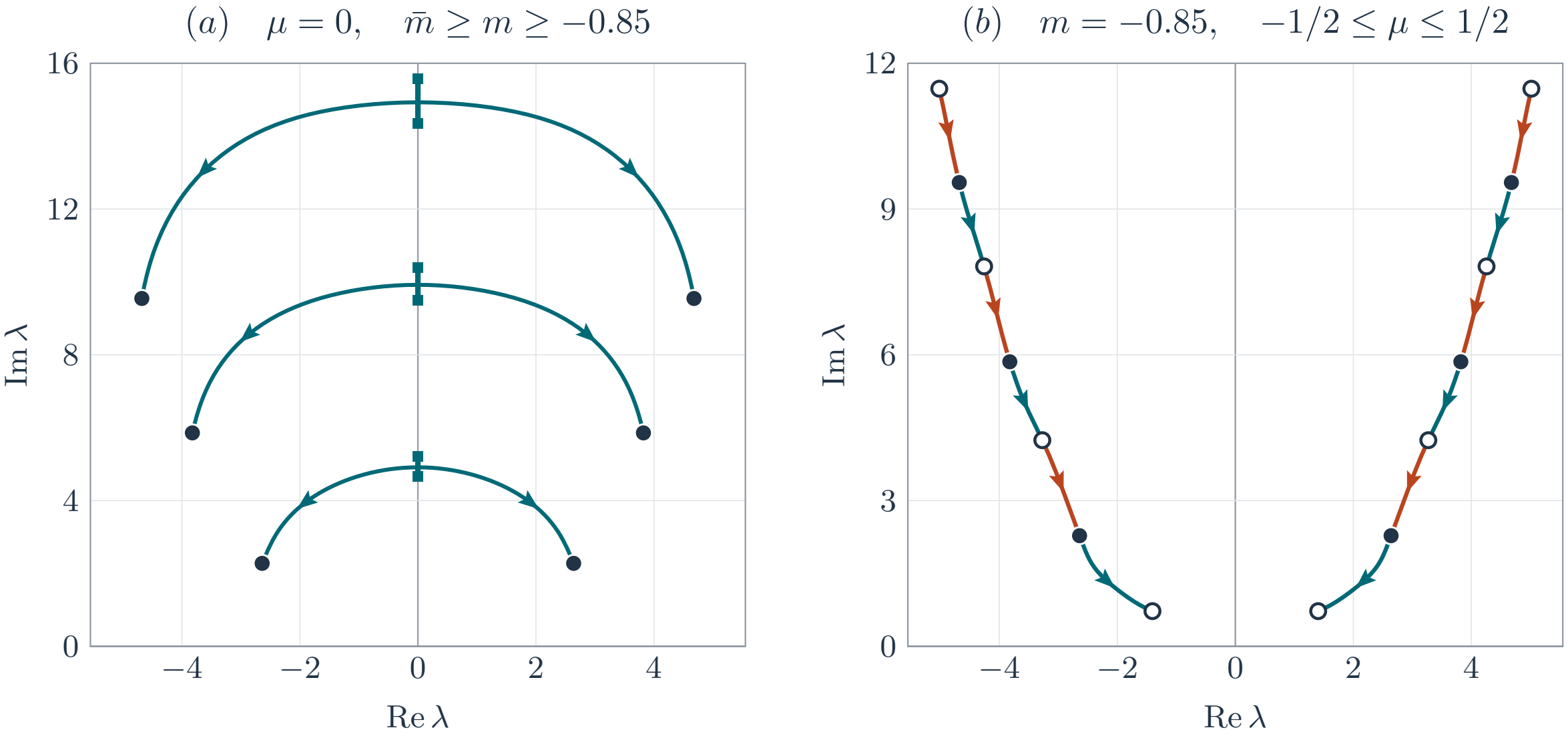
\begin{figure}[htbp]
\centering
\definecolor{water}{RGB}{0,105,119}
\definecolor{clay}{RGB}{185,69,31}
\definecolor{ink}{RGB}{33,51,70}
\begin{tikzpicture}[line join=round,line cap=round,text=ink,font=\footnotesize]
\begin{scope}[xshift=0.0cm]
\node[font=\small] at (3.245,6.17) {$(a)\quad\mu=0,\quad \bar m\geq m\geq -0.85$};
\draw[ink!13,line width=.3pt] (0.9063,0.0000) -- ++(0,5.78);
\node[below=2pt,inner sep=1pt] at (0.9063,0.0000) {$-4$};
\draw[ink!13,line width=.3pt] (2.0756,0.0000) -- ++(0,5.78);
\node[below=2pt,inner sep=1pt] at (2.0756,0.0000) {$-2$};
\draw[ink!47,line width=.45pt] (3.2450,0.0000) -- ++(0,5.78);
\node[below=2pt,inner sep=1pt] at (3.2450,0.0000) {$0$};
\draw[ink!13,line width=.3pt] (4.4144,0.0000) -- ++(0,5.78);
\node[below=2pt,inner sep=1pt] at (4.4144,0.0000) {$2$};
\draw[ink!13,line width=.3pt] (5.5837,0.0000) -- ++(0,5.78);
\node[below=2pt,inner sep=1pt] at (5.5837,0.0000) {$4$};
\draw[ink!47,line width=.45pt] (0.0000,0.0000) -- ++(6.49,0);
\node[left=2pt,inner sep=1pt] at (0.0000,0.0000) {$0$};
\draw[ink!13,line width=.3pt] (0.0000,1.4450) -- ++(6.49,0);
\node[left=2pt,inner sep=1pt] at (0.0000,1.4450) {$4$};
\draw[ink!13,line width=.3pt] (0.0000,2.8900) -- ++(6.49,0);
\node[left=2pt,inner sep=1pt] at (0.0000,2.8900) {$8$};
\draw[ink!13,line width=.3pt] (0.0000,4.3350) -- ++(6.49,0);
\node[left=2pt,inner sep=1pt] at (0.0000,4.3350) {$12$};
\draw[ink!13,line width=.3pt] (0.0000,5.7800) -- ++(6.49,0);
\node[left=2pt,inner sep=1pt] at (0.0000,5.7800) {$16$};
\draw[ink!52,line width=.4pt] (0,0) rectangle (6.49,5.78);
\node at (3.245,-0.69) {$\mathrm{Re}\,\lambda$};
\node[rotate=90] at (-0.74,2.89) {$\mathrm{Im}\,\lambda$};
\draw[water,line width=1.55pt] (3.2450,1.6820) -- (3.2450,1.8802);
\fill[water] (3.1950,1.6320) rectangle (3.2950,1.7320);
\fill[water] (3.1950,1.8302) rectangle (3.2950,1.9302);
\draw[water,line width=1.12pt] (3.2429,1.7748) -- (3.1780,1.7736) -- (3.1109,1.7703) -- (3.0494,1.7653) -- 
 (2.9796,1.7573) -- (2.9162,1.7479) -- (2.8484,1.7356) -- (2.7844,1.7218) -- (2.7162,1.7046) -- 
 (2.6517,1.6861) -- (2.5906,1.6662) -- (2.5265,1.6429) -- (2.4661,1.6185) -- (2.4093,1.5932) -- 
 (2.3509,1.5646) -- (2.2964,1.5353) -- (2.2414,1.5028) -- (2.1906,1.4699) -- (2.1413,1.4350) -- 
 (2.0653,1.3741) -- (2.0284,1.3409) -- (1.9869,1.2999) -- (1.9521,1.2621) -- (1.9158,1.2187) -- 
 (1.8858,1.1791) -- (1.8605,1.1425) -- (1.8350,1.1022) -- (1.8072,1.0536) -- (1.7611,0.9608) -- 
 (1.7016,0.8227);
\fill[water] (2.0472,1.3621) -- (2.2561,1.4260) -- (2.1774,1.4635) -- (2.1602,1.5490) -- cycle;
\filldraw[fill=ink,draw=white,line width=.55pt] (1.7016,0.8227) circle (2.4pt);
\draw[water,line width=1.12pt] (3.2471,1.7748) -- (3.3120,1.7736) -- (3.3791,1.7703) -- (3.4406,1.7653) -- 
 (3.5104,1.7573) -- (3.5738,1.7479) -- (3.6416,1.7356) -- (3.7056,1.7218) -- (3.7738,1.7046) -- 
 (3.8383,1.6861) -- (3.8994,1.6662) -- (3.9635,1.6429) -- (4.0239,1.6185) -- (4.0807,1.5932) -- 
 (4.1391,1.5646) -- (4.1936,1.5353) -- (4.2486,1.5028) -- (4.2994,1.4699) -- (4.3487,1.4350) -- 
 (4.4247,1.3741) -- (4.4616,1.3409) -- (4.5031,1.2999) -- (4.5379,1.2621) -- (4.5742,1.2187) -- 
 (4.6042,1.1791) -- (4.6295,1.1425) -- (4.6550,1.1022) -- (4.6828,1.0536) -- (4.7289,0.9608) -- 
 (4.7884,0.8227);
\fill[water] (4.4428,1.3621) -- (4.3298,1.5490) -- (4.3126,1.4635) -- (4.2339,1.4260) -- cycle;
\filldraw[fill=ink,draw=white,line width=.55pt] (4.7884,0.8227) circle (2.4pt);
\draw[water,line width=1.55pt] (3.2450,3.4305) -- (3.2450,3.7560);
\fill[water] (3.1950,3.3805) rectangle (3.2950,3.4805);
\fill[water] (3.1950,3.7060) rectangle (3.2950,3.8060);
\draw[water,line width=1.12pt] (3.2407,3.5836) -- (3.1286,3.5818) -- (3.0218,3.5768) -- (2.9062,3.5679) -- 
 (2.7975,3.5561) -- (2.6861,3.5406) -- (2.5838,3.5232) -- (2.4773,3.5017) -- (2.3783,3.4782) -- 
 (2.2858,3.4531) -- (2.1899,3.4233) -- (2.1005,3.3918) -- (2.0169,3.3585) -- (1.9388,3.3237) -- 
 (1.8586,3.2839) -- (1.7841,3.2425) -- (1.7089,3.1958) -- (1.6451,3.1518) -- (1.5690,3.0932) -- 
 (1.5052,3.0380) -- (1.4508,2.9857) -- (1.4039,2.9362) -- (1.3507,2.8739) -- (1.3059,2.8157) -- 
 (1.2593,2.7478) -- (1.2207,2.6849) -- (1.1826,2.6152) -- (1.1468,2.5408) -- (1.1142,2.4636) -- 
 (1.0854,2.3854) -- (1.0581,2.3001) -- (1.0335,2.2112) -- (1.0103,2.1159);
\fill[water] (1.4782,3.0152) -- (1.6834,3.0898) -- (1.6029,3.1232) -- (1.5813,3.2077) -- cycle;
\filldraw[fill=ink,draw=white,line width=.55pt] (1.0103,2.1159) circle (2.4pt);
\draw[water,line width=1.12pt] (3.2493,3.5836) -- (3.3614,3.5818) -- (3.4682,3.5768) -- (3.5838,3.5679) -- 
 (3.6925,3.5561) -- (3.8039,3.5406) -- (3.9062,3.5232) -- (4.0127,3.5017) -- (4.1117,3.4782) -- 
 (4.2042,3.4531) -- (4.3001,3.4233) -- (4.3895,3.3918) -- (4.4731,3.3585) -- (4.5512,3.3237) -- 
 (4.6314,3.2839) -- (4.7059,3.2425) -- (4.7811,3.1958) -- (4.8449,3.1518) -- (4.9210,3.0932) -- 
 (4.9848,3.0380) -- (5.0392,2.9857) -- (5.0861,2.9362) -- (5.1393,2.8739) -- (5.1841,2.8157) -- 
 (5.2307,2.7478) -- (5.2693,2.6849) -- (5.3074,2.6152) -- (5.3432,2.5408) -- (5.3758,2.4636) -- 
 (5.4046,2.3854) -- (5.4319,2.3001) -- (5.4565,2.2112) -- (5.4797,2.1159);
\fill[water] (5.0118,3.0152) -- (4.9087,3.2077) -- (4.8871,3.1232) -- (4.8066,3.0898) -- cycle;
\filldraw[fill=ink,draw=white,line width=.55pt] (5.4797,2.1159) circle (2.4pt);
\draw[water,line width=1.55pt] (3.2450,5.1833) -- (3.2450,5.6278);
\fill[water] (3.1950,5.1333) rectangle (3.2950,5.2333);
\fill[water] (3.1950,5.5778) rectangle (3.2950,5.6778);
\draw[water,line width=1.12pt] (3.2390,5.3930) -- (3.0866,5.3905) -- (2.9460,5.3843) -- (2.8028,5.3740) -- 
 (2.6637,5.3600) -- (2.5246,5.3419) -- (2.3998,5.3219) -- (2.2722,5.2971) -- (2.1554,5.2701) -- 
 (2.0475,5.2409) -- (1.9364,5.2059) -- (1.8331,5.1684) -- (1.7272,5.1242) -- (1.6372,5.0814) -- 
 (1.5443,5.0318) -- (1.4573,4.9795) -- (1.3686,4.9199) -- (1.2994,4.8683) -- (1.2074,4.7919) -- 
 (1.1293,4.7189) -- (1.0621,4.6493) -- (0.9858,4.5612) -- (0.9217,4.4782) -- (0.8673,4.3999) -- 
 (0.8101,4.3081) -- (0.7539,4.2062) -- (0.7082,4.1122) -- (0.6651,4.0115) -- (0.6259,3.9067) -- 
 (0.5915,3.8001) -- (0.5595,3.6838) -- (0.5333,3.5714) -- (0.5094,3.4484);
\fill[water] (1.0555,4.6449) -- (1.2548,4.7343) -- (1.1720,4.7618) -- (1.1443,4.8445) -- cycle;
\filldraw[fill=ink,draw=white,line width=.55pt] (0.5094,3.4484) circle (2.4pt);
\draw[water,line width=1.12pt] (3.2510,5.3930) -- (3.4034,5.3905) -- (3.5440,5.3843) -- (3.6872,5.3740) -- 
 (3.8263,5.3600) -- (3.9654,5.3419) -- (4.0902,5.3219) -- (4.2178,5.2971) -- (4.3346,5.2701) -- 
 (4.4425,5.2409) -- (4.5536,5.2059) -- (4.6569,5.1684) -- (4.7628,5.1242) -- (4.8528,5.0814) -- 
 (4.9457,5.0318) -- (5.0327,4.9795) -- (5.1214,4.9199) -- (5.1906,4.8683) -- (5.2826,4.7919) -- 
 (5.3607,4.7189) -- (5.4279,4.6493) -- (5.5042,4.5612) -- (5.5683,4.4782) -- (5.6227,4.3999) -- 
 (5.6799,4.3081) -- (5.7361,4.2062) -- (5.7818,4.1122) -- (5.8249,4.0115) -- (5.8641,3.9067) -- 
 (5.8985,3.8001) -- (5.9305,3.6838) -- (5.9567,3.5714) -- (5.9806,3.4484);
\fill[water] (5.4345,4.6449) -- (5.3457,4.8445) -- (5.3180,4.7618) -- (5.2352,4.7343) -- cycle;
\filldraw[fill=ink,draw=white,line width=.55pt] (5.9806,3.4484) circle (2.4pt);
\end{scope}
\begin{scope}[xshift=8.1cm]
\node[font=\small] at (3.245,6.17) {$(b)\quad m=-0.85,\quad-1/2\leq\mu\leq 1/2$};
\draw[ink!13,line width=.3pt] (0.9063,0.0000) -- ++(0,5.78);
\node[below=2pt,inner sep=1pt] at (0.9063,0.0000) {$-4$};
\draw[ink!13,line width=.3pt] (2.0756,0.0000) -- ++(0,5.78);
\node[below=2pt,inner sep=1pt] at (2.0756,0.0000) {$-2$};
\draw[ink!47,line width=.45pt] (3.2450,0.0000) -- ++(0,5.78);
\node[below=2pt,inner sep=1pt] at (3.2450,0.0000) {$0$};
\draw[ink!13,line width=.3pt] (4.4144,0.0000) -- ++(0,5.78);
\node[below=2pt,inner sep=1pt] at (4.4144,0.0000) {$2$};
\draw[ink!13,line width=.3pt] (5.5837,0.0000) -- ++(0,5.78);
\node[below=2pt,inner sep=1pt] at (5.5837,0.0000) {$4$};
\draw[ink!47,line width=.45pt] (0.0000,0.0000) -- ++(6.49,0);
\node[left=2pt,inner sep=1pt] at (0.0000,0.0000) {$0$};
\draw[ink!13,line width=.3pt] (0.0000,1.4450) -- ++(6.49,0);
\node[left=2pt,inner sep=1pt] at (0.0000,1.4450) {$3$};
\draw[ink!13,line width=.3pt] (0.0000,2.8900) -- ++(6.49,0);
\node[left=2pt,inner sep=1pt] at (0.0000,2.8900) {$6$};
\draw[ink!13,line width=.3pt] (0.0000,4.3350) -- ++(6.49,0);
\node[left=2pt,inner sep=1pt] at (0.0000,4.3350) {$9$};
\draw[ink!13,line width=.3pt] (0.0000,5.7800) -- ++(6.49,0);
\node[left=2pt,inner sep=1pt] at (0.0000,5.7800) {$12$};
\draw[ink!52,line width=.4pt] (0,0) rectangle (6.49,5.78);
\node at (3.245,-0.69) {$\mathrm{Re}\,\lambda$};
\node[rotate=90] at (-0.74,2.89) {$\mathrm{Im}\,\lambda$};
\draw[clay,line width=1.18pt] (1.3325,2.0435) -- (1.4010,1.8904) -- (1.4690,1.7231) -- (1.5417,1.5311) -- 
 (1.7016,1.0969);
\draw[water,line width=1.18pt] (1.7016,1.0969) -- (1.7570,0.9524) -- (1.7800,0.9000) -- (1.8004,0.8590) -- 
 (1.8227,0.8203) -- (1.8474,0.7836) -- (1.8747,0.7484) -- (1.9113,0.7075) -- (1.9668,0.6537) -- 
 (2.0296,0.5993) -- (2.0997,0.5437) -- (2.1777,0.4866) -- (2.2419,0.4438) -- (2.2996,0.4093) -- 
 (2.3607,0.3772) -- (2.4239,0.3490);
\fill[clay] (1.5432,1.5280) -- (1.5442,1.7464) -- (1.4850,1.6824) -- (1.3982,1.6913) -- cycle;
\fill[water] (2.0518,0.5777) -- (1.9515,0.7717) -- (1.9287,0.6875) -- (1.8477,0.6553) -- cycle;
\filldraw[fill=ink,draw=white,line width=.55pt] (1.7016,1.0969) circle (2.4pt);
\draw[clay,line width=1.18pt] (0.7557,3.7663) -- (0.8148,3.5527) -- (0.9394,3.0698) -- (0.9743,2.9435) -- 
 (1.0103,2.8212);
\draw[water,line width=1.18pt] (1.0103,2.8212) -- (1.0414,2.7222) -- (1.0731,2.6282) -- (1.1056,2.5391) -- 
 (1.1361,2.4621) -- (1.1978,2.3227) -- (1.3325,2.0435);
\fill[clay] (0.8938,3.2438) -- (0.9193,3.4607) -- (0.8533,3.4038) -- (0.7681,3.4224) -- cycle;
\fill[water] (1.1924,2.3308) -- (1.1832,2.5490) -- (1.1270,2.4823) -- (1.0400,2.4872) -- cycle;
\filldraw[fill=ink,draw=white,line width=.55pt] (1.0103,2.8212) circle (2.4pt);
\draw[clay,line width=1.18pt] (0.3115,5.5278) -- (0.3522,5.3377) -- (0.4458,4.8748) -- (0.4768,4.7344) -- 
 (0.5094,4.5979);
\draw[water,line width=1.18pt] (0.5094,4.5979) -- (0.5482,4.4491) -- (0.5888,4.3066) -- (0.7151,3.9012) -- 
 (0.7557,3.7663);
\fill[clay] (0.4176,5.0104) -- (0.4544,5.2257) -- (0.3854,5.1722) -- (0.3013,5.1953) -- cycle;
\fill[water] (0.6573,4.0836) -- (0.6711,4.3015) -- (0.6083,4.2411) -- (0.5222,4.2552) -- cycle;
\filldraw[fill=ink,draw=white,line width=.55pt] (0.5094,4.5979) circle (2.4pt);
\filldraw[fill=white,draw=ink,line width=.85pt] (2.4239,0.3490) circle (2.1pt);
\filldraw[fill=white,draw=ink,line width=.85pt] (1.3325,2.0435) circle (2.1pt);
\filldraw[fill=white,draw=ink,line width=.85pt] (0.7557,3.7663) circle (2.1pt);
\filldraw[fill=white,draw=ink,line width=.85pt] (0.3115,5.5278) circle (2.1pt);
\draw[clay,line width=1.18pt] (5.1575,2.0435) -- (5.0890,1.8904) -- (5.0210,1.7231) -- (4.9483,1.5311) -- 
 (4.7884,1.0969);
\draw[water,line width=1.18pt] (4.7884,1.0969) -- (4.7330,0.9524) -- (4.7100,0.9000) -- (4.6896,0.8590) -- 
 (4.6673,0.8203) -- (4.6426,0.7836) -- (4.6153,0.7484) -- (4.5787,0.7075) -- (4.5232,0.6537) -- 
 (4.4604,0.5993) -- (4.3903,0.5437) -- (4.3123,0.4866) -- (4.2481,0.4438) -- (4.1904,0.4093) -- 
 (4.1293,0.3772) -- (4.0661,0.3490);
\fill[clay] (4.9468,1.5280) -- (5.0918,1.6913) -- (5.0050,1.6824) -- (4.9458,1.7464) -- cycle;
\fill[water] (4.4382,0.5777) -- (4.6423,0.6553) -- (4.5613,0.6875) -- (4.5385,0.7717) -- cycle;
\filldraw[fill=ink,draw=white,line width=.55pt] (4.7884,1.0969) circle (2.4pt);
\draw[clay,line width=1.18pt] (5.7343,3.7663) -- (5.6752,3.5527) -- (5.5506,3.0698) -- (5.5157,2.9435) -- 
 (5.4797,2.8212);
\draw[water,line width=1.18pt] (5.4797,2.8212) -- (5.4486,2.7222) -- (5.4169,2.6282) -- (5.3844,2.5391) -- 
 (5.3539,2.4621) -- (5.2922,2.3227) -- (5.1575,2.0435);
\fill[clay] (5.5962,3.2438) -- (5.7219,3.4224) -- (5.6367,3.4038) -- (5.5707,3.4607) -- cycle;
\fill[water] (5.2976,2.3308) -- (5.4500,2.4872) -- (5.3630,2.4823) -- (5.3068,2.5490) -- cycle;
\filldraw[fill=ink,draw=white,line width=.55pt] (5.4797,2.8212) circle (2.4pt);
\draw[clay,line width=1.18pt] (6.1785,5.5278) -- (6.1378,5.3377) -- (6.0442,4.8748) -- (6.0132,4.7344) -- 
 (5.9806,4.5979);
\draw[water,line width=1.18pt] (5.9806,4.5979) -- (5.9418,4.4491) -- (5.9012,4.3066) -- (5.7749,3.9012) -- 
 (5.7343,3.7663);
\fill[clay] (6.0724,5.0104) -- (6.1887,5.1953) -- (6.1046,5.1722) -- (6.0356,5.2257) -- cycle;
\fill[water] (5.8327,4.0836) -- (5.9678,4.2552) -- (5.8817,4.2411) -- (5.8189,4.3015) -- cycle;
\filldraw[fill=ink,draw=white,line width=.55pt] (5.9806,4.5979) circle (2.4pt);
\filldraw[fill=white,draw=ink,line width=.85pt] (4.0661,0.3490) circle (2.1pt);
\filldraw[fill=white,draw=ink,line width=.85pt] (5.1575,2.0435) circle (2.1pt);
\filldraw[fill=white,draw=ink,line width=.85pt] (5.7343,3.7663) circle (2.1pt);
\filldraw[fill=white,draw=ink,line width=.85pt] (6.1785,5.5278) circle (2.1pt);
\end{scope}
\end{tikzpicture}
\caption{Continuation of three pairs of eigenvalues in the upper half-plane for $\gamma=-5$. The black dots are the same in both pictures. On the left, we start at the flat wave (squares) and decrease $m$ to $-0.85$. On the right, we fix $m=-0.85$ and increase $\mu$ from $-1/2$ to $0$ (orange) and from $0$ to $1/2$ (blue). The circles correspond to the antiperiodic problem. The curves are approximate.}
\label{fig: two continuations}
\end{figure}

\section{The Taylor sign along the branch}\label{sect: Taylor sign}

In this section, we prove Theorem~\ref{thm: Taylor sign}. Recall that $-\partial_{\mathbf n}P=\sqrt J\,\chi$, $W>0$ and $b=\chi/\theta^2$. Consequently, the sign of $\chi$ is the sign of $Wb$, which is given by \eqref{identity for d} and only involves first derivatives of the steady wave. Similarly as for the sign of $\xi_x$ in~\cite[Section~7.4]{CH}, we enclose $Wb$ on a partition of the branch, given in Table~\ref{tab: Taylor}. On the local branch, we use the Chebyshev variable $u=2\ep/\ep_0-1$ of Section~\ref{subsect: approximation coefficients}, so that
\begin{align*}
 m(u)=\bar m-\left(\frac{1+u}2\ep_0\right)^2,\qquad m(-0.89)>0.02455,\qquad m(-0.8914)<0.02456 .
\end{align*}

\begin{table}[htbp]
\centering\small
\begin{tabular}{llrr}
\toprule
Statement & Part of the branch & $K_0$ & Subintervals\\
\midrule
Theorem~\ref{thm: Taylor sign}(i) & $-0.89\leq u\leq1$ on the local branch & $16$ & $1024$\\
 & $[m_{i+1},m_i]$, $0\leq i\leq8$ & $20$ & $9\times64$\\
Theorem~\ref{thm: Taylor sign}(ii) & $-1\leq u\leq-0.8914$ on the local branch & $16$ & $256$\\
Remark~\ref{rem: negative Taylor coefficient} & $0\leq\ep\leq0.019184$ & $32$ & $128$\\
\bottomrule
\end{tabular}
\caption{Partitions of the branch used for the sign of the Taylor coefficient, and order $K_0$ of the trigonometric polynomials.}\label{tab: Taylor}
\end{table}

\begin{proof}[Proof of Theorem~\ref{thm: Taylor sign}]
 On each element of the partition of Table~\ref{tab: Taylor}, we proceed as in Section~\ref{subsect: approximation coefficients}, with approximations which are constant in the parameter. Using \eqref{identity for W} and \eqref{identity for d}, we obtain real coefficients $(h_k)_{|k|\leq K_0}$ and a bound $r_e$ such that
 \begin{align*}
  \Big\|Wb-\sum_{|k|\leq K_0}h_ke^{ikx}\Big\|_{\ell^1}\leq r_e
 \end{align*}
 for all the values of the parameter in this element (cf.~\cite{code}). At the crest, all the exponentials are equal to one. Consequently, on each element associated to part~(i) in Table~\ref{tab: Taylor}, we obtain
 \begin{equation}\label{estimate at the crest}
  (Wb)(0)\leq\sum_{|k|\leq K_0}h_k+r_e<-1.66\cdot10^{-3}.
 \end{equation}
 This implies that $\chi(0)<0$ for all $m\in[-1,0.02455]$. Since $-\partial_{\mathbf n}P=\sqrt J\,\chi$ for $m>m_T$, we conclude the proof of part~(i) using Theorem~\ref{thm: Hadamard instability} and Remark~\ref{rem: conformal modulus}. Similarly, on each element associated to part~(ii), we obtain
 \begin{align*}
  (Wb)(x)\geq h_0-\sum_{0<|k|\leq K_0}|h_k|-r_e>4.18\cdot10^{-4}
  \qquad\text{for all }x\in\mathbb R .
 \end{align*}
 In particular, $\chi>0$ on the whole free surface for $0.02456\leq m\leq\bar m$, and we conclude the proof of part~(ii) using Lemma~\ref{lem: energy estimate} and the boundedness of the change of variables of Remark~\ref{rem: conformal modulus}.
\end{proof}

In practice, we compute $a=W/(Q-2\eta)$ thanks to a geometric series, using that $Q-2\eta=Q-4-2\delta$ and $2\|\delta\|_{\ell^1}<0.115(Q-4)$ along the branch.
\begin{remark}\label{rem: negative Taylor coefficient}
 In order to prove \eqref{Hadamard instability} only, we can also use the inclination of the wave. By symmetry, $\eta_x(0)=0$, and we take $\beta(0)=0$ since $\xi_x(0)>0$. Integrating \eqref{eq: b and d}, we get
 \begin{align*}
 \int_0^{x_1}\frac{\chi(x)}{\theta(x)^2}\,dx
 \leq\arctan\left(\frac{\eta_x(x_1)}{\xi_x(x_1)}\right)+x_1\frac{\max_{[0,x_1]}\xi_x}{\min_{[0,x_1]}(Q-2\eta)}
 \end{align*}
 whenever $\xi_x>0$ on $[0,x_1]$. Note that the right-hand side only involves first derivatives. For $x_1=0.01$ and $-1\leq m\leq0.02455$, we verify that $\xi_x>1.0444$ on $[0,x_1]$ and that the right-hand side is smaller than $-3.9486\cdot10^{-6}$ (cf.~\cite{code}). In particular, $\chi$ is negative somewhere in $(0,x_1)$. Similarly, computing $b$ directly as in Section~\ref{subsect: approximation coefficients}, we obtain $b>1.1902\cdot10^{-4}$ for $0\leq\ep\leq0.019184$, where $\bar m-(0.019184)^2<0.02456$. Finally, the branch is continuous in $C^2$ by~\cite[Lemma~4.11]{CH}. Consequently, each of the functions $m\mapsto\chi(0)$ and $m\mapsto\min_x\chi(x)$ vanishes for some $m\in(0.02455,0.02456)$. It would be interesting to determine whether, starting from the flat wave, $\chi$ first vanishes at the crest.
\end{remark}

\section*{Acknowledgments}

  MC was supported by the ANR project CAPPS: ANR-23-CE40-0004-01 and by the FMJH: ANR-22-EXES-0013. SVH was partially supported by NSF grant DMS-2511086.
  
{\bf{Use of artificial intelligence.}} The mathematical analysis was completed in early summer of 2026 without the use of AI. GPT Astra and Claude Fable, Opus were subsequently used to assist with the development and verification of the rigorous numerics, and the editing of the manuscript. The authors take full responsibility for the contents of the paper and the accompanying codes.

\end{document}